\documentclass[11pt, a4paper]{article}
\usepackage{amsmath,bm,amssymb,latexsym,color,enumerate,extarrows}
\usepackage{authblk}
\usepackage{cases}
\usepackage{graphicx}
\usepackage[mathscr]{eucal}
\usepackage[colorlinks,
            linkcolor=blue,
            anchorcolor=green,
            citecolor=magenta
           ]{hyperref}
\newtheorem{thm}{Theorem}[section]
\newtheorem{pro}[thm]{Proposition}
\newtheorem{lem}[thm]{Lemma}

\newtheorem{con}{Construction}

\newtheorem{example}{Example}[section]
\newtheorem{defin}{Definition}[section]

\newcommand{\remark}{\vspace{2ex}\noindent{\bf Remark.\quad}}

\newcommand{\proof}{{\it Proof.\quad}}
\newcommand{\qed}{\hfill\Box\medskip}

\allowdisplaybreaks

\usepackage{CJK}

\begin{document}

\renewcommand{\baselinestretch}{1.3}

\title{\bf Cross $t$-intersecting families with large products for the distance-regular graphs of bilinear forms}

\author[1]{Yu Zhu\thanks{E-mail: \texttt{zhu\_y@mail.bnu.edu.cn}}}
\author[1]{Benjian Lv\thanks{Corresponding author. E-mail: \texttt{bjlv@bnu.edu.cn}}}
\author[1]{Kaishun Wang\thanks{E-mail: \texttt{wangks@bnu.edu.cn}}}

\affil[1]{\small Laboratory of Mathematics and Complex Systems (Ministry of Education), School of Mathematical Sciences, Beijing Normal University, Beijing 100875, China}

\date{}
\maketitle
\begin{abstract}
Let $V$ be a $(k+\ell)$-dimensional vector space over $\mathbb{F}_q$, where $q$ is a prime power, and let $W$ be a fixed $\ell$-subspace of $V$.
The bilinear forms graph has as its vertices all $k$-dimensional subspaces $F$ of $V$ satisfying $F\cap W=\{0\}$, with two distinct vertices $F$ and $G$ adjacent if $\dim(F\cap G)=k-1$.
Two families $\mathcal{F}$ and $\mathcal{G}$ of vertices are called cross $t$-intersecting if $\dim(F\cap G)\geq t$ for all $F\in\mathcal{F}$ and $G\in\mathcal{G}$.
Let $k\geq t+1$. For $\ell\geq k+1$, we prove that $|\mathcal{F}||\mathcal{G}|\leq q^{2\ell(k-t)}$, with equality if and only if both families consist of all vertices containing a fixed $t$-dimensional subspace $T$ with $T\cap W=\{0\}$. For $\ell\geq k+2+\delta_{2,q}$,  where $\delta_{2,q}=1$ if $q=2$ and $0$ otherwise,
we further determine all extremal structures when $|\mathcal{F}||\mathcal{G}|$ attains its maximum under the condition that the members of $\mathcal{F}\cup \mathcal{G}$ have no common $t$-dimensional subspace.
Under the stronger condition that neither $\mathcal{F}$ nor $\mathcal{G}$ has a common $t$-dimensional subspace, we establish a Hilton--Milner type theorem for cross $t$-intersecting families when $k\geq t+2$ and $\ell\geq k+2+\delta_{2,q}$. Fingerprints are used to determine the extremal structures and estimate the sizes of families with larger $t$-covering numbers.

\medskip



\end{abstract}

\section{Introduction}

The study of intersection problems originated from the celebrated Erd\H{o}s-Ko-Rado theorem \cite{Erdos-Ko-Rado-1961-313} for finite sets. The Hilton--Milner theorem \cite{Hilton-Milner-1967} further developed this study by considering intersecting families with no common element. These problems have also been studied for other combinatorial structures. In finite dimensional vector spaces, analogues of the Erd\H{o}s--Ko--Rado theorem~\cite{Hsieh-1975,Frankl-Wilson-1986,Tanaka-2006} and the Hilton--Milner theorem, including generalizations to $t$-intersecting families~\cite{Blokhuis-BCFMPS-et-al-2010,Cao-Lv-Wang-Zhou-2022,Dhaeseleer-2023}, have also been established. For further background on intersection problems, we refer the reader to \cite{Frankl-Tokushige-2018, Godsil-Meagher-2016}.

Let $n$ and $k$ be positive integers, and let $V$ be an $n$-dimensional vector space over $\mathbb{F}_q$, where $q$ is a prime power. In the sequel, we will abbreviate `$k$-dimensional subspace' as `$k$-subspace'.
Let ${V\brack k}$ denote the family of all $k$-subspaces of $V$.
Recall that the cardinality of ${V\brack k}$ is the Gaussian binomial coefficient
$${n\brack k} = \prod_{i=0}^{k-1} \frac{q^{n-i}-1} {q^{k-i}-1}.$$
In addition, we set ${n\brack 0}=1$ and ${n\brack m}=0$ if $m<0$ or $m>n$, and write $\theta_n={n\brack 1}$ for $n\geq 0$.  Empty sums and empty products are defined to be $0$ and $1$, respectively.

For positive integers $k_1$, $k_2$ and $t$, two families
$\mathcal{F}_1\subseteq {V\brack k_1}$ and $\mathcal{F}_2\subseteq {V\brack k_2}$ are called \emph{cross} $t$-\emph{intersecting} if
$\dim(F_1\cap F_2)\geq t$ for every $F_1\in\mathcal{F}_1$ and $F_2\in \mathcal{F}_2$.
The problem of maximizing $|\mathcal{F}_1||\mathcal{F}_2|$ is a natural extension of the Erd\H{o}s-Ko-Rado problem and has been studied in \cite{Tokushige-2013, Suda-Tanaka-2014, Wen-Lv-2026}. Let $n$ be sufficiently large. For $i\in \{1,2\}$, the maximum is attained precisely when each $\mathcal{F}_i$ consists of all $k_i$-subspaces containing the same fixed $t$-subspace. Under the additional condition that no $t$-subspace is contained in every member of $\mathcal{F}_1\cup\mathcal{F}_2$, the maximum product and the extremal structures have also been determined \cite{Cao-Lu-Lv-Wang-2023}. In these extremal structures, one of the two families still has a common $t$-subspace, which motivates imposing the stronger condition that neither family has a common $t$-subspace. Under this stronger condition, the maximum product and the extremal structures have been determined \cite{Yao-Liu-Wang-2025,Zhu-Lv-Wang-2026}.

Let $V$ be a $(k+\ell)$-dimensional vector space over $\mathbb{F}_q$, and $W$ a fixed $\ell$-subspace of $V$.
For integers $m$ and $s$, we say that a subspace $P$ has \emph{type~$(m,s)$} or $P$ is an \emph{$(m,s)$-subspace} of $V$ if $\dim(P)=m$ and $\dim(P\cap W)=s$.
For each subspace $S$ of $V$, let ${S\brack m,s}$ denote the set of all $(m,s)$-subspaces of $V$ which are contained in $S$.
Note that the set ${V\brack m,s}$ forms an orbit under the action of the singular general linear group $GL_{k+\ell,k}(\mathbb{F}_q)$ on the set of all subspaces of $V$ when ${V\brack m,s}\neq\emptyset$ \cite{Wang-Guo-Li-2010}, and the configuration $\left({V\brack m,s},\Lambda\right)$ forms an association scheme, where $\Lambda$ is the set of all orbits of the action of $GL_{k+\ell,k}(\mathbb{F}_q)$ on ${V\brack m,s}\times{V\brack m,s}$.
It is well known that $\left({V\brack k,0},\Lambda\right)$ is the \emph{bilinear forms scheme}, and the \emph{bilinear forms graph} $H_q(\ell,k)$ is a distance-regular graph defined on ${V\brack k,0}$, with two vertices $A$ and $B$ adjacent if $\dim(A\cap B)=k-1$.
A bilinear forms graph usually can be viewed as a subgraph of a Grassmann graph, or a $q$-analogue of a Hamming graph.
Recall that $H_q(\ell,k)$ and $H_q(k,\ell)$ are isomorphic, and the distance between two vertices $A$ and $B$ is $i$ in $H_q(\ell,k)$ with $\ell\geq k$ if and only if $\dim(A\cap B)=k-i$. See \cite{BCN} for more information about $H_q(k,\ell)$. Throughout this paper, we always assume that $\ell\geq k$.

A family $\mathcal{F}\subseteq {V\brack m,s}$ is called \emph{$t$-intersecting} if $\dim(A\cap B)\geq t$ for all $A,B\in\mathcal{F}$. Erd\H{o}s--Ko--Rado theorems for ${V\brack k,0}$ were established using different methods~\cite{Huang-1987,Tanaka-2006}, and extensions to ${V\brack m,s}$ were obtained in~\cite{Ou-Lv-Wang-2014}. For $t=1$, the maximum size and all extremal structures were determined for intersecting families in ${V\brack k,0}$ whose members contain no common $1$-subspace, under suitable parameter assumptions~\cite{Gong-Lv-Wang-2017}. This Hilton--Milner theorem was subsequently extended to ${V\brack m,0}$ with $3\leq m\leq k$, including the case $m=k$~\cite{Hou-Shan-Gao-2020}. For $1\leq t\leq k-2$ and sufficiently large $\ell$, the maximum size and all extremal structures were determined for $t$-intersecting families in ${V\brack k,0}$ whose members contain no common $(t,0)$-subspace~\cite{Cao-Lv-Wang-2026}.

Two families $\mathcal{F}, \mathcal{G}\subseteq {V\brack k,0}$ are \emph{cross $t$-intersecting} if $\dim(F\cap G)\geq t$ for all $F\in \mathcal{F}$ and $G\in \mathcal{G}$. They are said to be \emph{maximal} if $\mathcal{F}=\mathcal{F}'$ and $\mathcal{G}=\mathcal{G}'$ for every pair of cross $t$-intersecting families $\mathcal{F}'\subseteq {V\brack k,0}$ and $\mathcal{G}'\subseteq {V\brack k,0}$ such that $\mathcal{F}\subseteq\mathcal{F}'$ and $\mathcal{G}\subseteq\mathcal{G}'$. Throughout this paper, the families $\mathcal F$ and $\mathcal G$ are assumed to be nonempty.

Let $\mathcal{A}$ be a family of subspaces of $V$, and let $S$ be a subspace of $V$. Define $\mathcal{A}_S=\{A\in\mathcal{A} : S\subseteq A\}$. For a family $\mathcal{S}$ of subspaces of $V$, define $\mathcal{A}_{\mathcal{S}}=\cup_{S\in \mathcal{S}}\mathcal{A}_S$. In particular, $\mathcal{A}_{\mathcal{S}}=\emptyset$ and $\max_{S\in \mathcal{S}}|\mathcal{A}_{S}|=0$ if $\mathcal{S}=\emptyset$. Write $\delta_{2,q}=1$ if $q=2$, and $\delta_{2,q}=0$ otherwise.

\begin{thm}\label{main-1}
Let $\ell$, $k$ and $t$ be positive integers with $k\geq t+1$ and $\ell\geq k+1$. Suppose that $\mathcal{F}, \mathcal{G}\subseteq {V\brack k,0}$ are cross $t$-intersecting families. Then $|\mathcal{F}||\mathcal{G}|\leq q^{2\ell(k-t)}$. Equality holds if and only if $\mathcal{F}=\mathcal{G}={V\brack k,0}_T$ for some $T\in {V\brack t,0}$.
\end{thm}

Let $\mathcal{F}$ be a nonempty family of subspaces of $V$, each intersecting $W$ in \{0\}. A subspace $T\subseteq V$ is called a $t$-\emph{cover} of $\mathcal{F}$ if $T\cap W=\{0\}$ and $\dim(T\cap F)\geq t$ for all $F\in\mathcal{F}$. If $\mathcal{F}$ has a $t$-cover, let the $t$-\emph{covering number} $\tau_t(\mathcal{F})$ of $\mathcal{F}$ be the minimum dimension of a $t$-cover of $\mathcal{F}$.
It is immediate that $\tau_t(\mathcal{F})\geq t$, with equality if and only if $\dim\left(\cap_{F\in\mathcal{F}}F\right)\geq t$.

\begin{con}\label{m1}
Let $M\in {V\brack k+1,1}$ and $T\in {M\brack t,0}$. Define
\begin{align*}
\mathcal{A}(T,M)=\left\{F\in{V\brack k,0} : T\subseteq F,~ \dim(F\cap M)\geq t+1\right\}~~\text{and}~~
\mathcal{B}(T,M)={V\brack k,0}_T\cup {M\brack k,0}.
\end{align*}
\end{con}

\begin{con}\label{m2}
Let $S\in {V\brack m,s}$. Define
$$\mathcal{H}_1(S)=\left\{G\in {V\brack k,0} : \dim(G\cap S)\geq m-1\right\}.$$
\end{con}

\begin{con}\label{C2}
Let $L,M\in {V\brack k+1,1}$ and $T\in {V\brack t,0}$ such that $T\subseteq L\cap M$. Define
$$\mathcal{H}_2(T,L,M)=\left\{F\in {V\brack k,0} : T\subseteq F,~\dim(F\cap L)\geq t+1\right\}\cup \left\{F\in {M\brack k,0} : T\nsubseteq F\right\}.$$
\end{con}

Note that $\mathcal{A}(T,M)$ and $\mathcal{B}(T,M)$ are cross $t$-intersecting with $t$-covering numbers $t$ and $t+1$, respectively, and their union has $t$-covering number $t+1$. The same holds for ${V\brack k,0}_S$ and $\mathcal{H}_1(S)$ for each $S\in {V\brack t+1,0}$.
Moreover, $\tau_t(\mathcal{H}_2(T,L,M))=\tau_t(\mathcal{H}_1(Z))=t+1$ for $Z\in {V\brack t+2,0}$.
Some counting results for the above constructions are given in Section~\ref{per}.

\begin{thm}\label{main-3}
Let $\ell$, $k$ and $t$ be positive integers with $k\geq t+1$ and $\ell\geq k+2+\delta_{2,q}$.
Suppose that $\mathcal{F}, \mathcal{G}\subseteq {V\brack k,0}$ are maximal cross $t$-intersecting families with
$\tau_t(\mathcal{F}\cup\mathcal{G})\geq t+1$.
If $|\mathcal{F}||\mathcal{G}|$ attains the maximum value, then, up to interchanging $\mathcal{F}$ and $\mathcal{G}$, the following hold.
\begin{enumerate}[\rm(i)]
  \item If $k\geq 2t+1$, then $(\mathcal{F},\mathcal{G})=(\mathcal{A}(T,M), \mathcal{B}(T,M))$ for some $M\in {V\brack k+1,1}$ and $T\in {M\brack t,0}$.
  \item If $t+1\leq k\leq 2t$, then  $(\mathcal{F},\mathcal{G})=\left({V\brack k,0}_S,\mathcal{H}_1(S)\right)$ for some $S\in {V\brack t+1,0}$.
\end{enumerate}
\end{thm}

\begin{thm}\label{main-2}
Let $\ell$, $k$ and $t$ be positive integers with $k\geq t+2$ and $\ell\geq k+2+\delta_{2,q}$. Suppose that $\mathcal{F}, \mathcal{G}\subseteq {V\brack k,0}$ are maximal cross $t$-intersecting families with $\tau_t(\mathcal{F})\geq t+1$ and $\tau_t(\mathcal{G})\geq t+1$. If $|\mathcal{F}||\mathcal{G}|$ attains the maximum value, then the following hold.
\begin{enumerate}[{\rm(i)}]
  \item If $t+2\leq k\leq 2t+1$, then $\mathcal{F}=\mathcal{G}=\mathcal{H}_1(Z)$ for some $Z\in {V\brack t+2,0}$.
  \item If $k\geq 2t+2$, then $(\mathcal{F},\mathcal{G})=(\mathcal{H}_2(T,L,M), \mathcal{H}_2(T,M,L))$ for some $L,M\in {V\brack k+1,1}$ and $T\in {L\cap M\brack t,0}$, where $L$ and $M$ satisfy either $\dim(L\cap M)\geq t+2$, or $(q,t)=(2,1)$ and $L\cap M\in {V\brack 2,1}$.
\end{enumerate}
\end{thm}

For Theorem~\ref{main-2}, the boundary $k=t+1$ has different extremal structures. The following Remark describes these structures, and its proof is given in Appendix~\ref{k=t+1}.

\remark
Let $\ell$, $k$ and $t$ be positive integers with $\ell\geq k=t+1$. Suppose that $\mathcal{F}, \mathcal{G}\subseteq {V\brack k,0}$ are maximal cross $t$-intersecting families with $\tau_t(\mathcal{F})=\tau_t(\mathcal{G})= t+1$. Then $|\mathcal{F}||\mathcal{G}|\leq q^{2k}$.
Equality holds if and only if one of the following holds:
\begin{enumerate}[\rm(i)]
  \item $\mathcal F=\mathcal G 
  =\mathcal H_1(Z)={Z\brack k,0}$ for some $Z\in{V\brack k+1,1}$;
  \item $(q,t)=(2,1)$ and
$(\mathcal F,\mathcal G)=(\mathcal H_2(T,L,M),\mathcal H_2(T,M,L))$ for some $L,M\in{V\brack3,1}$ and $T\in{L\cap M\brack1,0}$, where $L\cap M\in{V\brack2,1}$.
\end{enumerate}

The rest of the paper is organized as follows. Section~\ref{per} gives some preliminary lemmas and corollaries and introduces the fingerprint method. Section~\ref{the-upper-bound} gives upper bounds on $|\mathcal F||\mathcal G|$ under additional conditions on the $t$-covering numbers of $\mathcal F$ and $\mathcal G$. Section~\ref{Proofs-main-theorems} gives the proofs of Theorems~\ref{main-1}, \ref{main-3} and~\ref{main-2}. Section~\ref{ineq} gives some numerical inequalities used in Sections~\ref{per}, \ref{the-upper-bound} and~\ref{Proofs-main-theorems}.

\section{Preliminaries}\label{per}

\subsection{Some estimates}\label{2-1-Some-estimates}

In this section, we give some counting formulas for subspaces of prescribed types and establish several lemmas concerning $t$-covers. These results will be used in the proofs of our main theorems.

The Bonferroni inequalities imply that if $0\leq x_i\leq 1$ for $i\in \{1,2,\dots,m\}$, then
\begin{align}\label{x}
\sum_{i=1}^{m}x_i \geq 1-\prod_{i=1}^{m}(1-x_i)\geq \sum_{i=1}^{m}x_i-\sum_{1\leq i<j\leq m}x_ix_j.
\end{align}
Equality holds in the first inequality if and only if at most one of $x_1,x_2,\dots,x_m$ is nonzero, and in the second inequality if and only if at most two of $x_1,x_2,\dots,x_m$ are nonzero.

\begin{lem}\label{q<q}
Let $m$ and $i$ be positive integers with $i\leq m$. Then the following hold.
\begin{enumerate}[{\rm(i)}]
  \item ${m\brack i}=q^{i}{m-1\brack i}+{m-1\brack i-1}$ and ${m\brack i}=\frac{q^m-1}{q^i-1}\cdot {m-1\brack i-1}$.
  \item $q^{m-i}<\frac{q^m-1}{q^i-1}<q^{m-i+1}$ and $q^{i-m-1}<\frac{q^i-1}{q^m-1}<q^{i-m}$ if $i<m$.
  \item $q^{i(m-i)}\leq {m\brack i}\leq \min\left\{ (\theta_{m-i+1})^i,4q^{i(m-i)}\right\}$. Moreover, if $q\geq 3$, then ${m\brack i}<2q^{i(m-i)}$.
\end{enumerate}
\end{lem}
\proof  (i) and (ii) are clear.

(iii) The first inequality follows from \cite[Lemma~2.1~(iii)]{Cao-Lu-Lv-Wang-2023}. It suffices to prove the second inequality.
For $0\leq j\leq i-1$, we have
$$\frac{q^{m-j}-1}{q^{i-j}-1} =q^{m-i}+\frac{q^{m-i}-1}{q^{i-j}-1}\leq q^{m-i}+\frac{q^{m-i}-1}{q-1}=\theta_{m-i+1}.$$
Then
${m\brack i} =\prod_{j=0}^{i-1}\frac{q^{m-j}-1} {q^{i-j}-1}\leq (\theta_{m-i+1})^i$.

It follows from \eqref{x} and $\sum_{j=2}^{i}q^{-j}<\sum_{j=2}^{\infty}q^{-j} =q^{-1}(q-1)^{-1}\leq \frac12$ that
\begin{align*}
{m\brack i} \leq q^{i(m-i)}\prod_{j=1}^{i}(1-q^{-j})^{-1}  \leq \frac{q^{i(m-i)}}{(1-q^{-1})(1-\sum_{j=2}^{i}q^{-j})}
\leq 4q^{i(m-i)}.
\end{align*}
Moreover, for $q\geq 3$, it follows from \eqref{x} that  $\prod_{r=1}^{i}(1-q^{-r}) \geq 1-\sum_{r=1}^{i}q^{-r}
>1-\frac1{q-1}\geq\frac12$.
Since $i\leq m$, we have $0<\prod_{r=1}^{i}(1-q^{-m+i-r})\leq 1$.
Then
$${m\brack i}=\frac{q^{i(m-i)}}{\prod_{r=1}^{i}(1-q^{-r})} \cdot \prod_{r=1}^{i}(1-q^{-m+i-r})<2q^{i(m-i)}.$$
Hence, (iii) follows.$\qed$

Let $N'(m_1, s_1;m, s;k+\ell,k)$ denote the number of subspaces of $V$ of type $(m, s)$ containing a fixed subspace of type $(m_1, s_1)$. The following lemma gives a counting formula that will be used throughout this paper.

\begin{lem}{\rm(\cite[Lemma~2.3]{Wang-Guo-Li-2011})} \label{|N'|}
$N'(m_1, s_1;m, s;k+\ell, k)\neq 0$ if and only if $0\leq s_1\leq s\leq \ell$ and $0\leq m_1-s_1\leq m-s\leq k$. Moreover, if $N'(m_1, s_1;m, s;k+\ell, k)\neq 0$, then
$$N'(m_1,s_1;m,s;k+\ell,k)=q^{(\ell-s)(m-s-m_1+s_1)} {k-(m_1-s_1)\brack (m-s)-(m_1-s_1)}{\ell-s_1\brack s-s_1}.$$
\end{lem}

Obviously, for each $A\in{V\brack a,0}$ with $a\leq k$, Lemma~\ref{|N'|} gives
$$\left|{V\brack m,s}\right|=N'(0, 0; m, s;k+\ell,k), ~~~~\text{and}~~~~\left|{V\brack k,0}_A\right|=N'(a, 0; k, 0; k+\ell, k)=q^{\ell(k-a)}.$$

\begin{lem}{\rm(\cite[Lemma~4.1]{Cao-Lv-Wang-2026})}
\label{FcapM=T}
Suppose that $E\in {V\brack k+r,r}$ and $O\in {E\brack m,0}$. Then
$$\left|\left\{F\in {V\brack a,0} : F\cap E=O\right\}\right|=\prod_{j=0}^{a-m-1}\frac{(q^\ell-q^{r+j}) (q^{k}-q^{m+j})} {q^a-q^{m+j}},~~\text{where}~~m\leq a\leq k.$$ 
\end{lem}

Lemmas~\ref{|N'|} and \ref{FcapM=T} give the following counting formulas for the Constructions~\ref{m1}--\ref{C2}:
\begin{align*}
|\mathcal{A}(T,M)|&=N'(t, 0; k, 0; k+\ell, k)-\prod_{j=1}^{k-t}(q^\ell-q^j)=q^{\ell(k-t)}-\prod_{j=1}^{k-t}(q^\ell-q^j),\\
|\mathcal{B}(T,M)|&=N'(t, 0; k, 0; k+\ell, k)+N'(0, 0; k, 0; k+1, k)-N'(t, 0; k, 0; k+1, k)\\ &=q^{\ell(k-t)}+q^{k-t}(q^t-1),\\
|\mathcal{H}_1(S)|&=N'(0,0;m-1,0;m,m-s)N'(m-1,0;k,0;k+\ell,k)\\
&~~~-\left(N'(0,0;m-1,0;m,m-s)-1\right)N'(m,s;k,0;k+\ell,k)\\
&=q^{s(m-1)}{m-s\brack m-1}\left(q^{\ell(k-m+1)}-q^{\ell(k-m+s)}{\ell-s\brack -s}\right)+q^{\ell(k-m+s)}{\ell-s\brack -s},\\
|\mathcal{H}_2(T,L,M)|&=|\mathcal{A}(T,L)|+N'(0, 0; k, 0; k+1, k)-N'(t, 0; k, 0; k+1, k)\\
&=q^{\ell(k-t)}-\prod^{k-t}_{i=1}(q^\ell-q^i) +q^{k-t}(q^t-1).
\end{align*}

\begin{lem}\label{LcapM-qt=21}
Let $L,M\in {V\brack k+1,1}$ and $T\in {V\brack t,0}$ such that $T\subseteq L\cap M$.
Then the families $\mathcal{H}_2(T,L,M)$ and $\mathcal{H}_2(T,M,L)$ are cross $t$-intersecting if and only if either $\dim(L\cap M)\geq t+2$, or $(q,t)=(2,1)$ and $L\cap M\in {V\brack 2,1}$.
\end{lem}
\proof Let $\mathcal{B}(M)=\left\{F\in {M\brack k,0} : T\nsubseteq F\right\}$.
By Lemma~\ref{|N'|}, $|\mathcal{B}(M)|=|\mathcal{B}(L)|>0$, and so both $\mathcal{B}(M)$ and $\mathcal{B}(L)$ are nonempty.
Then $\mathcal{H}_2(T,L,M)=\mathcal{A}(T,L)\cup \mathcal{B}(M)$ and $\mathcal{H}_2(T,M,L)=\mathcal{A}(T,M)\cup \mathcal{B}(L)$. It is clear that $\mathcal{A}(T,L)$ and $\mathcal{A}(T,M)$ are cross $t$-intersecting. Let $F\in \mathcal{A}(T,L)$ and $G\in {L\brack k,0}$. Then
$$\dim(F\cap G)=\dim(F\cap L\cap G)\geq \dim(F\cap L)+\dim G-\dim L\geq t,$$
implying that $\mathcal{A}(T,L)$ and $\mathcal{H}_2(T,M,L)$ are cross $t$-intersecting. By symmetry, $\mathcal{A}(T,M)$ and $\mathcal{H}_2(T,L,M)$ are cross $t$-intersecting. Hence, it suffices to prove that $\mathcal{B}(M)$ and $\mathcal{B}(L)$ are cross $t$-intersecting if and only if either $\dim(L\cap M)\geq t+2$, or $(q,t)=(2,1)$ and $L\cap M\in {V\brack 2,1}$.

Suppose that $\mathcal{B}(M)$ and $\mathcal{B}(L)$ are cross $t$-intersecting.
Let $F\in \mathcal{B}(M)$ and $G\in \mathcal{B}(L)$. Since $F\cap G\subseteq M\cap L$ and $T\nsubseteq F$, we have
$\dim(F\cap G)\leq \dim(M\cap L)-1$. It follows from $\dim(F\cap G)\geq t$ that $\dim(M\cap L)\geq t+1$.

Assume that $\dim(M\cap L)= t+1$ and $|{M\cap L\brack t,0}| \geq 3$.
There exist distinct $T_1,T_2\in {M\cap L\brack t,0}\backslash \{T\}$.
Then $T+T_1=M\cap L$. By Lemma~\ref{|N'|}, we have $|{M\brack k,0}_{T_1}|=q^{k-t}$ and $|{M\brack k,0}_{T+T_1}|\leq q^{k-t-1}$. Hence, there exists $F\in \mathcal{B}(M)$ containing $T_1$. Similarly, there exists $G\in \mathcal{B}(L)$ containing $T_2$.
Since $T_1\subseteq F\cap (M\cap L)$, $T\nsubseteq F$ and $\dim(M\cap L)=t+1$, we have $t\leq \dim(F\cap (M\cap L))<t+1$, and so $F\cap M\cap L=T_1$. Similarly, $G\cap M\cap L=T_2$. Since $T_1$ and $T_2$ are distinct $t$-subspaces, we obtain
$$\dim(F\cap G)=\dim((F\cap M\cap L)\cap(G\cap L\cap M))=\dim(T_1\cap T_2)<t,$$
a contradiction.
Hence, $\dim(M\cap L)\geq t+2$ or $|{M\cap L\brack t,0}| \leq 2$. Suppose $\dim(M\cap L)=t+1$ and $|{M\cap L\brack t,0}| \leq 2$.
If $M\cap L$ has type $(t+1,0)$, then $|{M\cap L\brack t,0}|=\theta_{t+1} \geq 3$.
Therefore, $M\cap L$ has type $(t+1,1)$, and $|{M\cap L\brack t,0}|=q^t\leq 2$, which implies $(q,t)=(2,1)$.

Conversely, suppose $\dim(M\cap L)\geq t+2$. Write $c=\dim (M\cap L)$. Let $F\in {M\brack k,0}$ and $G\in{L\brack k,0}$. Then
$\dim(F\cap (M\cap L))\geq \dim F+\dim (M\cap L)-\dim M\geq c-1$, and similarly, $\dim(G\cap (M\cap L))\geq c-1$. Hence,
$$\dim(F\cap G)\geq \dim(F\cap (M\cap L))+\dim(G\cap (M\cap L))-\dim (M\cap L)\geq c-2\geq t.$$
Thus, $\mathcal{B}(M)$ and $\mathcal{B}(L)$ are cross $t$-intersecting, and so $\mathcal{H}_2(T,L,M)$ and $\mathcal{H}_2(T,M,L)$ are cross $t$-intersecting.
Suppose that $(q,t)=(2,1)$ and $M\cap L\in {V\brack 2,1}$. Then Lemma~\ref{|N'|} gives $|{M\cap L\brack 1,0}|=2$, and denote ${M\cap L\brack 1,0}=\{T,T'\}$. Let $F\in \mathcal{B}(M)$. Since $\dim((M\cap L)\cap W)=1$ and $F\cap W=0$, we have $M\cap L\nsubseteq F$. Moreover, it follows from $\dim M=k+1$ that $F+(M\cap L)=M$. Hence,
$$\dim(F\cap (M\cap L))=\dim(F)+\dim(M\cap L)-\dim M=1.$$
Thus $F\cap (M\cap L)\in \{T,T'\}$. Since $T\nsubseteq F$, we obtain $F\cap (M\cap L)=T'$. Similarly, $G\cap (M\cap L)=T'$ for all $G\in \mathcal{B}(L)$. Therefore, all members of $\mathcal{B}(M)$ and $\mathcal{B}(L)$ contain the $(1,0)$-subspace $T'$, and the conclusion follows.$\qed$

\begin{lem}{\rm(\cite[Lemma~2.6~(ii)]{Cao-Lv-Wang-2026})}
\label{Z-t+2-01}
Let $\mathcal{K}\subseteq {V\brack t+1,0}$ be $t$-intersecting with $\tau_t(\mathcal{K})=t+1$. Then there exists a subspace $Z$ with type $(t+2,0)$ or type $(t+2,1)$ such that $\mathcal{K}\subseteq {Z\brack t+1,0}$.
\end{lem}

\begin{lem}\label{AA=FF}
Let $A_1\in {V\brack a_1,0}$ and $A_2\in {V\brack a_2,0}$ with $a_1,a_2\leq k$. Then there exist $F_1,F_2\in {V\brack k,0}$ such that $F_1\cap F_2=A_1\cap A_2$ and $A_i\subseteq F_i$ for $i\in \{1,2\}$.
\end{lem}
\proof We use induction on $2k-a_1-a_2$. If $a_1=a_2=k$, then the conclusion holds by taking $F_1=A_1$ and $F_2=A_2$.
Suppose that $2k-a_1-a_2>0$. By symmetry, assume that $a_1<k$. Since $\ell\geq k$, we have
$\dim(A_1+W)\leq k+\ell-1$
and
$\dim(A_1+A_2)\leq  k+\ell-1.$
Thus
$$|(A_1+W)\cup(A_1+A_2)|\leq 2q^{k+\ell-1}-1<q^{k+\ell}=|V|.$$
Hence there exists
$v\in V\setminus\bigl((A_1+W)\cup(A_1+A_2)\bigr).$
Set $A_1'=A_1+\langle v\rangle$. Then $\dim A_1'=a_1+1$.

We next show that $A_1'$ is of type $(a_1+1,0)$ and $A_1'\cap A_2=A_1\cap A_2$.
Let $B\in\{W,A_2\}$. It suffices to prove that $A_1'\cap B=A_1\cap B$. It is clear that $A_1'\cap B\supseteq A_1\cap B$ from $A_1\subseteq A_1'$. Conversely,
every vector in $A_1'\cap B$ can be written as $a+\lambda v$, where $a\in A_1$ and $\lambda\in\mathbb{F}_q$. Since $a+\lambda v\in B$ and $v\notin A_1+B$, we have $\lambda=0$, implying that $A_1'\cap B\subseteq A_1\cap B$.

Since $a_1+1\leq k$, applying the induction hypothesis to $A_1'$ and $A_2$, we obtain $F_1,F_2\in{V\brack k,0}$ such that
$A_1\subseteq A_1'\subseteq F_1$, $A_2\subseteq F_2$,
and
$F_1\cap F_2=A_1'\cap A_2=A_1\cap A_2.$
This completes the proof.$\qed$

Let $\mathcal{A}$ be a family of subspaces of $V$, with each member intersecting $W$ in $\{0\}$.
An inclusion-minimal $t$-cover is called a \emph{minimal~$t$-cover}. Let $\mathcal{M}(\mathcal{A})$ be the family of all minimal $t$-covers of $\mathcal{A}$ having dimension at most $k$. In particular, for cross $t$-intersecting families $\mathcal{F}$ and $\mathcal{G}$, write $$\mathcal{T}_f=\mathcal{M}(\mathcal{F})\cap{V\brack \tau_t(\mathcal{F}),0}~~~~\text{and}~~~~ \mathcal{T}_g=\mathcal{M}(\mathcal{G})\cap{V\brack \tau_t(\mathcal{G}),0}.$$

\begin{lem}\label{MFMG}
Let $\mathcal{F}$, $\mathcal{G}$ be maximal cross $t$-intersecting families. Then the following hold.
 \begin{enumerate}[\rm(i)]
   \item $(\mathcal{F},~\mathcal{G}) =\left({V\brack k,0}_{\mathcal{M}(\mathcal{G})}, ~ {V\brack k,0}_{\mathcal{M}(\mathcal{F})}\right)$.
   \item $\mathcal{M}(\mathcal{F})$ and $\mathcal{M}(\mathcal{G})$ are antichains, and they are cross $t$-intersecting. In particular, $\mathcal{T}_f$ and $\mathcal{T}_g$ are cross $t$-intersecting.
   \item Every member of $\mathcal{M}(\mathcal{F}) ~(\text{resp.}~\mathcal{M}(\mathcal{G}))$ is a minimal $t$-cover of $\mathcal{M}(\mathcal{G}) ~(\text{resp.}~\mathcal{M}(\mathcal{F}))$. Moreover, for nonempty $\mathcal{L}\subseteq \mathcal{M}(\mathcal{G})$ $(\text{resp.}~\mathcal{L}'\subseteq \mathcal{M}(\mathcal{F}))$, we have $\tau_t(\mathcal{L})\leq \tau_t(\mathcal{F})$ $(\text{resp.}~\tau_t(\mathcal{L}')\leq \tau_t(\mathcal{G}))$.
 \end{enumerate}
\end{lem}
\proof (i) By symmetry, we only prove $\mathcal{F}={V\brack k,0}_{\mathcal{M}(\mathcal{G})}$. It is clear that ${V\brack k,0}_{\mathcal{M}(\mathcal{G})}\subseteq \mathcal{F}$ by the maximality. Let $F\in \mathcal{F}$. Since $F$ is a $t$-cover of $\mathcal{G}$, then there exists $T\in \mathcal{M}(\mathcal{G})$ such that $T\subseteq F$, which implies that $F\in {V\brack k,0}_{T}\subseteq {V\brack k,0}_{\mathcal{M}(\mathcal{G})}$. Hence, $\mathcal{F}\subseteq {V\brack k,0}_{\mathcal{M}(\mathcal{G})}$, and so $\mathcal{F}={V\brack k,0}_{\mathcal{M}(\mathcal{G})}$.
Thus (i) holds.

(ii) It is clear that $\mathcal{M}(\mathcal{F})$ and $\mathcal{M}(\mathcal{G})$ are antichains. Suppose $A\in \mathcal{M}(\mathcal{G})$ and $B\in\mathcal{M}(\mathcal{F})$ satisfy $\dim(A\cap B)<t$. By Lemma~\ref{AA=FF}, there exist $F,G\in {V\brack k,0}$ such that $A\subseteq F$ and $B\subseteq G$ with $F\cap G=A\cap B$. It follows from (i) that $F\in \mathcal{F}$ and $G\in \mathcal{G}$. However, $\dim(F\cap G)=\dim(A\cap B)<t$, a contradiction. Then $\mathcal{M}(\mathcal{F})$ and $\mathcal{M}(\mathcal{G})$ are cross $t$-intersecting. Moreover, it follows from $\mathcal{T}_f\subseteq \mathcal{M}(\mathcal{F})$ and $\mathcal{T}_g\subseteq \mathcal{M}(\mathcal{G})$ that $\mathcal{T}_f$ and $\mathcal{T}_g$ are cross $t$-intersecting. Thus (ii) holds.

(iii) Let $T\in\mathcal{M}(\mathcal{F})$ and $T'\subsetneq T$. By (ii), $T$ is a $t$-cover of $\mathcal{M}(\mathcal{G})$. Since $T$ is a minimal $t$-cover of $\mathcal{F}$, there exists $F\in \mathcal{F}$ such that $\dim(F\cap T')<t$. By (i), there exists $A\in \mathcal{M}(\mathcal{G})$ with $A\subseteq F$. Hence, $\dim(T'\cap A)\leq \dim(T'\cap F)<t$, and so $T'$ is not a $t$-cover of $\mathcal{M}(\mathcal{G})$.
Moreover, for nonempty $\mathcal{L}\subseteq \mathcal{M}(\mathcal{G})$, since every member of $\mathcal{T}_f$ is a $t$-cover of $\mathcal{L}$ with dimension $\tau_t(\mathcal{F})$ by (ii), we obtain $\tau_t(\mathcal{L})\leq \tau_t(\mathcal{F})$.
Then (iii) holds.$\qed$

Lemma~\ref{MFMG} shows that $\mathcal{F}$ and $\mathcal{G}$ are determined by the minimal $t$-covers of the other. This allows us to estimate $|\mathcal{F}|$ and $|\mathcal{G}|$ through these minimal $t$-covers.

\begin{lem}\label{new-lemma}
Let $\mathcal{K}\subseteq {V\brack k,0}$ with $\tau_t(\mathcal{K})=t+1$, and let $\mathcal{T}$ be its family of all $t$-covers of $\mathcal{K}$ with type $(t+1,0)$. Suppose that $A$ is a $(t,0)$-subspace with $\mathcal{T}_A\neq \emptyset$. Set $E=\sum_{T\in \mathcal{T}_A}T$. Then the following hold.
\begin{enumerate}[\rm(i)]
  \item For every $B\in \mathcal{K}\setminus \mathcal{K}_A$, we have $\dim (A\cap B)=t-1$ and $E\subseteq A+B$.
  \item We have $t+1\leq \dim E\leq k+1$. Moreover, if $\dim E=k+1$, then $E$ is a $(k+1,1)$-subspace.
  \item We have
  \begin{align*}
	|\mathcal{T}_A|\leq \left\{
	\begin{array}{ll}
        \theta_{\dim E-t},&\text{if}~\dim E\leq k, \vspace{0.1cm}\\
        q\theta_{k-t},&\text{if}~\dim E=k+1.
	\end{array}
	\right.
\end{align*}
\end{enumerate}
\end{lem}
\proof (i) Let $B\in \mathcal{K}\setminus \mathcal{K}_A$ and $T\in \mathcal{T}_A$. Then $\dim(A\cap B)\leq t-1$ and $A\subseteq T$. Since $\dim T=\dim A+1$,
we have
$$t\leq \dim(T\cap B)\leq \dim(A\cap B)+1\leq t.$$
Hence, $\dim(A\cap B)=t-1$ and $\dim(T\cap B)=t$.
Moreover, $T\subseteq (T\cap A)+(T\cap B)\subseteq A+B$, and so $E=\sum_{T\in \mathcal{T}_A}T\subseteq A+B$. Then (i) holds.

(ii) Since $\tau_t(\mathcal{K})=t+1$, we have $\mathcal{K}\setminus\mathcal{K}_A\ne\emptyset$. Let $B\in\mathcal{K}\setminus\mathcal{K}_A$. By (i), $t+1\leq \dim E\leq \dim(A+B)=k+1$. Suppose $\dim E=k+1$. Then $E=A+B$. Since $B$ has type $(k,0)$, we obtain that $E$ is a $(k+1,1)$-subspace.

(iii) It follows from Lemma~\ref{|N'|} that (iii) holds.
$\qed$

\begin{lem}\label{both-not}
Let $\mathcal{T}_f,\mathcal{T}_g\subseteq {V\brack t+1,0}$. Suppose that neither $\mathcal{T}_f$ nor $\mathcal{T}_g$ is $t$-intersecting. Then the following hold.
\begin{enumerate}[\rm(i)]
  \item If $|\mathcal{T}_f|=2$, then $|\mathcal{T}_g|\leq (q+1)^2$.
  \item If $|\mathcal{T}_g|=2$, then $|\mathcal{T}_f|\leq (q+1)^2$.
  \item If $|\mathcal{T}_f|\geq 3$ and $|\mathcal{T}_g|\geq 3$, then $|\mathcal{T}_f|\leq 2q+1$ and $|\mathcal{T}_g|\leq 2q+1$.
\end{enumerate}
\end{lem}
\proof
Let $B\in \mathcal{T}_g$, and choose distinct $A_1,A_2\in \mathcal{T}_f$ such that $\dim(A_1\cap A_2)\leq t-1$. By Lemma~\ref{MFMG}~(ii), $A_1,A_2\notin \mathcal{T}_g$ and $\dim(B\cap A_1)=\dim(B\cap A_2)=t$. Hence,
$$t+1\geq \dim((B\cap A_1)+(B\cap A_2))\geq 2t-\dim(A_1\cap A_2)\geq t+1.$$
Thus, $\dim(A_1\cap A_2)=t-1$, $A_1\cap A_2\subseteq B$ and
\begin{align}\label{aabb}
\dim(B\cap A_1)=\dim(B\cap A_2)=t,~~~~B=(B\cap A_1)+(B\cap A_2).
\end{align}

(i) Suppose $|\mathcal{T}_f|=2$. Then $\mathcal{T}_f=\{A_1,A_2\}$. Since $|{A_1\brack t,0}_{A_1\cap A_2}|=|{A_2\brack t,0}_{A_1\cap A_2}|=q+1$,
by \eqref{aabb}, we have $|\mathcal{T}_g|\leq (q+1)^2$, and so (i) holds.

(ii) By symmetry, (ii) follows from (i).

(iii), If $|(\mathcal{T}_g)_H|\leq 1$ for each $H\in {A_1\brack t,0}_{A_1\cap A_2}$, then
$|\mathcal{T}_g|\leq \sum_{H\in {A_1\brack t,0}_{A_1\cap A_2}}|(\mathcal{T}_g)_H|\leq q+1<2q+1,$
and so the conclusion follows.

Let $H\in {A_1\brack t,0}_{A_1\cap A_2}$ such that $|(\mathcal{T}_g)_H|\geq 2$, and $B\in (\mathcal{T}_g)_H$. Since $\mathcal{T}_f$ is not $t$-intersecting, there exists $A\in \mathcal{T}_f$ such that $H\nsubseteq A$. Then
$$t-1\geq \dim(A\cap H)=\dim(A\cap B\cap H)\geq t-1,$$
and so $\dim(A\cap H)=t-1$ and $B=H+(A\cap B)\subseteq H+A$. Since $\dim(H+A)=t+2$, Lemma~\ref{|N'|} gives
\begin{align}\label{TH<q+1}|
(\mathcal{T}_g)_H|\leq \left|{H+A\brack t+1}_H\right|= q+1.
\end{align}
Let $B_1,B_2\in (\mathcal{T}_g)_H$ be distinct subspaces. By \eqref{aabb} and $A_1\cap A_2\subseteq H\nsubseteq A_2$, we have $B_1,B_2\subseteq H+A_2$ and $H\cap A_2=A_1\cap A_2$. Thus $B_1+B_2=H+A_2$. For every $A\in \mathcal{T}_f\setminus (\mathcal{T}_f)_H$, we have
$$t+1\geq \dim((A\cap B_1)+(A\cap B_2))\geq 2t-\dim(A\cap H)\geq t+1,$$
and so $A=(A\cap B_1)+(A\cap B_2)\subseteq H+A_2$. Therefore,
\begin{align}\label{subor+}
\text{if}~~~~|(\mathcal T_g)_H|\geq 2,~~~~\text{then}~~~~H\subseteq A~~\text{or}~~A\subseteq H+A_2~~~~\text{for~every}~~~~A\in\mathcal T_f.
\end{align}

We next show that at most one $H\in{A_1\brack t,0}_{A_1\cap A_2}$ satisfies $|(\mathcal{T}_g)_H|\geq 2$. Suppose that there exist distinct $H_1,H_2\in {A_1\brack t,0}_{A_1\cap A_2}$ satisfying $|(\mathcal{T}_g)_{H_i}|\geq 2$ for $i\in\{1,2\}$. Let $A_3\in \mathcal{T}_f\setminus \{A_1,A_2\}$. From $H_1+H_2=A_1\neq A_3$, we may assume $H_1\nsubseteq A_3$.
By \eqref{subor+}, we have $A_3\subseteq H_1+A_2$.
Comparing dimensions gives $(H_1+A_2)\cap A_1=H_1$, together with $H_2\subseteq A_1$, we obtain $H_2\nsubseteq H_1+A_2$, and so $H_2\nsubseteq A_3$. It follows from \eqref{subor+} that $A_3\subseteq H_2+A_2$. Then $A_3\subseteq (H_1+A_2)\cap (H_2+A_2)$. However,
$$t+1=\dim A_2\leq \dim((H_1+A_2)\cap (H_2+A_2))=t+1,$$
which yields $A_3\subseteq A_2$, a contradiction. By \eqref{TH<q+1}, we have
$$|\mathcal{T}_g|\leq \sum_{H\in {A_1\brack t,0}_{A_1\cap A_2}}|(\mathcal{T}_g)_H|\leq 2q+1.$$
By symmetry, $|\mathcal{T}_f|\leq 2q+1$ as well.
This proves (iii).$\qed$

\begin{lem}\label{common-intersection}
Let $\mathcal{F}$ and $\mathcal{G}$ be maximal cross $t$-intersecting families with $\tau_t(\mathcal{F})=t$. Then every member of $\mathcal{M}(\mathcal{G})$ contains $\bigcap_{F\in\mathcal{F}}F$, and $t\leq\dim\left(\bigcap_{F\in\mathcal{F}}F\right) \leq\tau_t(\mathcal{G})$.
\end{lem}
\proof Since $\tau_t(\mathcal{F})=t$, we have $\mathcal{T}_f={\bigcap_{F\in\mathcal{F}}F\brack t,0}$. By Lemma~\ref{MFMG}~(ii), we have $\mathcal{T}_f$ and $\mathcal{M}(\mathcal{G})$ are cross $t$-intersecting. Then every member of $\mathcal{M}(\mathcal{G})$ contains every member of ${\bigcap_{F\in\mathcal F}F\brack t}$, and so $\bigcap_{F\in\mathcal F}F\subseteq S$ for all $S\in \mathcal{M}(\mathcal{G})$. Since the minimum dimension of all elements in $\mathcal{M}(\mathcal{G})$ is $\tau_t(\mathcal G)$, we obtain $\dim\left(\bigcap_{F\in\mathcal{F}}F\right) \leq\tau_t(\mathcal{G})$.
It is clear that $\dim\left(\bigcap_{F\in\mathcal{F}}F\right)\geq t$. The latter part holds.$\qed$

\begin{lem}\label{BS<BR}
Let $t\leq m\leq k$ and $\mathcal{L}\subseteq \cup_{j=t}^{m}{V\brack j,0}$.
Suppose that $C$ is a $t$-cover of $\mathcal{L}$ of type $(c,0)$, and $S$ is an $(s,0)$-subspace with $t\leq s\leq k-1$. If $\mathcal{L}_S\neq \emptyset$ and $\dim(S\cap C)=r\leq t-1$, then there exists $R\in {S+C\brack s+1,0}_S$ such that
$$\left|{V\brack m,0}_{\mathcal{L}_S}\right|\leq (\theta_{t-r})^{-1} \min\left\{\theta_{c-r}, q^{c+s-k-r}\theta_{k-s}\right\} \left|{V\brack m,0}_{\mathcal{L}_R}\right|.$$
\end{lem}
\proof Let $E\in {V\brack m,0}_{\mathcal{L}_S}$ and $B\in \mathcal{L}_S$ such that $B\subseteq E$. Then $S\subseteq B\subseteq E$.
Since $S\subseteq B$, we have $B\cap(S+C)=S+(B\cap C)$. Together with $\dim(B\cap C)\geq t$, we obtain
$$\dim(B\cap (S+C))=s+\dim(B\cap C)-r \geq s+t-r\geq s+1.$$
Since $B\cap W=\{0\}$, the subspace $B\cap (S+C)$ contains an $(s+1,0)$-subspace containing $S$. For each $U\in{B\cap (S+C)\brack s+1,0}_S$, we have
$$S\subseteq U\subseteq B\subseteq E,~~~~B\in \mathcal{L}_U~~~~\text{and}~~~~E\in {V\brack m,0}_{\mathcal{L}_U}.$$

We count the pairs $(E,U)$ with $E\in {V\brack m,0}_{\mathcal{L}_S}$ and $U\in {S+C\brack s+1,0}_S$ such that $S\subseteq U\subseteq B\subseteq E$ for some $B\in \mathcal{L}_S$. First, fix $U\in {S+C\brack s+1,0}_S$. Since $S\subseteq U$, we have $\mathcal{L}_U\subseteq \mathcal{L}_S$, and the number of possible choices for $E$ is $\left|{V\brack m,0}_{\mathcal{L}_U}\right|$. Hence the number of such pairs is $\sum_{U\in {S+C\brack s+1,0}_S}\left|{V\brack m,0}_{\mathcal{L}_U}\right|.$
Alternatively, fix $E\in {V\brack m,0}_{\mathcal{L}_S}$. The number of possible choices for $U$ is $$\left|\bigcup_{B\in \mathcal{L}_S,B\subseteq E}{B\cap (S+C)\brack s+1,0}_S\right| =\left|\bigcup_{B\in \mathcal{L}_S,B\subseteq E}{(B\cap (S+C))/S\brack 1}\right|.$$
Therefore,
\begin{align}\label{fix-U-E=double}
\sum_{U\in {S+C\brack s+1,0}_S}\left|{V\brack m,0}_{\mathcal{L}_U}\right| =\sum_{E\in {V\brack m,0}_{\mathcal{L}_S}} \left|\bigcup_{B\in \mathcal{L}_S,B\subseteq E}{(B\cap (S+C))/S\brack 1}\right|.
\end{align}
For each $E\in{V\brack m,0}_{\mathcal{L}_S}$, there exists $B_0\in \mathcal{L}_S$ with $B_0\subseteq E$. Then
\begin{align}\label{B_0>T_t-r}
\left|\bigcup_{B\in \mathcal{L}_S,B\subseteq E}{(B\cap (S+C))/S\brack 1}\right|\geq \left|{(B_0\cap (S+C))/S\brack 1}\right| =\theta_{\dim(B_0\cap C)-r} \geq \theta_{t-r}.
\end{align}
Let $R\in {S+C\brack s+1,0}_S$ such that $\left|{V\brack m,0}_{\mathcal{L}_R}\right|=\max_{U\in {S+C\brack s+1,0}_S}\left|{V\brack m,0}_{\mathcal{L}_U}\right|$.
Then \eqref{fix-U-E=double} and \eqref{B_0>T_t-r} give
\begin{align} \label{T_t-rL-s<SLR}
\theta_{t-r}\left|{V\brack m,0}_{\mathcal{L}_S}\right|\leq \sum_{U\in{S+C\brack s+1,0}_S}\left|{V\brack m,0}_{\mathcal{L}_U}\right| \leq \left|{S+C\brack s+1,0}_{S}\right| \left|{V\brack m,0}_{\mathcal{L}_R} \right|.
\end{align}
Since $\dim(S+C)=s+c-r$, Lemma~\ref{|N'|} gives
$$\left|{S+C\brack s+1,0}_S\right|=\frac{q^{c-r}-q^{\dim((S+C)\cap W)}}{q-1}.$$
We have $\dim((S+C)\cap W)\geq 0$ and
$\dim((S+C)\cap W)\geq  
s+c-r-k.$
Hence,
$$\left|{S+C\brack s+1,0}_{S}\right| \leq \min\{\theta_{c-r}, q^{s+c-r-k}\theta_{k-s}\},$$
Together with \eqref{T_t-rL-s<SLR}, this completes the proof.$\qed$

\begin{lem}\label{L<HtU}
Let $\mathcal{L}$ be a family of subspaces of $V$ intersecting $W$ in $\{0\}$. Suppose that $A,B\in {V\brack r,0}$ are distinct $t$-covers of $\mathcal{L}$, where $r\geq t+1$. Then the following hold.
\begin{enumerate}[\rm(i)]
  \item $|\mathcal{L}|\leq {r-1\brack t}\max_{H\in {A\brack t,0}}|\mathcal{L}_H|+q^{r-t}\theta_{r-t+1}{r-1\brack t-1} \max_{U\in {A+B\brack t+1,0}}|\mathcal{L}_U|.$
  \item Suppose $r=t+1$.
     \begin{enumerate}
       \item [\rm(iia)] If $\dim(A\cap B)=t$, then $|\mathcal{L}|\leq \max_{H\in {A\brack t,0}}|\mathcal{L}_H| +q^2\theta_{t}\max_{U\in {A+B\brack t+1,0}}|\mathcal{L}_U|$.
       \item [\rm(iib)] If $\dim(A\cap B)=t-1$, then $|\mathcal{L}|\leq (q+1)^2\max_{H\in {A+B\brack t+1,0}}|\mathcal{L}_H| +q^4\theta_{t-1}\max_{U\in {A+B\brack t+2,0}}|\mathcal{L}_U|$.
     \end{enumerate}
\end{enumerate}
\end{lem}
\proof If $\mathcal{L}=\emptyset$, then both conclusions are immediate. Let $L\in \mathcal{L}$. Then $\dim(L\cap A)\geq t$ and $\dim(L\cap B)\geq t$. There exist $X\in {L\cap A\brack t,0}$ and $Y\in {L\cap B\brack t,0}$. Then $X+Y\subseteq L\cap (A+B)$ and
\begin{align}\label{L=LX=L_X+Y}
\mathcal{L}=\cup_{X\in {A\brack t,0}}\mathcal{L}_X=\cup_{X\in {A\brack t,0},Y\in {B\brack t,0}}\mathcal{L}_{X+Y}.
\end{align}

(i) Since $A\neq B$, we have $\dim(A\cap B)\leq r-1$. Let $C\in {A\brack r-1,0}_{A\cap B}$. Since $A$ is a $t$-cover of $\mathcal{L}$, by \eqref{L=LX=L_X+Y}, we obtain
\begin{align}\label{L<X+Y}
\mathcal{L} =\left(\cup_{H\in {C\brack t}}\mathcal{L}_H\right) \cup\left(\cup_{Q\in {A\brack t}, Q\nsubseteq C}\mathcal{L}_Q\right).
\end{align}
Let $Q\in {A\brack t}$, $Q\nsubseteq C$ and $|\mathcal{L}_{Q}|\neq 0$. Then $Q\cap B\subseteq A\cap B\subseteq C$, and so $\dim(Q\cap B)\leq \dim(Q\cap C)\leq t-1$. Hence, $\dim B-\dim(Q\cap B)\geq r-t+1$, and so there exists $R\in {B\brack r-t+1}$ such that $Q\cap R=\{0\}$. Suppose $L\in \mathcal{L}_{Q}$. Since $B$ is  $t$-cover of $\mathcal{L}$ and $R\subseteq B$, we have
$\dim(R\cap L)=\dim(R\cap (B\cap L))\geq 1.$
Then $Q+P\subseteq L$ for every $P\in {R\cap L\brack 1}$, and so $(Q+P)\cap W=\{0\}$. Furthermore, we have
$$\mathcal{L}_Q\subseteq \cup_{P\in {R \brack 1}} \mathcal{L}_{Q+P}.$$
Let $P_0\in {R \brack 1}$ satisfy
$|\mathcal{L}_{Q+P_0}|=\max\left\{|\mathcal{L}_{Q+P}| : P\in {R \brack 1}\right\}$. It is clear that $|\mathcal{L}_{Q+P_0}|\neq 0$ and $Q\cap P_0\subseteq Q\cap R=\{0\}$.
Therefore, $Q+P_0\in {A+B\brack t+1,0}$, and so
$$|\mathcal{L}_Q|\leq  \sum_{P\in {R \brack 1}} |\mathcal{L}_{Q+P}|\leq \theta_{r-t+1}|\mathcal{L}_{Q+P_0}|\leq \theta_{r-t+1}\max_{U\in {A+B\brack t+1,0}} |\mathcal{L}_{U}|.$$
By the Gaussian recurrence, we have
$\left|\left\{Q\in {A\brack t} : Q\nsubseteq C\right\}\right|={r\brack t}-{r-1\brack t}=q^{r-t}{r-1\brack t-1}.$
It follows from \eqref{L<X+Y} and Lemma~\ref{|N'|} that
$$|\mathcal{L}|\leq \sum_{H\in {C\brack t}}|\mathcal{L}_H|+\sum_{Q\in {A\brack t}, Q\nsubseteq C}|\mathcal{L}_Q|\leq {r-1\brack t}\max_{H\in {A\brack t,0}}|\mathcal{L}_H|+q^{r-t}\theta_{r-t+1}{r-1\brack t-1} \max_{U\in {A+B\brack t+1,0}}|\mathcal{L}_U|.$$
This proves (i).

(ii) Let $L\in \mathcal{L}$, and set $C=L\cap A\cap B$. Then $\dim((L\cap A)+(A\cap B))\leq \dim A=t+1$ gives $$\dim(A\cap B)\geq \dim C=\dim((L\cap A)\cap (A\cap B))\geq \dim(A\cap B)-1,$$
and so $\dim C\in\{\dim(A\cap B), \dim(A\cap B)-1\}$.
If $\dim C=\dim(A\cap B)$, then $C=A\cap B$ and $A\cap B\subseteq L$. Hence, $L\in\mathcal{L}_{A\cap B}$. If $\dim C=\dim(A\cap B)-1$, then $L\in \mathcal{L}_C\setminus \mathcal{L}_{A\cap B}$.
Therefore,
\begin{align}\label{AcapB+C}
\mathcal{L} =\mathcal{L}_{A\cap B}\cup \left(\cup_{C\in {A\cap B\brack \dim(A\cap B)-1,0}}(\mathcal{L}_{C}\setminus\mathcal{L}_{A\cap B})\right).
\end{align}
Let $X\in {A\cap L\brack t,0}_C$ and $Y\in {B\cap L\brack t,0}_C$. Then $C\subseteq X\cap B\subseteq A\cap L\cap B=C$ and $C\subseteq Y\cap A\subseteq B\cap L\cap A=C$. Hence, \begin{align}\label{t-1_t-2}
X\cap B=Y\cap A=X\cap Y=C~~\text{and}~~\dim(X+Y) =2t-\dim C\geq 2t-\dim (A\cap B).
\end{align}
We have
\begin{align*} 
\mathcal{L}_{A\cap B}=\cup_{X\in{A\brack t,0}_{A\cap B};
Y\in{B\brack t,0}_{A\cap B}}\mathcal L_{X+Y},
\end{align*}
and so
\begin{align}\label{|LAB|}
|\mathcal{L}_{A\cap B}|\leq \left|{A\brack t,0}_{A\cap B}\right|\left|{B\brack t,0}_{A\cap B}\right|\max_{H\in {A+B\brack 2t-\dim(A\cap B) ,0}} |\mathcal{L}_H|=(\theta_{t+1-\dim(A\cap B)})^2\max_{H\in {A+B\brack 2t-\dim(A\cap B),0}}|\mathcal{L}_H|.
\end{align}
Moreover, fix $C\subseteq A\cap B$ with $\dim C=\dim(A\cap B)-1$. For every $L\in \mathcal{L}_C\setminus \mathcal{L}_{A\cap B}$, we have $L\cap A\cap B=C$. Thus,
\begin{align*} 
\mathcal{L}_C\setminus\mathcal{L}_{A\cap B}= \bigcup_{\substack{X\in{A\brack t,0}_C,~X\cap B=C\\
Y\in{B\brack t,0}_C,~Y\cap A=C}}\left(\mathcal{L}_{X+Y}\setminus\mathcal{L}_{A\cap B}\right).
\end{align*}
By Lemma~\ref{|N'|}, we have
\begin{align*}
\left|\left\{X\in{A\brack t,0}_C : X\cap B=C\right\}\right| =\left|\left\{Y\in{B\brack t,0}_C : Y\cap A=C\right\}\right|=q^{t-\dim C},
\end{align*}
and so
\begin{align}\label{C_AcapB_X+Y}
|\mathcal{L}_C\setminus \mathcal{L}_{A\cap B}| \leq \sum_{\substack{X\in {A\brack t,0}_C,X\cap B=C\\Y\in {B\brack t,0}_C,Y\cap A=C}}|\mathcal{L}_{X+Y}\setminus \mathcal{L}_{A\cap B}|\leq q^{2(t-\dim C)} \max_{U\in {A+B\brack 2t-\dim C,0}} |\mathcal{L}_{U}|.
\end{align}

(iia) Since $\dim(A\cap B)=t$ and $A\cap B\subseteq A$, we have $|\mathcal{L}_{A\cap B}|\leq \max_{H\in {A\brack t,0}}|\mathcal{L}_H|$. For each $C\in {A\cap B\brack t-1,0}$, \eqref{C_AcapB_X+Y} gives $|\mathcal{L}_C\setminus \mathcal{L}_{A\cap B}| \leq q^2\max_{U\in {A+B\brack t+1,0}}|\mathcal{L}_U|$. It follows from \eqref{AcapB+C} that (iia) holds.

(iib) Since $\dim(A\cap B)=t-1$, \eqref{|LAB|} gives $|\mathcal{L}_{A\cap B}|\leq (q+1)^2\max_{H\in {A+B\brack t+1,0}}|\mathcal{L}_H|$. If $t=1$, then $A\cap B=\{0\}$ and $\mathcal{L}=\mathcal{L}_{A\cap B}$, and the conclusion follows. Hence, $t\geq 2$. For each $C\in {A\cap B\brack t-2,0}$, \eqref{C_AcapB_X+Y} gives $|\mathcal{L}_C\setminus \mathcal{L}_{A\cap B}| \leq q^4\max_{U\in {A+B\brack t+2,0}} |\mathcal{L}_{U}|$. It follows from \eqref{AcapB+C} that (iib) holds.

This completes the proof.$\qed$

Let $x$ and $y$ be positive integers with $t\leq y\leq k$, and denote
\begin{align}\label{g}
g(x,y)=xq^{\ell(k-t-1)} +{y\brack t}q^3\theta_{k-t}\theta_{k-t-1}q^{\ell(k-t-2)}.
\end{align}
It is clear that $g(x,y)$ is increasing in $x$ for fixed $y$.

Let $x$, $y$, $z$ and $w$ be integers with $0\leq y\leq x\leq k$, $t\leq z\leq w+1$ and $t-1\leq w\leq k-1$. Set
\begin{align}\label{v-x-y-z-w}
v(x,y,z,w)={x\brack y}\prod_{j=z}^{w}q^{j-t+1} \theta_{k-j}={x\brack y} \frac{q^{(w-z+1)(k-t+1)}}{(q-1)^{w-z+1}} \prod_{j=k-w}^{k-z}(1-q^{-j}).
\end{align}

\begin{lem}\label{FAG<tq}
Let $S\in {V\brack s,0}$ with $t\leq s\leq k$. Then the following hold.
\begin{enumerate}[\rm(i)]
  \item If $t\leq s\leq \tau_t(\mathcal{G})$, then $|\mathcal{F}_S|\leq q^{\ell(k-\tau_t(\mathcal{G}))} \prod_{j=s}^{\tau_t(\mathcal{G})-1}q^{j-t+1}\theta_{k-j}$.
  \item If $\tau_t(\mathcal{G})\leq s\leq k$, and $S$ is not a $t$-cover of $\mathcal{G}$, then $|\mathcal{F}_S|\leq \theta_{k-s}q^{\ell(k-s-1)+s-t+1}$.
  \item $|\mathcal{F}|\leq v(\tau_t(\mathcal{F}), t, t, \tau_t(\mathcal{G})-1) q^{\ell(k-\tau_t(\mathcal{G}))}$. Moreover, $|\mathcal{F}|\leq g(|\mathcal{T}_g|, \tau_t(\mathcal{F}))$ if $\tau_t(\mathcal{G})=t+1$.
\end{enumerate}
\end{lem}
\proof For $t\leq j\leq k-1$, we have
\begin{align}\label{<elll}
q^{j-t+1}\theta_{k-j}=\theta_{k-t+1}-\theta_{j-t+1}
<\theta_{k-t+1}<q^{\ell}.
\end{align}

(i) We use  decreasing induction on $s$. If $s=\tau_t(\mathcal{G})$, then Lemma~\ref{|N'|} gives $|\mathcal{F}_S|\leq q^{\ell(k-\tau_t(\mathcal{G}))}$. Suppose that $s<\tau_t(\mathcal{G})$ and that the conclusion holds for every $(s+1,0)$-subspace.
If $\mathcal F_S=\emptyset$, then the conclusion is immediate. Assume that $\mathcal F_S\neq \emptyset$. Then $S$ is not a $t$-cover of $\mathcal{G}$. Let $G_0\in \mathcal{G}$ such that $\dim(S\cap G_0)=r<t$. Since $G_0$ is a $t$-cover of $\mathcal{F}$ of type $(k,0)$, Lemma~\ref{BS<BR} gives $R\in {S+G_0\brack s+1,0}_S$ such that
$$|\mathcal{F}_S|\leq \left(\theta_{t-r}\right)^{-1} q^{s-r}\theta_{k-s} \left|\mathcal{F}_R\right|\leq q^{s-t+1}\theta_{k-s} \left|\mathcal{F}_R\right|$$ from Lemma~\ref{q<q}~(ii). The induction hypothesis gives
\begin{align*}
|\mathcal{F}_S|&\leq q^{s-t+1}\theta_{k-s} \cdot q^{\ell(k-\tau_t(\mathcal{G}))} \prod_{j=s+1}^{\tau_t(\mathcal{G}) -1}q^{j-t+1}\theta_{k-j} =q^{\ell(k-\tau_t(\mathcal{G}))} \prod_{j=s}^{\tau_t(\mathcal{G}) -1}q^{j-t+1}\theta_{k-j}.
\end{align*}
This proves (i).

(ii) If $s=k$ or $\mathcal{F}_S=\emptyset$, then $|\mathcal{F}_S|=0$, and the conclusion is immediate. Assume that $\tau_t(\mathcal{G})\leq s\leq k-1$ and $\mathcal{F}_S\neq\emptyset$.
Since $S$ is not a $t$-cover of $\mathcal{G}$, there exists $G_0\in \mathcal{G}$ with $\dim(S\cap G_0)=r<t$.
Then Lemma~\ref{BS<BR} gives $R\in {S+G_0\brack s+1,0}_S$ such that
$$|\mathcal{F}_S|\leq \frac{q^{s-r}\theta_{k-s}} {\theta_{t-r}} \left|\mathcal{F}_R\right|.$$
Lemma~\ref{|N'|} gives $\left|\mathcal{F}_R\right|\leq q^{\ell(k-s-1)}$ and $\theta_{t-r}\geq q^{t-r-1}$, and so (ii) follows.

(iii) Let $A\in \mathcal{T}_f$. Then $\mathcal{F}=\cup_{H\in {A\brack t}}\mathcal{F}_H$. Let $H_0\in {A\brack t}$ such that $|\mathcal{F}_{H_0}|=\max_{H\in {A\brack t}}|\mathcal{F}_H|$. Then $|\mathcal{F}|\leq {\tau_t(\mathcal{F})\brack t}|\mathcal{F}_{H_0}|$. If $\tau_t(\mathcal{G})=t$, then $|\mathcal{F}_{H_0}|\leq q^{\ell(k-t)}$.
If $\tau_t(\mathcal{G})\geq t+1$, then (i) gives $$|\mathcal{F}_{H_0}|\leq q^{\ell(k-\tau_t(\mathcal{G}))} \prod_{j=t}^{\tau_t(\mathcal{G})-1}q^{j-t+1}\theta_{k-j}.$$
Therefore,  the former part of (iii) follows.

Suppose that $\tau_t(\mathcal{G})=t+1$.
Let $\mathcal{F}^{\prime}$ be the collection of all members of $\mathcal{F}$ that do not contain any elements of $\mathcal{T}_g$. Then $\mathcal{F}=\left(\cup_{B\in \mathcal{T}_g}\mathcal{F}_B\right)\cup \mathcal{F}'$. It follows from Lemma~\ref{|N'|} that
$$|\mathcal{F}|\leq |\mathcal{T}_g|q^{\ell(k-t-1)} +|\mathcal{F}'|.$$
If $\mathcal{F}'=\emptyset$, the conclusion holds trivially. In the following, assume that $\mathcal{F}'\neq\emptyset$. If $k=t+1$, then $\mathcal{F}\subseteq \mathcal{T}_g$, and so
$\mathcal{F}'=\emptyset$, a contradiction. Hence $k\geq t+2$.

Since $\dim(F\cap A)\geq t$ for all $F\in \mathcal{F}$, we have $\mathcal{F}'=\cup_{U\in {A\brack t,0}}\mathcal{F}'_{U}$. Let $U_1\in {A\brack t,0}$ such that $|\mathcal{F}'_{U_1}|=\max_{U\in {A\brack t,0}}|\mathcal{F}'_{U}|$. Then $\mathcal{F}'_{U_1}\neq \emptyset$ and $|\mathcal{F}'|\leq {\tau_t(\mathcal{F})\brack t}|\mathcal{F}'_{U_1}|$, and it suffices to prove that $|\mathcal{F}'_{U_1}|\leq q^3\theta_{k-t}\theta_{k-t-1}q^{\ell(k-t-2)}$.

Since $\dim U_1=t<\tau_t(\mathcal{G})$, there exists $G_1\in \mathcal{G}$ such that $\dim(U_1\cap G_1)=r<t$. By Lemma~\ref{BS<BR}, we obtain $U_2\in {U_1+G_1\brack t+1,0}_{U_1}$ such that
$$|\mathcal{F}'_{U_1}|\leq \frac{q^{t-r}\theta_{k-t}}{\theta_{t-r}}
|\mathcal{F}'_{U_2}|.$$
It is clear that $\mathcal{F}'_{U_2}\neq \emptyset$ and $U_2$ is not a $t$-cover of $\mathcal{G}$. Then (ii) and Lemma~\ref{q<q}~(ii) give
\begin{align*}
|\mathcal{F}'_{U_1}| & \leq q\theta_{k-t} |\mathcal{F}'_{U_2}|\leq q\theta_{k-t} |\mathcal{F}_{U_2}|\leq q^3\theta_{k-t}\theta_{k-t-1} q^{\ell(k-t-2)},
\end{align*}
and so (iii) holds.

This completes the proof. $\qed$

\subsection{Fingerprints}\label{Fingerprint}

\begin{lem}\label{fingerprint}
Let $\mathcal{S}$ and $\mathcal{T}$ be nonempty cross $t$-intersecting families of subspaces of $V$ that intersect $W$ in $\{0\}$. Then there exists a pair of cross $t$-intersecting families $(\mathcal{S}^*,\mathcal{T}^*)$ of subspaces of $V$ that intersect $W$ in $\{0\}$, called a fingerprint of $(\mathcal{S},\mathcal{T})$, satisfying the following:
\begin{enumerate}[\rm(i)]
  \item each member of $\mathcal{S}^*$ $(\text{of}~\mathcal{T}^*)$ is contained in some member of $\mathcal{S}$ $(\text{of}~\mathcal{T})$;
  \item every member of $\mathcal{S}$ $(\text{of}~\mathcal{T})$ contains some member of $\mathcal{S}^*$ $(\text{of}~\mathcal{T}^*)$;
  \item every member of $\mathcal{S}^*$ $(\text{of}~\mathcal{T}^*)$ is a minimal $t$-cover of $\mathcal{T}^*$ $(\text{of}~\mathcal{S}^*)$.
\end{enumerate}
\end{lem}
\proof For each $S\in \mathcal{S}$, choose an inclusion-minimal subspace $S^*\subseteq S$ that is a $t$-cover of $\mathcal{T}$, and let $\mathcal{S}^*$ be the family of all chosen subspaces. Since $\mathcal{S}\neq \emptyset$ and every $S\in \mathcal{S}$ is a $t$-cover of $\mathcal{T}$, we have $\mathcal{S}^*\neq \emptyset$.
For each $T\in \mathcal{T}$, choose an inclusion-minimal subspace $T^*\subseteq T$ that is a $t$-cover of $\mathcal{S}^*$, and let $\mathcal{T}^*$ be the family of all chosen subspaces. Since $\mathcal{T}\neq \emptyset$ and every $T\in \mathcal{T}$ is a $t$-cover of $\mathcal{S}^*$, we have $\mathcal{T}^*\neq \emptyset$. Each member of $\mathcal{S}^*$ is a $t$-cover of $\mathcal{T}^*$ by construction. Since each member of $\mathcal{T}$ contains a member of $\mathcal{T}^*$, every $t$-cover of $\mathcal{T}^*$ is also a $t$-cover of $\mathcal{T}$. Thus each member of $\mathcal{S}^*$ is a minimal $t$-cover of $\mathcal{T}^*$. Thus, this lemma follows.$\qed$

Let $\mathcal{F}$ and $\mathcal{G}$ be nonempty maximal cross $t$-intersecting families. It follows from Lemmas~\ref{MFMG} and \ref{fingerprint} that $(\mathcal{M}(\mathcal{G}),\mathcal{M}(\mathcal{F}))$ is a fingerprint of $(\mathcal{F},\mathcal{G})$. Set $(\mathcal{S}_0, \mathcal{T}_0) =(\mathcal{M}(\mathcal{G}),\mathcal{M}(\mathcal{F})).$ Then $(\mathcal{F},\mathcal{G}) =(\mathcal{F}_{\mathcal{S}_0}, \mathcal{G}_{\mathcal{T}_0})$.
We define the following procedure. At an existing stage $i$, define
$$\mathcal{X}_i=\{S\in \mathcal{S}_i : \dim S=k-i\}~~~~\text{and}~~~~\mathcal{Y}_i=\{T\in \mathcal{T}_i : \dim T=k-i\}.$$
If $\mathcal{S}_i=\mathcal{X}_i$ or $\mathcal{T}_i=\mathcal{Y}_i$, stop and write $\alpha=i$. Otherwise, apply Lemma~\ref{fingerprint} to the nonempty families $\mathcal{S}_i\setminus\mathcal{X}_i$ and $\mathcal{T}_i\setminus\mathcal{Y}_i$ to obtain a fingerprint $(\mathcal{S}_{i+1},\mathcal{T}_{i+1})$ of $(\mathcal{S}_i\setminus\mathcal{X}_i, \mathcal{T}_i\setminus\mathcal{Y}_i)$.

At stage $i$, every member of $\mathcal S_i\cup\mathcal T_i$ has dimension at least $t$ and at most $k-i$. If the procedure reaches stage $i=k-t$, then every member has dimension $t$, and hence $(\mathcal S_i,\mathcal T_i)=(\mathcal X_i,\mathcal Y_i)$. Therefore, the procedure stops at some stage $\alpha\le k-t$.

\begin{lem}\label{CLXXt}
With the notation of the preceding procedure, the following hold at every existing stage $i$ with $0\leq i\leq k-t$.
\begin{enumerate}[\rm(i)]
  \item $\mathcal{F}\subseteq \left(\cup_{j=0}^{i-1}\mathcal{F}_{\mathcal{X}_j}\right)\cup \mathcal{F}_{\mathcal{S}_i}$ and $\mathcal{G}\subseteq \left(\cup_{j=0}^{i-1}\mathcal{G}_{\mathcal{Y}_j}\right)\cup \mathcal{G}_{\mathcal{T}_i}$.
  \item If $\mathcal{L}=\{L\in \mathcal{S}_i : \dim L=r\}$ and  $Z\in {V\brack z,0}$ with $t\leq z\leq r$, then $|\mathcal{L}_Z|\leq (\theta_{k-t+1-i})^{r-z}$.
  \item If $C_0\in \mathcal{T}_0$ with $\dim C_0\leq k-i$, then there exists $C_i\in \mathcal{T}_i$ such that $C_i\subseteq C_0$.
  \item If $C$ is a $t$-cover of $\mathcal{X}_i$ with type $(c,0)$, then
      $|\mathcal{X}_i|\leq {c\brack t}(\theta_{k-t+1-i})^{k-t-i}.$
\end{enumerate}
\end{lem}
\proof (i) We use induction on $i$. If $i=0$, then Lemma~\ref{MFMG}~(i) gives $\mathcal{F}=\mathcal{F}_{\mathcal{S}_0}$ and $\mathcal{G}=\mathcal{G}_{\mathcal{T}_0}$.
Suppose that $i\geq 1$ is an existing stage and that the conclusion holds at stage $i-1$.
Let $F\in \mathcal{F}_{\mathcal{S}_{i-1}}$. Then there exists $S\in \mathcal{S}_{i-1}$ such that $S\subseteq F$.
If $S\in \mathcal{X}_{i-1}$, then $F\in \mathcal{F}_{\mathcal{X}_{i-1}}$. If $S\in \mathcal{S}_{i-1}\setminus\mathcal{X}_{i-1}$, then Lemma~\ref{fingerprint} gives $S'\in \mathcal{S}_{i}$ such that $S'\subseteq S$, and so $F\in \mathcal{F}_{\mathcal{S}_{i}}$.
Hence, $\mathcal{F}_{\mathcal{S}_{i-1}}\subseteq \mathcal{F}_{\mathcal{X}_{i-1}}\cup \mathcal{F}_{\mathcal{S}_{i}}$. By the induction hypothesis,
$$\mathcal{F}\subseteq \left(\cup_{j=0}^{i-2}\mathcal{F}_{\mathcal{X}_{j}}\right) \cup \mathcal{F}_{\mathcal{S}_{i-1}}\subseteq \left(\cup_{j=0}^{i-1}\mathcal{F}_{\mathcal{X}_{j}}\right) \cup \mathcal{F}_{\mathcal{S}_{i}}.$$
Similarly, $\mathcal{G}\subseteq \cup_{j=0}^{i-1}\mathcal{G}_{\mathcal{Y}_j}\cup \mathcal{G}_{\mathcal{T}_i}$, and (i) holds.

(ii) We use induction on $r-z$. If $\mathcal{L}_Z=\emptyset$ or $r-z=0$, then the conclusion is trivial.
Suppose that $\mathcal{L}_Z\neq \emptyset$ and $r-z>0$. Then $\mathcal{L}_Z\subseteq {V\brack r,0}$ and $Z$ is not a $t$-cover of $\mathcal{T}_i$. Let $T\in \mathcal{T}_i$ such that $\dim(Z\cap T)=a<t$. We have $T$ is a $t$-cover of $\mathcal{L}$. By Lemma~\ref{BS<BR}, there exists $R\in {Z+T\brack z+1,0}_Z$ such that
$$|\mathcal{L}_Z|\leq \frac{\theta_{\dim T-a}}{\theta_{t-a}} |\mathcal{L}_R|.$$
It follows from $\dim T\leq k-i$ and $t-a\geq 1$
that
$$\frac{\theta_{\dim T-a}}{\theta_{t-a}} =q^{\dim T-t}+\frac{q^{\dim T-t}-1} {q^{t-a}-1}\leq q^{\dim T-t}+\frac{q^{\dim T-t}-1} {q-1}\leq \theta_{k-i-t+1}.$$
By the induction hypothesis, we obtain (ii).

(iii) If $i=0$, then the conclusion holds. Let $0\leq j<i$. Suppose that there exists $C_j\in \mathcal{T}_j$ such that $C_j\subseteq C_0$. Then
$\dim C_j\leq \dim C_0\leq k-i<k-j,$
and so $C_j\in \mathcal{T}_j\setminus \mathcal{Y}_j$. There exists $C_{j+1}\in \mathcal{T}_{j+1}$ such that $C_{j+1}\subseteq C_j\subseteq C_0$. Starting with $C_0$, induction on $j$ yields (iii).

(iv) Since $C$ is a $t$-cover of $\mathcal{X}_i$, each member of $\mathcal{X}_i$ contains a $t$-subspace of $C$. Hence, (ii) gives
$$|\mathcal{X}_i|\leq \sum_{H\in{C\brack t,0}}|(\mathcal{X}_i)_H|\leq {c\brack t}(\theta_{k-i-t+1})^{k-i-t},$$
and so (iv) holds.$\qed$

\begin{lem}\label{X_0<T-F-prod}
Let $\mathcal F,\mathcal G$ be nonempty maximal cross $t$-intersecting families. Then
$|\mathcal{X}_0|\leq v(\tau_t(\mathcal{F}), t,t,k-1).$
\end{lem}
\proof Let $A\in \mathcal{T}_f$. By Lemma~\ref{MFMG}~(ii), we have $A$ is a $t$-cover of $\mathcal{X}_0$. Then $\mathcal{X}_0=\cup_{H\in {A\brack t}}
(\mathcal{X}_0)_H$, and so $$|\mathcal{X}_0|\leq {\tau_t(\mathcal{F})\brack t} \max_{H\in {A\brack t}} |(\mathcal{X}_0)_H|.$$
It suffices to prove the following claim.

\textbf{Claim.} For each $S\in{V\brack x,0}$ with $t\leq x\leq k$, we have $|(\mathcal{X}_0)_{S}| \leq \prod_{j=x}^{k-1} q^{j-t+1}\theta_{k-j}.$
We prove the claim by induction on $k-x$. If $k-x=0$, then the conclusion is immediate.
Suppose that $k-x>0$ and that the claim holds for each $(x+1,0)$-subspace. If $(\mathcal{X}_0)_{S}= \emptyset$, then the conclusion is immediate.
Suppose that $(\mathcal{X}_0)_{S}\neq \emptyset$, and let $X\in(\mathcal{X}_0)_{S}$. Since $X$ is a minimal $t$-cover of $\mathcal{G}$ and $S\subsetneq X$, we have $S$ is not a $t$-cover of $\mathcal{G}$. Thus there exists $G\in \mathcal{G}$ such that $\dim(S\cap G)=r<t$. From every member of $\mathcal{X}_0$ is a $t$-cover of $\mathcal{G}$, it follows that $G$ is a $t$-cover of $\mathcal{X}_0$. By
Lemma~\ref{BS<BR}, we obtain a subspace $R\in {S+G\brack x+1,0}_S$ such that
$$|(\mathcal{X}_0)_{S}|\leq \frac{q^{x-r}\theta_{k-x}}{\theta_{t-r}} |(\mathcal{X}_0)_R|\leq q^{x-t+1}\theta_{k-x} |(\mathcal{X}_0)_R|,$$
where the second inequality follows from Lemma~\ref{q<q}~(ii). Hence, the induction hypothesis proves the claim.

Taking $x=t$ in the claim completes the proof.$\qed$

\begin{lem}\label{2_t+1_X_i<T_3+q2T}
Suppose that $i=k-t-2$ is an existing stage and $\mathcal{T}_i$ contains two distinct $(t+1,0)$-subspaces. Then $|\mathcal{X}_i|\leq \theta_{3}(\theta_{3}+q^2\theta_{t})$.
\end{lem}
\proof If $|\mathcal{X}_i|=0$, then the conclusion holds. Let $A,B\in \mathcal{T}_i\cap {V\brack t+1,0}$ be distinct subspaces.
Since $\mathcal{S}_i$ and $\mathcal{T}_i$ are cross $t$-intersecting, both $A$ and $B$ are $t$-covers of $\mathcal{X}_i$. By $i=k-t-2$, we obtain $k-i=t+2$, and so $\mathcal{X}_i\subseteq {V\brack t+2}$.
Let $L\in \mathcal{X}_i$, $X\in {L\cap A\brack t,0}$ and $Y\in {L\cap B\brack t,0}$. Then
$$t+2=\dim L\geq \dim(X+Y)=2t-\dim(X\cap Y)\geq 2t-\dim(A\cap B).$$
It follows from $A\neq B$ that $t-2\leq \dim(A\cap B)\leq t$.
By Lemma~\ref{CLXXt}~(ii), we have
\begin{align}\label{maxtt+1t+2<th3}
 \max_{H\in {V\brack t,0}}|(\mathcal{X}_i)_H|\leq (\theta_{3})^2,~~~~\max_{H\in {V\brack t+1,0}}|(\mathcal{X}_i)_H|\leq \theta_{3}~~~~\text{and}~~~~\max_{H\in {V\brack t+2,0}}|(\mathcal{X}_i)_H|\leq 1.
\end{align}
Lemma~\ref{L<HtU}~(iia) and \eqref{maxtt+1t+2<th3} give
\begin{align}\label{AcapB=t}
|\mathcal{X}_i|\leq \theta_3(\theta_3+q^2\theta_{t})~~~~\text{if}~~~~\dim(A\cap B)=t.
\end{align}
Lemma~\ref{L<HtU}~(iib) and \eqref{maxtt+1t+2<th3} give
\begin{align}\label{AcapB=t-1}
|\mathcal{X}_i|\leq (q+1)^2\theta_3+q^4\theta_{t-1}~~~~\text{if}~~~~\dim(A\cap B)=t-1.
\end{align}
Suppose $\dim(A\cap B)=t-2$. Then
$$t+2=\dim L\geq \dim((L\cap A)+(L\cap B))\geq 2t-\dim(A\cap B)=t+2,$$
and so $\dim(L\cap A)=\dim(L\cap B)=t$, $L\cap A\cap B=A\cap B$ and $L=(L\cap A)+(L\cap B)$.
Hence,
\begin{align}\label{AcapB=t-2}
|\mathcal{X}_i|\leq \left|{A\brack t,0}_{A\cap B}\right|\left|{B\brack t,0}_{A\cap B}\right|= (\theta_{3})^2.
\end{align}
The lemma follows by comparing \eqref{AcapB=t}, \eqref{AcapB=t-1} and \eqref{AcapB=t-2}.$\qed$

\begin{lem}\label{F_X_i|-i<k-t-1}
At an existing stage $i$, where $0\leq i\leq k-t-1$, the following hold.
\begin{enumerate}[\rm(i)]
  \item $|\mathcal{F}_{\mathcal{X}_{i}}|\leq {\min\{\tau_t(\mathcal{F}),k-i\}\brack t}(\theta_{k-t-i+1})^{k-t-i} q^{\ell(k-\max\{\tau_t(\mathcal{G}),k-i\})} \prod_{u=k-i}^{\tau_t(\mathcal{G})-1}q^{u-t+1} \theta_{k-u}.$
  \item If $\alpha>i$, then $|\mathcal{F}_{\mathcal{X}_{i}}| \leq {\min\{\tau_t(\mathcal{F}), k-i-1\}\brack t} (\theta_{k-t-i+1})^{k-t-i}q^{\ell i}.$
\end{enumerate}
\end{lem}
\proof (i) Choose $C_i\in \mathcal{T}_i$ such that $\dim C_i\leq \min\{\tau_t(\mathcal{F}),k-i\}$. Indeed, since $\mathcal{T}_0=\mathcal{M}(\mathcal{F})$, there exists $C_0\in\mathcal T_0$ with $\dim C_0=\tau_t(\mathcal{F})$.
If $\tau_t(\mathcal{F})\leq k-i$, then Lemma~\ref{CLXXt}~(iii) gives $C_i\in \mathcal{T}_i$ such that $C_i\subseteq C_0$, and so $\dim C_i\leq \tau_t(\mathcal{F})$. If $\tau_t(\mathcal{F})> k-i$, then $\dim C_i\leq k-i$ for all $C_i\in \mathcal{T}_i$.
Since $\mathcal{X}_i$ and $\mathcal{T}_i$ are cross $t$-intersecting, by Lemma~\ref{CLXXt}~(ii), we have
\begin{align}\label{|Xi|}
|\mathcal{X}_i|\leq \sum_{H\in {C_i\brack t}}|(\mathcal{X}_i)_H|\leq {\dim C_i\brack t} (\theta_{k-t+1-i})^{k-t-i} \leq {\min\{\tau_t(\mathcal{F}),k-i\}\brack t}(\theta_{k-t-i+1})^{k-t-i}.
\end{align}

Let $X\in \mathcal{X}_i$. Then $\dim X=k-i$. Applying Lemma~\ref{FAG<tq}~(i) if $k-i<\tau_t(\mathcal{G})$, and Lemma~\ref{|N'|} if $t\leq \tau_t(\mathcal{G})\leq k-i$, we obtain
$$|\mathcal{F}_X|\leq q^{\ell(k-\max\{\tau_t(\mathcal{G}), k-i\})} \prod_{u=k-i}^{\tau_t(\mathcal{G})-1}q^{u-t+1}\theta_{k-u}.$$
It follows from $|\mathcal{F}_{\mathcal{X}_{i}}|\leq \sum_{X\in \mathcal{X}_{i}}|\mathcal{F}_X|$ and \eqref{|Xi|} that (i) holds.

(ii) Since $\alpha>i\geq 0$, we have $\mathcal{T}_0\setminus\mathcal{Y}_0\neq \emptyset$.
Let $C_0\in \mathcal{T}_0\setminus\mathcal{Y}_0$ with $\dim C_0=\tau_t(\mathcal{F})$. Then $\mathcal{T}_i\setminus\mathcal{Y}_i\neq \emptyset$.
If $\tau_t(\mathcal{F})\leq k-i-1$, then $\dim C_0=\tau_t(\mathcal{F})<k-i$. By Lemma~\ref{CLXXt}~(iii), there exists $C\in \mathcal{T}_i$ such that $C\subseteq C_0$, and so $\dim C\leq \tau_t(\mathcal{F})$. If $\tau_t(\mathcal{F})> k-i-1$, then there exists $C\in \mathcal{T}_i\setminus \mathcal{Y}_i$ with $\dim C\leq k-i-1$ from the definition of $\mathcal{Y}_i$. Thus, let $C\in \mathcal{T}_i$ such that $\dim C\leq \min\{\tau_t(\mathcal{F}), k-i-1\}$. Since $C$ is a $t$-cover of $\mathcal{X}_i$, Lemma~\ref{CLXXt}~(iv) gives
\begin{align}\label{X<C<min}
|\mathcal{X}_i|\leq {\dim C\brack t}(\theta_{k-t+1-i})^{k-t-i} \leq {\min\{\tau_t(\mathcal{F}), k-i-1\}\brack t} (\theta_{k-t-i+1})^{k-t-i}.
\end{align}
For every $X\in \mathcal{X}_i$, we have $\dim X=k-i$. It follows from Lemma~\ref{|N'|} and \eqref{X<C<min} that
\begin{align}\label{FXk-t-j<}
|\mathcal{F}_{\mathcal{X}_{i}}| \leq \sum_{X\in\mathcal{X}_i} |\mathcal{F}_X| \leq {\min\{\tau_t(\mathcal{F}), k-i-1\}\brack t} (\theta_{k-t-i+1})^{k-t-i}q^{\ell i},
\end{align}
and so (ii) holds.

This completes the proof.$\qed$

For $q=2$ and every integer $x$ with $t+1\leq x\leq k-1$, define
\begin{align}\label{u_0-x}
u_0(x)= 2^{-t(k-x)}\prod_{j=x-t+1}^{k-t}(1-2^{-j}) +\sum_{j=2}^{k-t-1} \frac{2^{-t(j-\min\{x-t,j-1\})} (\theta_{j+1})^{j}}{2^{j(k-t+1)} \prod_{r=1}^{\min\{x-t,j-1\}} (1-2^{-r})}.
\end{align}

\begin{lem}\label{chaohanglezenmeban}
Let $k\geq t+2$ and $\alpha\geq 1$. Then the following hold.
\begin{enumerate}[\rm(i)]
  \item If $k\geq t+3$ and $\ell\geq k+2+\delta_{2,q}$, then
      $\frac{\sum_{i=0}^{\min\{\alpha-1,k-t-2\}} |\mathcal{F}_{\mathcal{X}_i}|}{\max\{\theta_{t+2}, q\theta_{k-t}\} \cdot q^{\ell(k-t-1)}} < \frac{1}{6}.$
  \item If $q=2$, $\ell\geq k+1$, $\tau_t(\mathcal{F})\geq t+1$, $\tau_t(\mathcal{G})\geq t+1$ and $\alpha\geq k-t-1$, then $2^{-\ell(k-t)}\sum_{i=0}^{k-t-2} |\mathcal{F}_{\mathcal{X}_i}|\leq u_0(\tau_t(\mathcal{F}))$.
\end{enumerate}
\end{lem}
\proof Since $\mathcal{F}_{\mathcal{X}_0}=\mathcal{X}_0$, we have $\sum_{i=0}^{\min\{\alpha-1,k-t-2\}} |\mathcal{F}_{\mathcal{X}_i}|= |\mathcal{X}_0| +\sum_{i=1}^{\min\{\alpha-1,k-t-2\}} |\mathcal{F}_{\mathcal{X}_i}|.$
It follows from Lemmas~\ref{X_0<T-F-prod} and \ref{F_X_i|-i<k-t-1}~(ii) that
{\footnotesize\begin{align}\label{zong-no-2}
\sum_{i=0}^{\min\{\alpha-1,k-t-2\}} |\mathcal{F}_{\mathcal{X}_i}| \leq v(\tau_t(\mathcal{F}),t,t,k-1) +\sum_{i=1}^{\min\{\alpha-1,k-t-2\}} {\min\{\tau_t(\mathcal{F}), k-i-1\}\brack t} (\theta_{k-t-i+1})^{k-t-i}q^{\ell i}.
\end{align}}

(i) Since $\alpha\geq 1$, we have $\tau_t(\mathcal{F})\leq k-1$. By $\min\{\tau_t(\mathcal{F}), k-i-1\}\leq k-i-1$, it follows from \eqref{zong-no-2} and Lemma~\ref{long-ineq}~(i) that (i) holds.

(ii) Since $\alpha\geq k-t-1\geq 1$, we have $\min\{\alpha-1,k-t-2\}=k-t-2$ and $t+1\leq \tau_t(\mathcal{F})\leq k-1$.
Taking $q=2$ in \eqref{zong-no-2} and applying  Lemma~\ref{u0-estimates}~(iii), we obtain (ii).

This completes the proof.$\qed$

\begin{lem}\label{1<N<k-t-2andS_N=X_N}
Let $1\leq \alpha\leq k-t-2$ and $\mathcal{S}_{\alpha}=\mathcal{X}_{\alpha}$, and let $\mathcal{T}\subseteq \mathcal{T}_{\alpha}$. Suppose every member of $\mathcal{T}$ has dimension at least $r$, where $t\leq r\leq k-\alpha$. Then
\begin{align*} 
|\mathcal{G}_{\mathcal{T}}|\leq {k-\alpha\brack t} (\theta_{k-t+1-\alpha})^{r-t} q^{\ell(k-\max\{r,\tau_t(\mathcal{F})\})} \cdot\prod_{u=r}^{\tau_t(\mathcal{F})-1}q^{u-t+1}\theta_{k-u}.
\end{align*}
\end{lem}
\proof We first prove the following claim.

\textbf{Claim.} Let $U\in {V\brack x,0}$ with $t\leq x\leq k-\alpha$. Then
$$\sum_{R\in (\mathcal{T}_{\alpha})_U}(\theta_{k-t+1-\alpha})^{t-\dim R}\leq (\theta_{k-t+1-\alpha})^{t-x}.$$
If $(\mathcal{T}_{\alpha})_U=\emptyset$, the conclusion holds. Assume that $(\mathcal{T}_{\alpha})_U\neq\emptyset$.
We use decreasing induction on $x$. Recall that $\mathcal{T}_{\alpha}$ is an antichain. If $x=k-\alpha$ or $U\in \mathcal{T}_\alpha$, then $(\mathcal{T}_\alpha)_U=\{U\}$, and so
$$\sum_{R\in (\mathcal{T}_{\alpha})_U} (\theta_{k-t+1-\alpha})^{t-\dim R}=(\theta_{k-t+1-\alpha})^{t-x}.$$
Suppose $t\leq x\leq k-\alpha-1$.
Let $U\notin \mathcal{T}_{\alpha}$.
Since all members of $\mathcal{T}_{\alpha}$ are minimal $t$-covers of $\mathcal{S}_{\alpha}$, we know $U$ is not a $t$-cover of $\mathcal{S}_{\alpha}$, and so there exists $S\in \mathcal{S}_{\alpha}$ such that $\dim(U\cap S)=w<t$.
Let $R\in (\mathcal{T}_{\alpha})_U$. We have $U\cap S\subseteq R\cap S$ and $\dim(R\cap S)\geq t$. Hence, there exists $H\in {R\cap S\brack t,0}_{U\cap S}$ such that $U+H\subseteq R$. Therefore,
\begin{align}\label{U-sub-U+H}
(\mathcal{T}_{\alpha})_U\subseteq \cup_{H\in {S\brack t,0}_{U\cap S}}(\mathcal{T}_{\alpha})_{U+H}.
\end{align}
For each $H\in {S\brack t,0}_{U\cap S}$ with $(\mathcal{T}_{\alpha})_{U+H}\neq \emptyset$,
we have $U\cap H=U\cap S$, $U+H\in {V\brack x+t-w,0}$ and $x<x+t-w\leq k-\alpha$. The induction hypothesis gives
$$\sum_{R\in (\mathcal{T}_{\alpha})_{U+H}}(\theta_{k-t+1-\alpha})^{t-\dim R}\leq (\theta_{k-t+1-\alpha})^{t-(x+t-w)} =(\theta_{k-t+1-\alpha})^{w-x}.$$
If $H\in {S\brack t,0}_{U\cap S}$ with $(\mathcal{T}_{\alpha})_{U+H}= \emptyset$, then the inequality also holds.
Since $\mathcal{S}_\alpha=\mathcal{X}_\alpha$, we have $\dim S=k-\alpha$.
Then \eqref{U-sub-U+H} and Lemma~\ref{q<q}~(iii) give
\begin{align*}
\sum_{R\in (\mathcal{T}_\alpha)_U}(\theta_{k-t+1-\alpha})^{t-\dim R} \leq {k-\alpha-w\brack t-w}(\theta_{k-t+1-\alpha})^{w-x}\leq (\theta_{k-t+1-\alpha})^{t-x},
\end{align*}
and the claim holds.

Let $S\in \mathcal{S}_\alpha$. Then $S$ is a $t$-cover of $\mathcal{T}_\alpha$, and so
$\mathcal{T}_\alpha=\cup_{U\in {S\brack t,0}}(\mathcal{T}_\alpha)_U.$
Together with the Claim, we obtain
\begin{align*}
\sum_{x=t}^{k-\alpha}\frac{|\mathcal{T}_\alpha\cap{V\brack x,0}|} {(\theta_{k-t+1-\alpha})^{x-t}} &=\sum_{x=t}^{k-\alpha}\sum_{R\in \mathcal{T}_\alpha \cap{V\brack x,0}} (\theta_{k-t+1-\alpha})^{t-\dim R}\\
&=\sum_{R\in \mathcal{T}_\alpha}(\theta_{k-t+1-\alpha})^{t-\dim R}\\
&\leq \sum_{U\in {S\brack t,0}}\sum_{R\in (\mathcal{T}_\alpha)_U} (\theta_{k-t+1-\alpha})^{t-\dim R},
\end{align*}
and so
\begin{align}\label{yuan2.24}
\sum_{x=t}^{k-\alpha}\frac{|\mathcal{T}_\alpha\cap{V\brack x,0}|} {(\theta_{k-t+1-\alpha})^{x-t}}\leq {k-\alpha\brack t}.
\end{align}

Set $f_0(x)=(\theta_{k-t+1-\alpha})^{x-t} q^{\ell(k-\max\{x,\tau_t(\mathcal{F})\})} \prod_{u=x}^{\tau_t(\mathcal{F})-1}q^{u-t+1}\theta_{k-u}$. Then, for $t\leq x\leq k-\alpha-1$,
\begin{align*} 
\frac{f_0(x+1)}{f_0(x)} =\left\{
	\begin{array}{ll}
    \frac{\theta_{k-t+1-\alpha}}{q^{x-t+1}\theta_{k-x}}, &\text{if}~x<\tau_t(\mathcal{F}), \vspace{0.1cm}\\
    \theta_{k-t+1-\alpha}q^{-\ell},&\text{if}~x\geq \tau_t(\mathcal{F}).
	\end{array}
	\right.
\end{align*}
Since $\alpha\geq 1$ and $\ell\geq k$, we have $\frac{f_0(x+1)}{f_0(x)}<1$. Hence, $f_0(x)$ is decreasing in $x$.

We have
\begin{align}\label{G_T_N}
\mathcal{G}_{\mathcal{T}} =\cup_{x=r}^{k-\alpha}\cup_{U\in \mathcal{T}\cap {V\brack x,0}}\mathcal{G}_{U}.
\end{align}
It follows from \eqref{G_T_N},
Lemma~\ref{FAG<tq}~(i) when $x<\tau_t(\mathcal F)$, Lemma~\ref{|N'|} otherwise, the monotonicity of $f_0(x)$ in $x$, $\mathcal{T}\subseteq \mathcal{T}_\alpha$, and \eqref{yuan2.24} that
\begin{align*}
|\mathcal{G}_{\mathcal{T}}| &\leq \sum_{x=r}^{k-\alpha}\sum_{U\in \mathcal{T}\cap {V\brack x,0}}|\mathcal{G}_U|\\
&\leq \sum_{x=r}^{k-\alpha} \left|\mathcal{T}\cap {V\brack x,0}\right| q^{\ell(k-\max\{x,\tau_t(\mathcal{F})\})} \prod_{u=x}^{\tau_t(\mathcal{F})-1}q^{u-t+1}\theta_{k-u}\\
&=\sum_{x=r}^{k-\alpha}\frac{|\mathcal{T}\cap{V\brack x,0}|} {(\theta_{k-t+1-\alpha})^{x-t}}f_0(x) \leq {k-\alpha\brack t}f_0(r).
\end{align*}
This proves the lemma.$\qed$

\section{Upper bounds on $|\mathcal{F}||\mathcal{G}|$ under additional conditions}\label{the-upper-bound}

Let $x$ and $i$ be integers with $t\leq x\leq k$ and $0\leq i\leq k-t$. Set
\begin{align*}
u_1(x)&={\min\{x,k-i\}\brack t}q^{\ell(k-x)}\prod_{j=t}^{x-1}q^{j-t+1}\theta_{k-j},\\
u_2(x)&={x\brack t} q^{\ell(k-\max\{x,k-i\})} \prod_{j=k-i}^{x-1}q^{j-t+1}\theta_{k-j}.
\end{align*}

\begin{lem}\label{1-dec_2-inc-dec}
Let $k\geq t+1$ and $\ell\geq k+2+\delta_{2,q}$. Suppose $x$ and $i$ are integers with $t\leq x\leq k$ and $0\leq i\leq k-t$. Then the following hold.
\begin{enumerate}[\rm(i)]
  \item The function $u_1(x)$ is strictly decreasing in $x$.
  \item $u_2(x)\leq {k-i\brack t}q^{\ell i-|x-k+i|}$.
\end{enumerate}
\end{lem}
\proof For $t\leq x\leq k-1$, Lemma~\ref{q<q}~(ii) gives
\begin{align}\label{qt<x+1xt<T_t+1} 
q^t<\frac{{x+1\brack t}}{{x\brack t}}=q^t+\frac{q^t-1}{q^{x-t+1}-1} \leq \theta_{t+1}
~~~~\text{and}~~~~
\theta_{t+1}q^{x-t+1}\theta_{k-x}q^{-\ell}
< \frac{q^{k+2-\ell}}{(q-1)^2} \leq q^{-1}.
\end{align}

(i) For $t\leq x\leq k-1$, we have
\begin{align*}
\frac{{\min\{x+1,k-i\}\brack t}}{{\min\{x,k-i\}\brack t}}
=\left\{
	\begin{array}{ll} \frac{{x+1\brack t}}{{x\brack t}}, &\text{if}~x<k-i,\vspace{0.1cm}\\
    1,&\text{if}~x\geq k-i.
	\end{array}
	\right.
\end{align*}
It follows from \eqref{qt<x+1xt<T_t+1} that
$$\frac{u_1(x+1)}{u_1(x)}=\frac{{\min\{x+1,k-i\}\brack t}}{{\min\{x,k-i\}\brack t}}q^{x-t+1}\theta_{k-x}q^{-\ell}\leq \theta_{t+1}q^{x-t+1}\theta_{k-x}q^{-\ell}< q^{-1}<1.$$
Thus $u_1(x)$ is strictly decreasing in $x$.

(ii)
If $t\leq x\leq k-i$, then \eqref{qt<x+1xt<T_t+1} gives
\begin{align*}
\frac{u_2(x)}{{k-i\brack t}q^{\ell i}}=\frac{{x\brack t}}{{k-i\brack t}}=\prod_{j=x}^{k-i-1} \frac{{j\brack t}}{{j+1\brack t}}\leq q^{-t(k-i-x)} \leq q^{-|x-k+i|}.
\end{align*}
If $k-i\leq x\leq k$, then \eqref{qt<x+1xt<T_t+1} gives
\begin{align*}
\frac{u_2(x)}{{k-i\brack t}q^{\ell i}}
&=\frac{{x\brack t}}{{k-i\brack t}}q^{-\ell(x-k+i)} \prod_{j=k-i}^{x-1} q^{j-t+1}\theta_{k-j}\\ &=\prod_{j=k-i}^{x-1}\left( \frac{{j+1\brack t}}{{j\brack t}}q^{j-t+1} \theta_{k-j}q^{-\ell}\right)
\leq \prod_{j=k-i}^{x-1}q^{-1}= q^{-|x-k+i|}.
\end{align*}
Hence, $\frac{u_2(x)}{{k-i\brack t}q^{\ell i}}\leq q^{-|x-k+i|}$, this completes the proof.$\qed$

\begin{lem}\label{N<k-t-3-S_N=X_N}
Let $\ell\geq k+2+\delta_{2,q}$ and $1\leq \alpha\leq k-t-3$.
If $\mathcal{S}_\alpha=\mathcal{X}_\alpha$ and $\tau_t(\mathcal{F})\geq t+2$, then
{\small{$$\frac{|\mathcal{F}||\mathcal{G}|}{q^{2\ell(k-t-1)}}
\leq{t+2\brack t} q^{3} \theta_{k-t} \theta_{k-t-1} \left({k-1\brack t} \frac{\prod_{j=1}^{k-t} q^j\theta_{k-t+1-j} }{q^{\ell(k-t)}}
+\sum_{j=3}^{k-t-1} {t+j\brack t} \frac{(\theta_{j+1})^{j}}{q^{\ell j+|j-\tau_t(\mathcal{G})+t|} }\right).$$}}
\end{lem}
\proof It follows from Lemma~\ref{FAG<tq}~(iii) and symmetry of $\mathcal{F}$ and $\mathcal{G}$ that
\begin{align}\label{FAG<tq-iii-cite}
|\mathcal{G}|\leq v(\tau_t(\mathcal{G}), t, t, \tau_t(\mathcal{F})-1)q^{\ell(k-\tau_t(\mathcal{F}))}.
\end{align}
It follows from Lemma~\ref{CLXXt}~(i) and $\mathcal{S}_\alpha=\mathcal{X}_\alpha$ that $|\mathcal{F}|\leq \sum_{i=0}^{\alpha}|\mathcal{F}_{\mathcal{X}_i}|$, and so
\begin{align}\label{FG=F_0G+sumF_iG}
|\mathcal{F}||\mathcal{G}|\leq |\mathcal{F}_{\mathcal{X}_0}||\mathcal{G}| +\sum_{i=1}^{\alpha}|\mathcal{F}_{\mathcal{X}_{i}}||\mathcal{G}|.
\end{align}

Since $\alpha\geq 1$, we have $t+2\leq\tau_t(\mathcal{F})\leq k-1$. Since $\alpha\leq k-t-3$ and $\mathcal{S}_\alpha=\mathcal{X}_\alpha$, we have $t+3\leq \tau_t(\mathcal{G})\leq k-1$. Since $\mathcal{X}_0\subseteq {V\brack k,0}$, we have $\mathcal{F}_{\mathcal{X}_0}=\mathcal{X}_0$. It follows from Lemmas~\ref{X_0<T-F-prod} and \ref{1-dec_2-inc-dec}~(i) that
\begin{align}\label{X_0<T-F-prod-cite}
\frac{|\mathcal{F}_{\mathcal{X}_0}||\mathcal{G}| }{q^{2\ell(k-t-1)}}
\leq v(k-1,t,t,k-1)v(t+2,t,t,t+1)q^{-\ell(k-t)}
\end{align}
For $1\leq i\leq \alpha \leq k-t-3\leq k-t-1$, by Lemma~\ref{F_X_i|-i<k-t-1} and \eqref{FAG<tq-iii-cite}, we obtain $k\geq t+4$ and
\begin{align*}
|\mathcal{F}_{\mathcal{X}_{i}}||\mathcal{G}|\leq (\theta_{k-t-i+1})^{k-t-i}u_1(\tau_t(\mathcal{F})) u_2(\tau_t(\mathcal{G})).
\end{align*}
It follows from Lemma~\ref{1-dec_2-inc-dec} that
\begin{align}\label{F_X_i|-i<k-t-1-cite}
\frac{|\mathcal{F}_{\mathcal{X}_i}||\mathcal{G}| }{q^{2\ell(k-t-1)}}
\leq {t+2\brack t} {k-i\brack t} \frac{q^{3}\theta_{k-t} \theta_{k-t-1} (\theta_{k-t-i+1})^{k-t-i}} {q^{\ell(k-t-i)+|\tau_t(\mathcal{G})-k+i|}}.
\end{align}
Together with \eqref{FG=F_0G+sumF_iG}, \eqref{X_0<T-F-prod-cite} and \eqref{F_X_i|-i<k-t-1-cite}, the conclusion follows.$\qed$

Let $|\mathcal{H}_1(S)|=h_1(\ell,k;t+2,s)$ for $S\in {V\brack t+2,s}$, and $|\mathcal{H}_2(T,L,M)|=h_2(\ell,k,t)$. Then by the counting formulas for the Constructions~\ref{m1}--\ref{C2} in Section~\ref{per}, we have
\begin{align}
h_1(\ell,k;t+2,1)&=q^{\ell(k-t-1)+t+1}, \label{h_3}\\
h_1(\ell,k;t+2,0)&=\theta_{t+2}\cdot q^{\ell(k-t-1)} -\theta_{t+1}\cdot q^{\ell(k-t-2)+1},\label{h_1}\\
h_2(\ell,k,t)&=q^{\ell(k-t)}-\prod^{k-t}_{i=1}(q^\ell-q^i) +q^{k-t}(q^t-1).\label{h_2}
\end{align}

\begin{lem}\label{T_f-neq-T_g-1515}
Let $k\geq t+2$, $\ell\geq k+2+\delta_{2,q}$ and $\tau_t(\mathcal{F})=\tau_t(\mathcal{G})=t+1$. Suppose that $\tau_t(\mathcal{T}_f)\neq \tau_t(\mathcal{T}_g)$. Then $|\mathcal{F}||\mathcal{G}|<\max\left\{(h_1(\ell,k; t+2,0))^2,(h_2(\ell,k,t))^2\right\}$.
\end{lem}
\proof By Lemma~\ref{MFMG}~(ii), $\mathcal{T}_f$ and $\mathcal{T}_g$ are cross $t$-intersecting. Then $\tau_t(\mathcal{T}_f),\tau_t(\mathcal{T}_g)\in \{t,t+1\}$. By symmetry, assume that $\tau_t(\mathcal{T}_f)=t$ and $\tau_t(\mathcal{T}_g)=t+1$.
There exists $T\in {V\brack t,0}$ such that $\mathcal{T}_f\subseteq {V\brack t+1,0}_T$. Set $M_f=\sum_{A\in \mathcal{T}_f}A$. Since $\tau_t(\mathcal{T}_g)=t+1$, we have $\mathcal{T}_g\setminus (\mathcal{T}_g)_T\neq \emptyset$. Let $B\in \mathcal{T}_g\setminus (\mathcal{T}_g)_T$ and $A\in \mathcal{T}_f$. Then $\dim(T\cap B)\leq t-1$, and so
$$\dim(T\cap B)\geq \dim(T\cap (A\cap B))\geq 2t-\dim A\geq t-1.$$
Hence, $\dim(T\cap B)=t-1$, and so $A=T+(A\cap B)\subseteq T+B$. Therefore, $M_f\subseteq T+B$ and $\dim M_f\leq \dim(T+B)=t+2$, implies
\begin{align}\label{T_f<T_2}
|\mathcal{T}_f|\leq \left|{M_f\brack t+1,0}_T\right|\leq \theta_2.
\end{align}
Let $U\in {V\brack t+1,0}$. It follows from Lemmas~\ref{|N'|} and \ref{FAG<tq}~(ii) that
\begin{align}\label{G_Uq-<1-qT}
|\mathcal{G}_U| \leq \left\{
 \begin{array}{ll}	q^{\ell(k-t-1)} ,&\text{if}~U\in \mathcal{T}_f,\vspace{0.1cm}\\
 \theta_{k-t-1}q^{\ell(k-t-2)+2}, &\text{if}~U\notin \mathcal{T}_f.
 \end{array}
\right.
\end{align}

\textbf{Case~1.} $\mathcal{T}_g$ is $t$-intersecting.
Then Lemma~\ref{Z-t+2-01} gives a subspace $Z$ of type $(t+2,0)$ or $(t+2,1)$ such that $\mathcal{T}_g\subseteq {Z\brack t+1,0}$, and so
\begin{align}\label{T_g<Z-T_t+2}
|\mathcal{T}_g|\leq \left|{Z\brack t+1,0}\right|\leq \theta_{t+2}.
\end{align}

Let $G\in \mathcal{G}$. Then $\dim(G\cap Z)\geq t$. If $\dim(G\cap Z)=t$, then $t\leq \dim(G\cap B)=\dim(G\cap B\cap Z)\leq t$ for every $B\in \mathcal{T}_g$, and so $G\cap Z\subseteq B$, contrary to $\tau_t(\mathcal{T}_g)=t+1$. Hence, $\dim(G\cap Z)\geq t+1$, and thus $$\mathcal{G}=\left(\cup_{U\in{Z\brack t+1,0}\cap \mathcal{T}_f} \mathcal{G}_U\right) \cup \left(\cup_{U\in {Z\brack t+1,0}, U\notin\mathcal{T}_f} \mathcal{G}_U\right).$$
It follows from \eqref{T_f<T_2}, \eqref{G_Uq-<1-qT} and \eqref{T_g<Z-T_t+2} that
\begin{align}\label{Gq<T_2+T_t+2-T_2q}
|\mathcal{G}| \leq \left(\theta_2+(\theta_{t+2}-\theta_2) q^2\theta_{k-t-1} q^{-\ell}\right)q^{\ell(k-t-1)}.
\end{align}
Together with \eqref{T_g<Z-T_t+2}, \eqref{Gq<T_2+T_t+2-T_2q}, Lemmas~\ref{FAG<tq}~(iii) and \ref{2-q+1_2-2q+1}~(iv), we obtain
\begin{align*}
|\mathcal{F}||\mathcal{G}| &\leq g(\theta_{t+2},t+1)\cdot \left(\theta_2+(\theta_{t+2}-\theta_2) q^2\theta_{k-t-1} q^{-\ell}\right)q^{\ell(k-t-1)}\\ &< \max\left\{(h_1(\ell,k; t+2,0))^2,(h_2(\ell,k,t))^2\right\}.
\end{align*}

\textbf{Case~2.}  $\mathcal{T}_g$ is not $t$-intersecting. Let $A\in \mathcal{T}_f$ and $B_1,B_2\in \mathcal{T}_g$ such that $\dim(B_1\cap B_2)\leq t-1$. Then
$$t+1=\dim A\geq \dim((A\cap B_1)+(A\cap B_2))\geq 2t-\dim(B_1\cap B_2)\geq t+1.$$
Hence, $\dim(B_1\cap B_2)=t-1$, $B_1\cap B_2\subseteq A$, $\dim(A\cap B_1)=\dim(A\cap B_2)=t$ and $A=(A\cap B_1)+(A\cap B_2)\subseteq B_1+B_2$.
Let $G\in \mathcal{G}$, and set $C=G\cap B_1\cap B_2$. Then
$$t-1\geq \dim C=\dim((G\cap B_1)\cap (B_1\cap B_2))\geq t-2.$$
If $\dim C=t-1$, then $C=B_1\cap B_2$, and $G\in \mathcal{G}_{B_1\cap B_2}$. If $\dim C=t-2$, then $C\subseteq G$ and $B_1\cap B_2\nsubseteq G$, and thus $G\in \mathcal{G}_C\setminus \mathcal{G}_{B_1\cap B_2}$. Hence,
\begin{align*}
\mathcal{G}= \mathcal{G}_{B_1\cap B_2}\cup\left(\cup_{C\in {B_1\cap B_2\brack t-2}}(\mathcal{G}_C\setminus \mathcal{G}_{B_1\cap B_2})\right).
\end{align*}
This equality also holds when $t=1$, due to $B_1\cap B_2=\{0\}$ and $\mathcal{G}= \mathcal{G}_{B_1\cap B_2}$.
For $i\in\{1,2\}$, we have $C\subseteq G\cap B_i$ and $\dim(G\cap B_i)\geq t$.
Let $C_1\in {G\cap B_1\brack t,0}_C$ and $C_2\in {G\cap B_2\brack t,0}_C$. Then
\begin{align}\label{C_1+C_2=t+1_2}
C_1+C_2\subseteq G~~\text{and}~~\dim(C_1+C_2)=2t-\dim C=\left\{
 \begin{array}{ll}
 t+1,&\text{if}~G\in \mathcal{G}_{B_1\cap B_2},\vspace{0.1cm}\\
 t+2,&\text{if}~G\in \mathcal{G}\setminus \mathcal{G}_{B_1\cap B_2}.
	\end{array}
	\right.
\end{align}

First, consider $\mathcal{G}_{B_1\cap B_2}$. By \eqref{C_1+C_2=t+1_2}, we have
$$\mathcal{G}_{B_1\cap B_2}=\bigcup_{C_1\in {B_1\brack t,0}_{B_1\cap B_2},~ C_2\in {B_2\brack t,0}_{B_1\cap B_2}}\mathcal{G}_{C_1+C_2} ~~~~\text{and}~~~~
\dim(C_1+C_2)=t+1,$$
and so
\begin{align*}
|\mathcal{G}_{B_1\cap B_2}|\leq \sum_{\substack{C_1\in {B_1\brack t,0}_{B_1\cap B_2},C_2\in {B_2\brack t,0}_{B_1\cap B_2}\\
C_1+C_2\in \mathcal{T}_f}} |\mathcal{G}_{C_1+C_2}| +\sum_{\substack{C_1\in {B_1\brack t,0}_{B_1\cap B_2},C_2\in {B_2\brack t,0}_{B_1\cap B_2}\\
C_1+C_2\notin \mathcal{T}_f}} |\mathcal{G}_{C_1+C_2}|.
\end{align*}
Together with \eqref{G_Uq-<1-qT}, we obtain
\begin{align}\label{G_BB<T_f+T_22-T_f}
|\mathcal{G}_{B_1\cap B_2}|\leq\left(|\mathcal{T}_f| +((\theta_{2})^2-|\mathcal{T}_f|) q^2\theta_{k-t-1}q^{-\ell}\right) q^{\ell(k-t-1)}.
\end{align}

Next, consider $\mathcal{G}\setminus \mathcal{G}_{B_1\cap B_2}$. Let $C\in {B_1\cap B_2\brack t-2,0}$ and $G\in \mathcal{G}_C\setminus \mathcal{G}_{B_1\cap B_2}$. Since $C\subseteq C_i\cap B_j\subseteq G\cap B_1\cap B_2=C$ for $\{i,j\}=\{1,2\}$, we have $C_1\cap B_2=C_2\cap B_1=C_1\cap C_2=C$. By \eqref{C_1+C_2=t+1_2}, we obtain
$$\mathcal{G}_C\setminus \mathcal{G}_{B_1\cap B_2}=\bigcup_{\substack{ C_1\in{B_1\brack t,0},~C_1\cap B_2=C
\\
C_2\in {B_2\brack t,0},~C_2\cap B_1=C}} (\mathcal{G}_{C_1+C_2} \setminus \mathcal{G}_{B_1\cap B_2})~~~~\text{where} ~~~~\dim(C_1+C_2)=t+2.$$
By Lemma~\ref{|N'|}, we have $|\mathcal{G}_{C_1+C_2} \setminus\mathcal{G}_{B_1\cap B_2}| \leq |\mathcal{G}_{C_1+C_2}|\leq q^{\ell(k-t-2)}$, and so
$$|\mathcal{G}_C\setminus \mathcal{G}_{B_1\cap B_2}|\leq \sum_{\substack{ C_1\in{B_1\brack t,0},~C_1\cap B_2=C
\\
C_2\in {B_2\brack t,0},~C_2\cap B_1=C}} |\mathcal{G}_{C_1+C_2}| \leq q^{\ell(k-t-2)+4}.$$
Hence,
\begin{align}\label{G-G_BB<q4-T}
|\mathcal{G}\setminus \mathcal{G}_{B_1\cap B_2}|\leq \sum_{C\in {B_1\cap B_2\brack t-2,0}}|\mathcal{G}_C\setminus \mathcal{G}_{B_1\cap B_2}|
\leq \theta_{t-1}q^{\ell(k-t-2)+4}.
\end{align}
We have $\theta_{t-1}=0$ if $t=1$, and the left side of \eqref{G-G_BB<q4-T} is $0$.
It follows from \eqref{G_BB<T_f+T_22-T_f}, \eqref{G-G_BB<q4-T} and  Lemma~\ref{FAG<tq}~(iii) that
\begin{align}\label{FG<g-T_f-T_g}
|\mathcal{F}||\mathcal{G}| \leq g(|\mathcal{T}_g|, t+1) \left(|\mathcal{T}_f| +((\theta_{2})^2-|\mathcal{T}_f|) q^2\theta_{k-t-1}q^{-\ell} +\theta_{t-1} q^{4-\ell}\right)q^{\ell(k-t-1)}.
\end{align}

Finally, we derive upper bounds for $|\mathcal{T}_g|$.
For every $H\in {V\brack t,0}$, Lemma~\ref{new-lemma}~(iii) gives
\begin{align}\label{T_g-H<qT_k-t}
|(\mathcal{T}_g)_H|\leq q\theta_{k-t}.
\end{align}
If $|\mathcal{T}_f|=1$, write $\mathcal{T}_f=\{A\}$, then \eqref{T_g-H<qT_k-t} gives
$|\mathcal{T}_g|\leq \sum_{H\in {A\brack t,0}}|(\mathcal{T}_g)_H|\leq q\theta_{t+1}\theta_{k-t}.$ It follows from \eqref{FG<g-T_f-T_g} and Lemma~\ref{2-q+1_2-2q+1}~(vi) that $|\mathcal{F}||\mathcal{G}|< \max\left\{(h_1(\ell,k; t+2,0))^2,(h_2(\ell,k,t))^2\right\}$, and so the conclusion holds.

Suppose that $|\mathcal{T}_f|\geq 2$. Let $A_1,A_2\in \mathcal{T}_f$ be distinct subspaces. Then $A_1\cap A_2=T$ and $\dim M_f\geq \dim(A_1+A_2)=t+2$. Let  $B\in \mathcal{T}_g\setminus (\mathcal{T}_g)_T$. Recall that $M_f\subseteq T+B$ and $\dim M_f\leq  t+2$. Hence, $\dim M_f=t+2$ and so $M_f=T+B$. Therefore,
$\mathcal{T}_g\setminus (\mathcal{T}_g)_T\subseteq {M_f\brack t+1}\setminus {M_f\brack t+1}_T$. Together with \eqref{T_g-H<qT_k-t}, we obtain
$$|\mathcal{T}_g|= |(\mathcal{T}_g)_T| +|\mathcal{T}_g\setminus (\mathcal{T}_g)_T|\leq q\theta_{k-t}+\theta_{t+2} -\theta_2.$$
Moreover, it follows from \eqref{T_f<T_2}, \eqref{FG<g-T_f-T_g} and Lemma~\ref{2-q+1_2-2q+1}~(v) that the conclusion holds.

This completes the proof. $\qed$

Let $|\mathcal{A}(T,M)||\mathcal{B}(T,M)|=p_1(\ell,k,t)$ and $|{V\brack k,0}_S| |\mathcal{H}_1(S)|=p_2(\ell,k,t)$ for each $S\in {V\brack t+1,0}$, where
\begin{align}
p_1(\ell,k,t)
&=\left(q^{\ell(k-t)}-\prod_{j=1}^{k-t}(q^\ell-q^j)\right)
  \left(q^{\ell(k-t)}+q^{k-t}(q^t-1)\right),\label{p1}\\
p_2(\ell,k,t)
&=q^{\ell(k-t-1)}
  \left(\theta_{t+1}q^{\ell(k-t)}
        -q\theta_tq^{\ell(k-t-1)}\right).\label{p2}
\end{align}

\begin{lem}\label{1.2-G>2-and-1.2-q=2-G>1}
Suppose that $\mathcal{F}$ and $\mathcal{G}$ are maximal cross $t$-intersecting families with $\tau_t(\mathcal{F})=t$. Then the following hold.
\begin{enumerate}[\rm(i)]
  \item If $k\geq t+2$, $\ell\geq k+2+\delta_{2,q}$ and $\tau_t(\mathcal{G})\geq t+2$, then $|\mathcal{F}||\mathcal{G}|<\max\{p_1(\ell,k,t), p_2(\ell,k,t)\}$.
  \item If $q=2$, $k\geq t+1$, $\ell\geq k+1$ and $\tau_t(\mathcal{G})\geq t+1$, then $|\mathcal{F}||\mathcal{G}|< 2^{2\ell(k-t)}$.
\end{enumerate}
\end{lem}
\proof Set $D=\cap_{F\in \mathcal{F}}F$. Let $A\in \mathcal{S}_0$ with $\dim A=\tau_t(\mathcal{G})$. By Lemma~\ref{common-intersection}, we have $D\subseteq A$ and $t\leq \dim D\leq \tau_t(\mathcal{G})$. Since $A$ is a $t$-cover of $\mathcal{G}$, we obtain
\begin{align}\label{G=HG=2HDG}
\mathcal{G}=\cup_{H\in {A\brack t,0}}\mathcal{G}_H =\left(\cup_{H\in {A\brack t,0},H\subseteq D} \mathcal{G}_H\right)\bigcup \left(\cup_{H\in {A\brack t,0},H\nsubseteq D}\mathcal{G}_H\right).
\end{align}
Let $H_1\in {A\brack t,0}$ with $H_1\subseteq D$. Then Lemma~\ref{|N'|} gives $|\mathcal{G}_{H_1}|\leq q^{\ell(k-t)}$.
Let $H_2\in {A\brack t,0}$ with $H_2\nsubseteq D$. Then $H_2$ is not a $t$-cover of $\mathcal{F}$. By Lemma~\ref{FAG<tq}~(ii) and the symmetry of $\mathcal{F}$ and $\mathcal{G}$, we have
$|\mathcal{G}_{H_2}|\leq \theta_{k-t}q^{\ell(k-t-1)+1}$.
Together with \eqref{G=HG=2HDG}, we obtain
\begin{align}\label{G<D+T_G}
|\mathcal{G}|\leq {\dim D\brack t}q^{\ell(k-t)} \left(1-\theta_{k-t}q^{1-\ell}\right) +{\tau_t(\mathcal{G})\brack t} \theta_{k-t} q^{\ell(k-t-1)+1}.
\end{align}
It follows from Lemma~\ref{FAG<tq}~(i) if $\dim D< \tau_t(\mathcal{G})$ and Lemma~\ref{|N'|} if $\dim D=\tau_t(\mathcal{G})$ that
$$|\mathcal{F}|=|\mathcal{F}_D|\leq q^{\ell(k-\tau_t(\mathcal{G}))}\prod_{j=\dim D}^{\tau_t(\mathcal{G})-1} q^{j-t+1}\theta_{k-j}.$$

(i) Together with \eqref{G<D+T_G} and Lemma~\ref{pp}~(ii), we have $|\mathcal{F}||\mathcal{G}| <\max\{p_1(\ell,k,t), p_2(\ell,k,t)\}$, and (i) holds.

(ii) Together with \eqref{G<D+T_G} and Lemma~\ref{t-and-geq-t+2}~(i), we have $|\mathcal{F}||\mathcal{G}|< 2^{2\ell(k-t)}$, and (ii) holds.$\qed$

\begin{lem}\label{min-M_f-M_g<k}
Let $k\geq t+2$ and $\ell\geq k+2+\delta_{2,q}$, and let $\tau_t(\mathcal{F}) =\tau_t(\mathcal{G})=t+1$. Suppose that $\tau_t(\mathcal{T}_f\cup \mathcal{T}_g)=t$. Set $M_f=\sum_{A\in\mathcal{T}_f} A$ and $M_g=\sum_{B\in \mathcal{T}_g}B$. If $\min\{\dim M_f, \dim M_g\}\leq k$, then $|\mathcal{F}||\mathcal{G}| <\max\{(h_1(\ell,k; t+2,0))^2, (h_2(\ell,k,t))^2\}$.
\end{lem}
\proof By symmetry, let $\dim M_f\leq k$. Lemma~\ref{new-lemma}~(iii) gives $|\mathcal{T}_f|\leq \theta_{k-t}$ and $|\mathcal{T}_g|\leq q\theta_{k-t}$. It follows from Lemma~\ref{FAG<tq}~(iii) that \begin{align}\label{2.9-3.1}
|\mathcal{F}|\leq g(|\mathcal{T}_g|, t+1) ~~~~\text{and}~~~~ |\mathcal{G}|\leq g(|\mathcal{T}_f|, t+1).
\end{align}
For $q\geq 3$, the conclusion follows from Lemma~\ref{2-q+1_2-2q+1}~(iii).

Suppose that $q=2$. If $\dim M_g\leq k$, then Lemmas~\ref{new-lemma}~(iii), \ref{FAG<tq}~(iii) and \ref{3-1<maxhh}~(i) give $|\mathcal{F}||\mathcal{G}| <\max\{(h_1(\ell,k; t+2,0))^2, (h_2(\ell,k,t))^2\}$. Assume that $\dim M_g=k+1$.
Since $\tau_t(\mathcal{T}_f\cup \mathcal{T}_g)=t$, every
member of $\mathcal{T}_f\cup \mathcal{T}_g$ contains a $t$-subspace $T$. Let $G\in \mathcal{G}\setminus \mathcal{G}_T$.
By Lemma~\ref{new-lemma}~(i) and (ii), we obtain $M_g=T+G\in {V\brack k+1,1}$. Hence, $\mathcal{G}\setminus \mathcal{G}_T\subseteq {M_g\brack k,0}$, and Lemma~\ref{|N'|} gives
\begin{align}\label{GminusG_T}
|\mathcal{G}\setminus \mathcal{G}_T|\leq 2^{k}-2^{k-t}.
\end{align}

It follows from $\tau_t(\mathcal{F})=t+1$ that $\mathcal{F}\setminus \mathcal{F}_T\neq \emptyset$. There exist distinct $F_1,F_2\in \mathcal{F}\setminus \mathcal{F}_T$ such that $T+F_1\neq T+F_2$. Otherwise, let $M=T+F$ for every $F\in \mathcal{F}\setminus \mathcal{F}_T$. Then $M$ is a $(k+1,1)$-subspace. For each $A\in {M\brack t+1,0}_T$ and each $F\in \mathcal{F}$, we have $\dim(A\cap F)\geq \dim A+\dim F-\dim M\geq t$ if $F\in \mathcal{F}\setminus \mathcal{F}_T$, and $\dim(A\cap F)\geq \dim T=t$ if $F\in \mathcal{F}_T$. Then ${M\brack t+1,0}_T\subseteq \mathcal{T}_f$. Lemma~\ref{|N'|} gives
$2\theta_{k-t}\leq \left|{M\brack t+1,0}_T\right|\leq |\mathcal{T}_f|\leq \theta_{k-t},$
a contradiction.

Let $G\in \mathcal{G}_T$ and $i\in \{1,2\}$. Since $\dim(T\cap F_i)\leq t-1$ and $\dim(G\cap F_i)\geq t$, we obtain
$\dim(G\cap (T+F_i))\geq \dim(T+(G\cap F_i))\geq t+1.$
Set $\mathcal{A}_i={T+F_i\brack t+1,0}_T$.
Then
\begin{align}\label{A1capA2cupA1+A2}
\mathcal{G}_T\subseteq \left(\bigcup_{A\in \mathcal{A}_1\cap \mathcal{A}_2}\mathcal{G}_{A}\right)\cup \left(\bigcup_{\substack{A_1\in \mathcal{A}_1, A_2\in \mathcal{A}_2\\A_1\neq A_2}}\mathcal{G}_{A_1+A_2}\right).
\end{align}
Since $T+F_1\neq T+F_2$, by Lemma~\ref{|N'|}, we have
$$|\mathcal{A}_i|=2\theta_{k-t}~~~~\text{and}~~~~ |\mathcal{A}_1\cap \mathcal{A}_2|\leq \theta_{\dim((T+F_1)\cap (T+F_2))-t}\leq \theta_{k-t}.$$
For $A_i\in \mathcal{A}_i$ with $A_1\neq A_2$, it follows from $T\subseteq A_1\cap A_2$ that $\dim(A_1+A_2)=t+2$.
Together with \eqref{GminusG_T} and \eqref{A1capA2cupA1+A2}, we have
$$|\mathcal{G}|\leq \theta_{k-t}2^{\ell(k-t-1)}+ (2\theta_{k-t})^22^{\ell(k-t-2)}+2^{k}-2^{k-t}.$$
The conclusion follows from \eqref{2.9-3.1} and Lemma~\ref{3-1<maxhh}~(ii).$\qed$

By the definition of $\alpha$, either $\mathcal{S}_\alpha=\mathcal{X}_\alpha$ or $\mathcal{T}_\alpha=\mathcal{Y}_\alpha$. For the remainder of this section, we may assume by symmetry that $\mathcal{S}_\alpha=\mathcal{X}_\alpha \subseteq {V\brack k-\alpha,0}$.

\begin{pro}\label{prop-N}
Suppose that $\tau_t(\mathcal{F})\geq t+1$ and $\tau_t(\mathcal{G})\geq t+1$. Then the following hold.
\begin{enumerate}[\rm(i)]
  \item If $\mathcal{S}_\alpha =\mathcal{X}_\alpha$, then $\tau_t(\mathcal{G}) \geq k-\alpha$. Symmetrically, if $\mathcal{T}_\alpha =\mathcal{Y}_\alpha$, then $\tau_t(\mathcal{F}) \geq k-\alpha$.
  \item If $\alpha\geq 1$, then $\tau_t(\mathcal{F})\leq k-1$ and $\tau_t(\mathcal{G})\leq k-1$.
\end{enumerate}
\end{pro}
\proof (i) By symmetry, we only consider $\mathcal{S}_\alpha =\mathcal{X}_\alpha$. If $\tau_t(\mathcal{G})<k-\alpha$, there exists $S\in \mathcal{S}_0$ with $\dim S=\tau_t(\mathcal{G})$. By Lemma~\ref{CLXXt}~(iii), there exists $S'\in \mathcal{S}_\alpha$ such that $S'\subseteq S$. Hence,
$$k-\alpha=\dim S'\leq \dim S=\tau_t(\mathcal{G})<k-\alpha,$$
a contradiction. Then (i) holds.

(ii) Since $\alpha\geq 1$, we have $\mathcal{S}_0\setminus \mathcal{X}_0\neq \emptyset$. As $\mathcal{X}_0$ consists of all $(k,0)$-subspaces in $\mathcal{S}_0$, each member of $\mathcal{S}_0\setminus \mathcal{X}_0$ has dimension at most $k-1$. Since $\tau_t(\mathcal{G})$ is the minimum dimension of the members of $\mathcal{S}_0\setminus \mathcal{X}_0$, we obtain $\tau_t(\mathcal{G})\leq k-1$. Similarly, $\tau_t(\mathcal{F})\leq k-1$. This proves (ii).$\qed$

\begin{lem}\label{N=0}
Let $k\geq t+2$, $\tau_t(\mathcal{F})\geq t+1$ and $\tau_t(\mathcal{G})\geq t+1$. Suppose that $\alpha=0$. Then the following hold.
\begin{enumerate}[\rm(i)]
  \item If $\ell\geq k+2+\delta_{2,q}$, then $|\mathcal{F}| |\mathcal{G}| <\max\{(h_1(\ell,k; t+2,0))^2, (h_2(\ell,k,t))^2\}$.
  \item If $q=2$ and $\ell\geq k+1$, then $|\mathcal{F}| |\mathcal{G}| <2^{2\ell(k-t)}$.
\end{enumerate}
\end{lem}
\proof By symmetry, we assume that $\mathcal{S}_0=\mathcal{X}_0$. Then Proposition~\ref{prop-N}~(i) gives $\tau_t(\mathcal{G})=k\geq t+2$. Let $\mathcal{C}_f$ be the family of all $t$-covers of $\mathcal{F}$ of type $(\tau_t(\mathcal{F}),0)$.

(i) Suppose $\mathcal{C}_f=\{A\}$.
Let $t\leq s< \tau_t(\mathcal{F})$ and $S\in {V\brack s,0}$ with $(\mathcal{G}\setminus \mathcal{G}_A)_S\neq \emptyset$. Then $S$ is not a $t$-cover of $\mathcal{F}$, and so there exists $F\in\mathcal{F}$ such that $\dim(S\cap F)=r<t$. By Lemma~\ref{BS<BR}, there exists $R\in {S+F\brack s+1,0}_S$ such that
\begin{align}\label{repeating}
|(\mathcal{G}\setminus \mathcal{G}_A)_S|\leq (\theta_{t-r})^{-1} q^{s-r}\theta_{k-s} |(\mathcal{G}\setminus \mathcal{G}_A)_R| \leq q^{s-t+1}\theta_{k-s} \max_{R\in {S+F\brack s+1,0}_S} |(\mathcal{G}\setminus \mathcal{G}_A)_R|.
\end{align}
Let $F\in \mathcal{F}$. Then
\begin{align}\label{G-G_A=F_t-H}
(\mathcal{G}\setminus \mathcal{G}_A) =\cup_{H\in {F\brack t,0}} (\mathcal{G}\setminus \mathcal{G}_A)_H.
\end{align}
Applying \eqref{repeating} for $s=t,t+1,\dots, \tau_t(\mathcal{F})-1$, we have
\begin{align*}
\max_{H\in {F\brack t,0}}\left|(\mathcal{G}\setminus \mathcal{G}_A)_H\right|\leq \left(\prod_{j=t}^{\tau_t(\mathcal{F})-1} q^{j-t+1}\theta_{k-j}\right) \max_{R\in {V\brack \tau_t(\mathcal{F}),0}, R\neq A} \left|(\mathcal{G}\setminus \mathcal{G}_A)_R\right|,
\end{align*}
and using \eqref{G-G_A=F_t-H}, we obtain
\begin{align}\label{G-G_A<max_R}
|\mathcal{G}\setminus \mathcal{G}_A| \leq v(k,t,t,\tau_t(\mathcal{F})-1)
\max_{R\in {V\brack \tau_t(\mathcal{F}),0}, R\neq A} \left|(\mathcal{G}\setminus \mathcal{G}_A)_R\right|.
\end{align}
Since $\mathcal{C}_f=\{A\}$ and $\tau_t(\mathcal{G})=k$, we have $\tau_t(\mathcal{F})\leq k-1$. It follows from Lemmas~\ref{FAG<tq}~(ii), \ref{|N'|} and \eqref{G-G_A<max_R}
that
\begin{align}\label{G<q_k-x+k_tkuohao}
|\mathcal{G}| \leq q^{\ell(k-\tau_t(\mathcal{F}))} +
v(k,t,t, \tau_t(\mathcal{F}))
q^{\ell(k-\tau_t(\mathcal{F})-1)}.
\end{align}
It follows from Lemma~\ref{FAG<tq}~(iii) that
$$|\mathcal{F}|\leq
v(\tau_t(\mathcal{F}), t, t, k-1).$$
Combining this with \eqref{G<q_k-x+k_tkuohao} and applying Lemma~\ref{v-x-y-z-w}~(i), we obtain the conclusion.

Suppose that $|\mathcal{C}_f|\geq 2$. It follows from Lemmas~\ref{L<HtU}~(i) and \ref{FAG<tq}~(i) that
\begin{align}\label{F-x-1_t-prod_qT}
|\mathcal{F}| \leq v(\tau_t(\mathcal{F})-1,t, t,k-1) +q^{\tau_t(\mathcal{F})-t} \theta_{\tau_t(\mathcal{F})-t+1} v(\tau_t(\mathcal{F})-1, t-1,t+1,k-1).
\end{align}
By Lemma~\ref{FAG<tq}~(iii), we have
$$|\mathcal{G}|\leq v(k,t,t,\tau_t(\mathcal{F})-1) q^{\ell(k-\tau_t(\mathcal{F}))} .$$
Combining this with \eqref{F-x-1_t-prod_qT} and Lemma~\ref{v-x-y-z-w-chongfu}~(ii), we obtain the conclusion.

(ii) Let $D\in {V\brack k-1,0}$ such that $|\mathcal{F}_D|=\max_{U\in {V\brack k-1,0}}|\mathcal{F}_U|$.
Then $\mathcal{F}_D\neq \emptyset$. Let $F\in \mathcal{F}_D$. Since $\dim F=\dim D+1$, we have $\dim(D\cap G)\geq \dim(F\cap G)-1\geq t-1$ for each $G\in \mathcal{G}$. Set $\mathcal{G}'=\{G\in \mathcal{G} : \dim(G\cap D)=t-1\}$.
Since $\tau_t(\mathcal{G})=k$, we have $\mathcal{G}'\neq \emptyset$.
Set $M=\sum_{F\in \mathcal{F}_D}F$ and $r=\dim M$.
Let $G\in \mathcal{G}'$. Then $\dim(F\cap G)\geq t>\dim(D\cap G)$ gives $F= D+(F\cap G)\subseteq D+G$. Hence, $M+G=D+G$. Since $\dim(D+G)=2k-t$, we obtain
\begin{align}\label{k<r<2k-t_MSUBT+G}
k\leq r\leq 2k-t ~~~~\text{and}~~~~ \dim(M\cap G)=r-k+t ~~~~\text{for~each}~~~~G\in \mathcal{G}'.
\end{align}
Since $M$ contains a $(k,0)$-subspace, $M$ has type $(r,r-k)$. By Lemma~\ref{|N'|}, we have
$|\mathcal{F}_D|\leq \left|{M\brack k,0}_D\right|=2^{r-k}$.
Let $t\leq s\leq k-2$ and $S\in {V\brack s,0}$ with $\mathcal{F}_S\neq  \emptyset$. Since $\tau_t(\mathcal{G})=k$, there exists $G\in \mathcal{G}$ such that $\dim(S\cap G)=a\leq t-1$. By Lemma~\ref{BS<BR}, we obtain
\begin{align}\label{2-8-S-max<<<}
|\mathcal{F}_S|\leq (\theta_{t-a})^{-1}2^{s-a} \theta_{k-s}\max_{R\in {S+G\brack s+1,0}_S}|\mathcal{F}_R| \leq 2^{s-t+1}\theta_{k-s} \max_{R\in {S+G\brack s+1,0}_S}|\mathcal{F}_R|.
\end{align}
Let $A\in \mathcal{C}_f$. Then $\mathcal{F}=\cup_{H\in{A\brack t,0}}\mathcal{F}_H$, and so $|\mathcal{F}|\leq {\tau_t(\mathcal{F})\brack t} \max_{H\in {A\brack t,0}} |\mathcal{F}_H|$. Applying \eqref{2-8-S-max<<<} for $s=t,t+1,\dots, k-2$, we obtain
\begin{align}\label{F<xiebudongle}
|\mathcal{F}|\leq v(\tau_t(\mathcal{F}),t,t,k-2) |\mathcal{F}_D|\leq 2^{r-k}v(\tau_t(\mathcal{F}),t,t,k-2).
\end{align}

We have $\mathcal{G}=\mathcal{G}'\cup \left(\mathcal{G} \setminus \mathcal{G}'\right)$.
Then $\dim(D\cap G)\geq t$ for each $G\in \mathcal{G}\setminus \mathcal{G}'$, and so $\mathcal{G}\setminus \mathcal{G}'=\cup_{H\in {D\brack t,0}}(\mathcal{G}\setminus \mathcal{G}')_H$. By Lemma~\ref{FAG<tq}~(i), we obtain
\begin{align}\label{G_1<v_k-1_t_T_F-2}
|\mathcal{G}\setminus \mathcal{G}'|\leq 2^{\ell(k-\tau_t(\mathcal{F}))} v(k-1, t,t, \tau_t(\mathcal{F})-1).
\end{align}
By \eqref{k<r<2k-t_MSUBT+G}, we obtain
\begin{align}\label{G__T-H-HcapD}
\mathcal{G}'=\bigcup_{T\in {D\brack t-1,0}}\bigcup_{H\in {M\brack r-k+t,0},H\cap D=T}\mathcal{G}'_H.
\end{align}
Let $T\in {D\brack t-1,0}$ and $H\in {M\brack r-k+t,0}$ with $H\cap D=T$. Then $\dim(H+D)=r$, and so $M=H+D$. Since $D\subseteq F\subseteq M$, we have $M=H+F$, $(H\cap F)\cap D=H\cap D$ and $\dim(H\cap F)=t$. By Lemma~\ref{|N'|}, we have $\left|\left\{O\in {F\brack t,0} : O\cap D=T\right\}\right|=2^{k-t}$. Hence, Lemma~\ref{FcapM=T} gives
\begin{align*}
\scalebox{0.9}{$\displaystyle
\left|\left\{H\in {M\brack r-k+t,0} : H\cap D=T \right\}\right|$} &\scalebox{0.9}{$\displaystyle=\sum_{O\in {F\brack t,0}, O\cap D=T} \left|\left\{H\in {M\brack r-k+t,0} : H\cap F=O \right\}\right|$}\\
&=2^{k-t}\prod_{j=0}^{r-k-1} (2^{k-t}-2^{j})=2^{2k-t-r}\prod_{j=t}^{r-k+t-1} 2^{j-t+1}\theta_{k-j}
\end{align*}
Therefore, applying Lemma~\ref{FAG<tq}~(i) if $r-k+t<\tau_t(\mathcal{F})$, and Lemma~\ref{|N'|} if $r-k+t\geq \tau_t(\mathcal{F})$, we obtain from \eqref{G__T-H-HcapD} that
\begin{align}\label{thelast}
|\mathcal{G}'|\leq 2^{\ell(k-\max\{r-k+t, \tau_t(\mathcal{F}) \})+2k-t-r} v(k-1,t-1,t,\max \{r-k+t, \tau_t(\mathcal{F})\}-1).
\end{align}
It follows from \eqref{F<xiebudongle}, \eqref{G_1<v_k-1_t_T_F-2}, \eqref{thelast} and Lemma~\ref{t-and-geq-t+2}~(ii) that $|\mathcal{F}||\mathcal{G}| <2^{2\ell(k-t)}$.

This completes the proof. $\qed$

\begin{lem}\label{1<N<k-t-2}
Let $k\geq t+2$, $\tau_t(\mathcal{F})\geq t+1$ and $\tau_t(\mathcal{G})\geq t+1$. Suppose that $1\leq \alpha\leq k-t-2$. Then the following hold.
\begin{enumerate}[\rm(i)]
  \item If $\ell\geq k+2+\delta_{2,q}$ and $\max\{\tau_t(\mathcal{F}), \tau_t(\mathcal{G})\}\geq t+2$, then $|\mathcal{F}| |\mathcal{G}| <\max\{(h_1(\ell,k; t+2,0))^2, (h_2(\ell,k,t))^2\}$.
  \item If $q=2$ and $\ell\geq k+1$, then $|\mathcal{F}| |\mathcal{G}| <2^{2\ell(k-t)}$.
\end{enumerate}
\end{lem}
\proof By symmetry, assume that $\mathcal{S}_\alpha=\mathcal{X}_\alpha$. Since $1\leq \alpha\leq k-t-2$, by Proposition~\ref{prop-N},  we have $k\geq t+3$, $t+1\leq \tau_t(\mathcal{F})\leq k-1$ and $k-\alpha\leq \tau_t(\mathcal{G})\leq k-1$.

(i) If $\alpha\leq k-t-3$ and $\tau_t(\mathcal{F})\geq t+2$, then Lemmas~\ref{N<k-t-3-S_N=X_N}, \ref{long-ineq}~(iv), \ref{fuzhu}~(iii) and (iv) give the conclusion. Hence we assume that $\alpha=k-t-2$ or $\tau_t(\mathcal{F})=t+1$. By Lemma~\ref{CLXXt}~(i), we have $|\mathcal{F}|\leq \sum_{i=0}^{\alpha-1} |\mathcal{F}_{\mathcal{X}_i}| +|\mathcal{F}_{\mathcal{X}_\alpha}|$ and $|\mathcal{G}|\leq \sum_{i=0}^{\alpha-1} |\mathcal{G}_{\mathcal{Y}_i}| +|\mathcal{G}_{\mathcal{T}_\alpha}|$.
Then
{\small{\begin{align}\label{chaikaiqiuhe}
|\mathcal{F}||\mathcal{G}|\leq \left(\sum_{i=0}^{\alpha-1} |\mathcal{F}_{\mathcal{X}_i}|\right)\left(\sum_{i=0}^{\alpha-1} |\mathcal{G}_{\mathcal{Y}_i}|\right) +|\mathcal{G}_{\mathcal{T}_\alpha}|\left(\sum_{i=0}^{\alpha-1} |\mathcal{F}_{\mathcal{X}_i}|\right) +|\mathcal{F}_{\mathcal{X}_\alpha}|\sum_{i=0}^{\alpha-1} |\mathcal{G}_{\mathcal{Y}_i}|+ |\mathcal{F}_{\mathcal{X}_\alpha}| |\mathcal{G}_{\mathcal{T}_\alpha}|.
\end{align}}
From Lemma~\ref{fuzhu}~(iii) and (iv), it suffices to prove that
$|\mathcal{F}||\mathcal{G}| < \frac{529}{576} q^{2\ell(k-t-1)}\max\{\theta_{t+2}, q\theta_{k-t}\}^2. 
$

\textbf{Case~1.} Suppose that $\mathcal{T}_\alpha$ contains a $t$-subspace. By Lemma~\ref{CLXXt}~(iv), we have $|\mathcal{X}_\alpha|\leq (\theta_{k-t+1-\alpha})^{k-t-\alpha}$. Since every member of $\mathcal{X}_\alpha$ has dimension $k-\alpha$,  Lemma~\ref{|N'|} gives
\begin{align}\label{F_X<T-N-q_lN}
|\mathcal{F}_{\mathcal{X}_\alpha}| \leq \sum_{X\in \mathcal{X}_\alpha} |\mathcal{F}_X|\leq (\theta_{k-t+1-\alpha})^{k-t-\alpha} q^{\ell \alpha}.
\end{align}
Applying Lemma~\ref{1<N<k-t-2andS_N=X_N},
we obtain
\begin{align}\label{G_X<T-N-k-NKH}
|\mathcal{G}_{\mathcal{T}_\alpha}| \leq v(k-\alpha, t,t,\tau_t(\mathcal{F})-1) q^{\ell(k-\tau_t(\mathcal{F}))}.
\end{align}
It follows from \eqref{chaikaiqiuhe}, \eqref{F_X<T-N-q_lN}, \eqref{G_X<T-N-k-NKH}, Lemmas~\ref{X_0<T-F-prod}, \ref{F_X_i|-i<k-t-1}~(ii), \ref{chaohanglezenmeban}~(i) and \ref{3.4-i-case-1} that
\begin{align*}
\frac{|\mathcal{F}||\mathcal{G}|} {q^{2\ell(k-t-1)}\max\{\theta_{t+2}, q\theta_{k-t}\}^2}<
\left\{
	\begin{array}{ll}
        \frac{1}{36}+ \frac{3}{7}+ \frac{7}{1536}+ \frac{16}{49}< \frac{529}{576},&\text{if}~\alpha\leq k-t-3, \vspace{0.1cm}\\
        \frac{1}{36}+ \frac{1}{3}+ \frac{7}{1536}+ \frac{49}{96}< \frac{529}{576},&\text{if}~\alpha=k-t-2.
	\end{array}
\right.
\end{align*}

\textbf{Case~2.} Suppose that $\mathcal{T}_\alpha$ contains no $t$-subspace and $\tau_t(\mathcal{F})=t+1$.
By Lemma~\ref{CLXXt}~(iii), there exists a $(t+1,0)$-subspace $C_0$ and $C_\alpha\in \mathcal{T}_\alpha$ such that $C_\alpha\subseteq C_0$. Hence, $\mathcal{T}_\alpha$ contains a $(t+1,0)$-subspace.

Case 2.1. Suppose first that $\mathcal{T}_\alpha\cap {V\brack t+1,0}=\{C\}$. By Lemmas~\ref{CLXXt}~(iv) and \ref{|N'|}, we have
\begin{align}\label{zhiyouyigedeFN}
|\mathcal{F}_{\mathcal{X}_\alpha}| \leq \theta_{t+1} (\theta_{k-t-\alpha+1})^{k-t-\alpha} q^{\ell \alpha}.
\end{align}
Since every member of $\mathcal{T}_\alpha\setminus \{C\}$ has dimension at least $t+2$, Lemmas~\ref{1<N<k-t-2andS_N=X_N} and \ref{|N'|} give
\begin{align}\label{zhiyouyigedeGN+C}
|\mathcal{G}_{\mathcal{T}_\alpha}| \leq |\mathcal{G}_C| +|\mathcal{G}_{\mathcal{T}_\alpha \setminus\{C\}}|\leq q^{\ell(k-t-1)} +{k-\alpha\brack t} (\theta_{k-t+1-\alpha})^2 q^{\ell(k-t-2)}.
\end{align}
It follows from \eqref{chaikaiqiuhe}, \eqref{zhiyouyigedeFN}, \eqref{zhiyouyigedeGN+C}, Lemmas~\ref{X_0<T-F-prod}, \ref{F_X_i|-i<k-t-1}~(ii),~\ref{chaohanglezenmeban}~(i) and \ref{yaosiAzenmezhemeduo}~(iv) that
\begin{align*}
\frac{|\mathcal{F}||\mathcal{G}|} {q^{2\ell(k-t-1)}\max\{\theta_{t+2}, q\theta_{k-t}\}^2}< \frac{529}{576}.
\end{align*}

Case 2.2. Suppose that $|\mathcal{T}_\alpha\cap {V\brack t+1,0}|\geq 2$ and $1\leq \alpha\leq k-t-3$. Then $k\geq t+4$. By Lemmas~\ref{L<HtU}~(i) and \ref{CLXXt}~(ii), we have
$$|\mathcal{X}_\alpha|\leq (\theta_{k-t+1-\alpha})^{k-t-\alpha}+ q\theta_{2}\theta_{t} (\theta_{k-t+1-\alpha})^{k-t-\alpha-1}.$$
It follows from Lemma~\ref{|N'|} that
\begin{align}\label{3-4_2-2-FXN}
|\mathcal{F}_{\mathcal{X}_\alpha}| \leq (\theta_{k-t+1-\alpha})^{k-t-\alpha-1} (\theta_{k-t+1-\alpha}+ q\theta_{2}\theta_{t}) q^{\ell \alpha}.
\end{align}
By Lemma~\ref{1<N<k-t-2andS_N=X_N}, we obtain
\begin{align}\label{3-3_2-2-GTN} |\mathcal{G}_{\mathcal{T}_\alpha}| \leq {k-\alpha\brack t} \theta_{k-t+1-\alpha} q^{\ell(k-t-1)}.
\end{align}
From \eqref{chaikaiqiuhe}, \eqref{3-4_2-2-FXN}, \eqref{3-3_2-2-GTN},   Lemmas~\ref{X_0<T-F-prod}, \ref{F_X_i|-i<k-t-1}~(ii),~\ref{chaohanglezenmeban}~(i) and \ref{3-4_2-2}, it follows that
$$\frac{|\mathcal{F}||\mathcal{G}|} {q^{2\ell(k-t-1)}\max\{\theta_{t+2}, q\theta_{k-t}\}^2} <\frac{1}{36} +\frac{3}{14} + \frac{303}{448}=\frac{529}{576}.$$

Case 2.3. Suppose that $|\mathcal{T}_\alpha\cap {V\brack t+1,0}| \geq 2$ and $\alpha=k-t-2$. By Lemmas~\ref{2_t+1_X_i<T_3+q2T} and \ref{|N'|}, we have
\begin{align}\label{3-4_2-3-FXN<332t}
|\mathcal{F}_{\mathcal{X}_\alpha}| \leq \theta_{3} (\theta_{3}+ q^2\theta_{t}) q^{\ell(k-t-2)}.
\end{align}
By Lemma~\ref{1<N<k-t-2andS_N=X_N}, we obtain
\begin{align}\label{3-4_2-3-GTN<t+22T3}
|\mathcal{G}_{\mathcal{T}_\alpha}| \leq {t+2\brack t}\theta_{3}q^{\ell(k-t-1)}.
\end{align}
It follows from \eqref{chaikaiqiuhe}, \eqref{3-4_2-3-FXN<332t}, \eqref{3-4_2-3-GTN<t+22T3}, Lemmas~\ref{X_0<T-F-prod}, \ref{F_X_i|-i<k-t-1}~(ii),~\ref{chaohanglezenmeban}~(i), \ref{3-4_2-3-67681440}~(i) and (ii) that
$$\frac{|\mathcal{F}||\mathcal{G}|} {q^{2\ell(k-t-1)}\max\{\theta_{t+2}, q\theta_{k-t}\}^2} <\frac{1}{36} +\frac{1}{6} + \frac{139}{192} =\frac{529}{576}.$$

\textbf{Case~3.} Suppose that $\mathcal{T}_\alpha$ contains no $t$-subspace, $\alpha=k-t-2$ and $\tau_t(\mathcal{F})\geq t+2$. Then every member of $\mathcal{T}_\alpha$ is a $t$-cover of $\mathcal{X}_\alpha$ of dimension at most $t+2$. Lemmas \ref{CLXXt}~(iv) and \ref{|N'|} give
\begin{align}\label{3-4_3-FXN<t+232}
|\mathcal{F}_{\mathcal{X}_\alpha}| \leq {t+2\brack t} (\theta_3)^2q^{\ell(k-t-2)}.
\end{align}
By Lemma~\ref{1<N<k-t-2andS_N=X_N}, we have
\begin{align}\label{3-4_3-GTN-t+23P}
|\mathcal{G}_{\mathcal{T}_\alpha}| \leq \theta_3 q^{\ell(k-\tau_t(\mathcal{F}))}v(t+2, t,t+1,\tau_t(\mathcal{F})-1).
\end{align}
It follows from \eqref{chaikaiqiuhe}, \eqref{3-4_3-FXN<t+232}, \eqref{3-4_3-GTN-t+23P}, Lemmas~\ref{chaohanglezenmeban}~(i) and \ref{3-4_2-3-67681440}~(iii) that
$$\frac{|\mathcal{F}||\mathcal{G}|} {q^{2\ell(k-t-1)}\max\{\theta_{t+2}, q\theta_{k-t}\}^2}
<\frac{529}{576}.$$

This proves (i).

(ii) We have $t+1\leq \tau_t(\mathcal{F})\leq k-1$ and $k-\alpha\leq \tau_t(\mathcal{G})\leq k-1$.
Let $1\leq i<\alpha$, and $C_0\in \mathcal{T}_0$ with $\dim C_0=\tau_t(\mathcal{F})$. If $\tau_t(\mathcal{F})\leq k-i-1$, then Lemma~\ref{CLXXt}~(iii) gives $C_i\in\mathcal{T}_i$ such that $C_i\subseteq C_0$. If $\tau_t(\mathcal{F})> k-i-1$, then choose $C_i\in \mathcal{T}_i\setminus \mathcal{Y}_i$, which is nonempty since $i<\alpha$. Hence, there exists $C_i\in \mathcal{T}_i$ with $\dim C_i\leq \min\{\tau_t(\mathcal{F}), k-i-1\}$. Since $C_i$ is a $t$-cover of $\mathcal{X}_i$, by Lemma~\ref{CLXXt}~(iv), we have
\begin{align}\label{3-4-ii-X_i<min}
|\mathcal{X}_i|\leq {\min\{\tau_t(\mathcal{F}), k-i-1\}\brack t}(\theta_{k-t-i+1})^{k-t-i}.
\end{align}
It follows from Lemma~\ref{FAG<tq}~(i) when $k-i<\tau_t(\mathcal{G})$ and Lemma~\ref{|N'|} when $k-i\geq \tau_t(\mathcal{G})$ that
\begin{align}\label{3-4_ii-FXI<min}
|\mathcal{F}_{\mathcal{X}_i}| \leq \sum_{X\in \mathcal{X}_i} |\mathcal{F}_{X}| \leq |\mathcal{X}_i| \left(\prod_{j=k-i} ^{\tau_t(\mathcal{G})-1} 2^{j-t+1}\theta_{k-j}\right) 2^{\ell(k-\max\{k-i, \tau_t(\mathcal{G})\})}.
\end{align}
Hence, for $1\leq i\leq \alpha$, from \eqref{3-4-ii-X_i<min}, \eqref{3-4_ii-FXI<min} and Lemma~\ref{F_X_i|-i<k-t-1}~(i), it follows that
\begin{align}\label{3-4-ii-1<i<N-FXi}
|\mathcal{F}_{\mathcal{X}_{i}}|\leq {\min\{\tau_t(\mathcal{F}),k-i-1+\delta_{i,\alpha}\}\brack t}(\theta_{k-t-i+1})^{k-t-i} 2^{\ell(k-\max\{\tau_t(\mathcal{G}),k-i\})} \prod_{u=k-i}^{\tau_t(\mathcal{G})-1}2^{u-t+1} \theta_{k-u}.
\end{align}
Since $\mathcal{X}_0\subseteq \mathcal{F}$, we have $\mathcal{F}_{\mathcal{X}_0} =\mathcal{X}_0$.
It follows from Lemma~\ref{CLXXt}~(i) and $\mathcal{S}_\alpha=\mathcal{X}_\alpha$ that $|\mathcal{F}||\mathcal{G}| \leq |\mathcal{X}_0| |\mathcal{G}| +\sum_{i=1}^{\alpha} |\mathcal{F}_{\mathcal{X}_i}| |\mathcal{G}|$.
By Lemmas~\ref{FAG<tq}~(iii) and \ref{X_0<T-F-prod}, respectively, we have
$$|\mathcal{G}|\leq v(\tau_t(\mathcal{G}), t,t,\tau_t(\mathcal{F})-1) 2^{\ell(k-\tau_t(\mathcal{F}))} ~~~~\text{and}~~~~ |\mathcal{X}_0|\leq v(\tau_t(\mathcal{F}), t,t,k-1).$$
Together with \eqref{3-4-ii-1<i<N-FXi} and Lemma~\ref{3_4-ii-jisuan-q=2}, we obtain $\frac{|\mathcal{F}| |\mathcal{G}|}{2^{2\ell(k-t)}} <1$, and (ii) holds.

This completes the proof.$\qed$

\begin{lem}\label{N>k-t-1}
Let $k\geq t+2$, $\tau_t(\mathcal{F})\geq t+1$ and $\tau_t(\mathcal{G})\geq t+1$. Suppose that $\alpha\geq k-t-1$. Then the following hold.
\begin{enumerate}[\rm(i)]
  \item If $\ell\geq k+2+\delta_{2,q}$ and $\max\{\tau_t(\mathcal{F}), \tau_t(\mathcal{G})\}\geq t+2$, then $|\mathcal{F}| |\mathcal{G}| <\max\{(h_1(\ell,k; t+2,0))^2, (h_2(\ell,k,t))^2\}$.
  \item If $q=2$ and $\ell\geq k+1$, then $|\mathcal{F}| |\mathcal{G}| <2^{2\ell(k-t)}$.
\end{enumerate}
\end{lem}
\proof Since $\alpha\geq 1$, both $\mathcal{S}_0\setminus \mathcal{X}_0$ and $\mathcal{T}_0\setminus \mathcal{Y}_0$ are nonempty, and so $t+1\leq \tau_t(\mathcal{F})\leq k-1$ and $t+1\leq \tau_t(\mathcal{G})\leq k-1$. At stage $k-t-1$, we have $\mathcal{S}_{k-t-1}\cup \mathcal{T}_{k-t-1}\subseteq {V\brack t,0}\cup {V\brack t+1,0}$. By symmetry, we assume that $\left|\mathcal{S}_{k-t-1}\cap {V\brack t,0}\right|\leq \left|\mathcal{T}_{k-t-1}\cap {V\brack t,0}\right|$.
It follows from Lemma~\ref{CLXXt}~(iv) that
\begin{align}
|\mathcal{S}_{k-t-1}|,~ |\mathcal{T}_{k-t-1}|\leq \theta_{t+1}\theta_2 ~~~~&\text{if}~~~~ \left|\mathcal{T}_{k-t-1}\cap {V\brack t,0}\right|=0, \label{han0ge-t}\\
|\mathcal{S}_{k-t-1}|\leq  \theta_2,~ \left|\mathcal{T}_{k-t-1}\cap {V\brack t+1,0} \right|\leq \theta_{t+1}\theta_2 ~~~~&\text{if}~~~~ \left|\mathcal{T}_{k-t-1}\cap {V\brack t,0}\right|=1. \label{han1ge-t}
\end{align}
Suppose that there exist distinct $T_1,T_2\in \mathcal{T}_{k-t-1}\cap {V\brack t,0}$. Then $T_1+T_2\subseteq S$ for each $S\in \mathcal{S}_{k-t-1}$. Since $t+1\leq \dim(T_1+T_2)\leq \dim S\leq t+1$, we have $S=T_1+T_2$, and so $\mathcal{S}_{k-t-1}= \mathcal{S}_{k-t-1} \cap {V\brack t+1,0}= \{T_1+T_2\}$. Moreover, every member of $\mathcal{T}_{k-t-1}$ is a minimal $t$-cover of $\mathcal{S}_{k-t-1} =\{T_1+T_2\}$, and thus $\mathcal{T}_{k-t-1}\subseteq {T_1+T_2\brack t,0}$. Therefore,
\begin{align}\label{han>2ge-t}
|\mathcal{S}_{k-t-1}|= \left|\mathcal{S}_{k-t-1} \cap {V\brack t+1,0}\right|= 1,~ |\mathcal{T}_{k-t-1}|\leq \theta_{t+1} ~~~~&\text{if}~~~~ \left|\mathcal{T}_{k-t-1}\cap {V\brack t,0}\right|\geq 2.
\end{align}

(i) Since $t+2\leq \max\{\tau_t(\mathcal{F}), \tau_t(\mathcal{G})\}$ and $\alpha\geq k-t-1\geq 1$, we have $\max\{\tau_t(\mathcal{F}), \tau_t(\mathcal{G})\} \leq k-1$, and so $k\geq t+3$. By Lemmas~\ref{CLXXt}~(i) and \ref{chaohanglezenmeban}~(i), we obtain
\begin{align}
|\mathcal{F}|&\leq \sum_{i=0}^{k-t-2} |\mathcal{F}_{\mathcal{X}_i}| +|\mathcal{F}_{\mathcal{S}_{k-t-1}}| < \frac{1}{6} \max\{\theta_{t+2}, q\theta_{k-t}\}q^{\ell(k-t-1)} +|\mathcal{F}_{\mathcal{S}_{k-t-1}}|, \label{F=2-FXi+1}\\
|\mathcal{G}|&\leq \sum_{i=0}^{k-t-2} |\mathcal{G}_{\mathcal{Y}_i}| +|\mathcal{G}_{\mathcal{T}_{k-t-1}}| < \frac{1}{6} \max\{\theta_{t+2}, q\theta_{k-t}\}q^{\ell(k-t-1)} +|\mathcal{G}_{\mathcal{T}_{k-t-1}}|, \label{G=2-GYi+1}
\end{align}
From Lemma~\ref{fuzhu}~(iii) and (iv), it suffices to prove $\frac{|\mathcal{F}| |\mathcal{G}|}{q^{2\ell(k-t-1)} \max\{\theta_{t+2}, q\theta_{k-t}\}^2} < \frac{529}{576}.$

\textbf{Case~1.} Suppose that $\left|\mathcal{T}_{k-t-1}\cap {V\brack t,0}\right|\leq 1$. Then \eqref{han0ge-t} and \eqref{han1ge-t} give $|\mathcal{S}_{k-t-1}| \leq \theta_{t+1}\theta_2$ and $|\mathcal{T}_{k-t-1}\cap {V\brack t+1,0}|\leq \theta_{t+1}\theta_2$.
For $t\leq u\leq k-1$, we have $q^{u-t+1}\theta_{k-u}< \theta_{k-t+1}$. Let $U_1\in {V\brack t,0}$ and $U_2\in {V\brack t+1,0}$. Then Lemmas~\ref{FAG<tq}~(i) and \ref{|N'|} give
\begin{align*}
|\mathcal{F}_{U_1}|&\leq q^{\ell(k -\tau_t(\mathcal{G}))} \prod_{u=t}^{\tau_t(\mathcal{G})-1} q^{u-t+1} \theta_{k-u}\leq (\theta_{k-t+1}) ^{\tau_t(\mathcal{G})-t} q^{\ell(k- \tau_t(\mathcal{G}))}\\
|\mathcal{F}_{U_2}|&\leq q^{\ell(k -\tau_t(\mathcal{G}))} \prod_{u=t+1}^{\tau_t(\mathcal{G})-1} q^{u-t+1} \theta_{k-u}\leq (\theta_{k-t+1}) ^{\tau_t(\mathcal{G})-t-1} q^{\ell(k- \tau_t(\mathcal{G}))}.
\end{align*}
Hence,
\begin{align}\label{FSk-t-1<FU<t+1-2-k-t+1}
|\mathcal{F}_{\mathcal{S}_{k-t-1}}| \leq \sum_{U\in \mathcal{S}_{k-t-1}} |\mathcal{F}_U| \leq (\theta_{t+1}\theta_2 +\theta_{k-t+1}) (\theta_{k-t+1}q^{-\ell}) ^{\tau_t(\mathcal{G})-t-1} q^{\ell(k-t-1)}.
\end{align}
By symmetry,
\begin{align}\label{GTk-t-1<GU<t+1-2-k-t+1}
|\mathcal{G}_{\mathcal{T}_{k-t-1}}| \leq \sum_{U\in \mathcal{T}_{k-t-1}} |\mathcal{G}_U| \leq (\theta_{t+1}\theta_2 +\theta_{k-t+1}) (\theta_{k-t+1}q^{-\ell}) ^{\tau_t(\mathcal{F})-t-1} q^{\ell(k-t-1)}.
\end{align}
Since $0<\theta_{k-t+1}q^{-\ell}<1$, $\min\{\tau_t(\mathcal{F}), \tau_t(\mathcal{G})\}\geq t+1$ and $\max\{\tau_t(\mathcal{F}), \tau_t(\mathcal{G})\}\geq t+2$, we have $(\theta_{k-t+1}q^{-\ell}) ^{\min\{\tau_t(\mathcal{F}), \tau_t(\mathcal{G})\}-t-1} \leq 1$ and $(\theta_{k-t+1}q^{-\ell}) ^{\max\{\tau_t(\mathcal{F}), \tau_t(\mathcal{G})\}-t-1} \leq \theta_{k-t+1}q^{-\ell}$. Together with \eqref{F=2-FXi+1}, \eqref{G=2-GYi+1}, \eqref{FSk-t-1<FU<t+1-2-k-t+1}, \eqref{GTk-t-1<GU<t+1-2-k-t+1} and Lemma~\ref{5-20-11-21}~(i), we obtain
\begin{align*}
\frac{|\mathcal{F}| |\mathcal{G}|}{q^{2\ell(k-t-1)} \max\{\theta_{t+2}, q\theta_{k-t}\}^2} < \left(\dfrac{1}{6} +\dfrac{\theta_{t+1} \theta_{2}+ \theta_{k-t+1}} {\max\{\theta_{t+2}, q\theta_{k-t}\}}\right) \left(\dfrac{1}{6} +\dfrac{(\theta_{t+1} \theta_{2}+ \theta_{k-t+1}) \theta_{k-t+1}q^{-\ell}} {\max\{\theta_{t+2}, q\theta_{k-t}\}}\right) <\frac{529}{576},
\end{align*}
and so the conclusion follows.

\textbf{Case~2.} Suppose that $\left|\mathcal{T}_{k-t-1}\cap {V\brack t,0}\right|\geq 2$ and $\tau_t(\mathcal{F})\geq t+2$. It follows from \eqref{han>2ge-t}, Lemmas~\ref{FAG<tq}~(i) and \ref{|N'|} that
\begin{align}
|\mathcal{F}_{\mathcal{S}_{k-t-1}}| &\leq (\theta_{k-t+1})^{\tau_t(\mathcal{G})-t-1} q^{\ell(k-\tau_t(\mathcal{G}))} \leq q^{\ell(k-t-1)}, \label{haokun-A}\\
|\mathcal{G}_{\mathcal{T}_{k-t-1}}| &\leq \theta_{t+1} (\theta_{k-t+1})^{\tau_t(\mathcal{F})-t} q^{\ell(k-\tau_t(\mathcal{F}))} \leq \theta_{t+1} (\theta_{k-t+1})^2 q^{\ell(k-t-2)}. \label{haokun-B}
\end{align}
Together with \eqref{F=2-FXi+1}, \eqref{G=2-GYi+1}, \eqref{haokun-A},  \eqref{haokun-B} and Lemma~\ref{5-20-11-21}~(ii), we obtain
\begin{align*}
\frac{|\mathcal{F}| |\mathcal{G}|}{q^{2\ell(k-t-1)} \max\{\theta_{t+2}, q\theta_{k-t}\}^2} < \left(\dfrac{1}{6} +\dfrac{1} {\max\{\theta_{t+2}, q\theta_{k-t}\}}\right) \left(\dfrac{1}{6} +\dfrac{\theta_{t+1} (\theta_{k-t+1})^2 q^{-\ell}} {\max\{\theta_{t+2}, q\theta_{k-t}\}}\right) <\frac{529}{576},
\end{align*}
and so the conclusion follows.

\textbf{Case~3.} Suppose that $\left|\mathcal{T}_{k-t-1}\cap {V\brack t,0}\right|\geq 2$ and $\tau_t(\mathcal{F})= t+1$. Then $t+2\leq \tau_t(\mathcal{G})\leq k-1$. By \eqref{han>2ge-t}, Lemmas~\ref{FAG<tq}~(i) and \ref{|N'|}, we have
\begin{align}
|\mathcal{F}_{\mathcal{S}_{k-t-1}}| &\leq (\theta_{k-t+1}q^{-\ell}) ^{\tau_t(\mathcal{G})-t-1} q^{\ell(k-t-1)}, \label{FSk-t-1-1121}\\
|\mathcal{G}_{\mathcal{T}_{k-t-1}}| &\leq \theta_{t+1}\theta_{k-t} q^{\ell(k-t-1)+1}\leq \theta_{t+1}\theta_{k-t+1} q^{\ell(k-t-1)}.\label{GTk-t-1-1121}
\end{align}
It follows from Lemma~\ref{CLXXt}~(i) that
{\footnotesize{
\begin{align*}
|\mathcal{F}||\mathcal{G}| \leq \left(\sum_{i=0}^{k-t-2} |\mathcal{F}_{\mathcal{X}_i}| \right) \left(\sum_{i=0}^{k-t-2} |\mathcal{G}_{\mathcal{Y}_i}| \right) +|\mathcal{G}_{\mathcal{T}_{k-t-1}}| \sum_{i=0}^{k-t-2} |\mathcal{F}_{\mathcal{X}_i}| +|\mathcal{F}_{\mathcal{S}_{k-t-1}}| \sum_{i=0}^{k-t-2} |\mathcal{G}_{\mathcal{Y}_i}| +|\mathcal{F}_{\mathcal{S}_{k-t-1}}| |\mathcal{G}_{\mathcal{T}_{k-t-1}}|
\end{align*}}}
Together with \eqref{FSk-t-1-1121}, \eqref{GTk-t-1-1121}, Lemmas~\ref{X_0<T-F-prod}, \ref{F_X_i|-i<k-t-1}~(ii),~\ref{chaohanglezenmeban}~(i), \ref{long-ineq}~(ii) and \ref{5-20-11-21}~(iii), we obtain
\begin{align*}
\frac{|\mathcal{F}| |\mathcal{G}|}{q^{2\ell(k-t-1)} \max\{\theta_{t+2}, q\theta_{k-t}\}^2}
<\frac{529}{576},
\end{align*}
and so the conclusion follows.

(ii) By Lemmas~\ref{CLXXt}~(i) and \ref{chaohanglezenmeban}~(ii), we have
\begin{align}\label{FG<q=2u_0+FGST}
|\mathcal{F}|\leq u_0(\tau_t(\mathcal{F})) 2^{\ell(k-t)} +|\mathcal{F}_{\mathcal{S}_{k-t-1}}| ~~~~\text{and}~~~~ |\mathcal{G}|\leq u_0(\tau_t(\mathcal{G})) 2^{\ell(k-t)} +|\mathcal{G}_{\mathcal{T}_{k-t-1}}|.
\end{align}
For $U_1\in {V\brack t,0}$ and $U_2\in {V\brack t+1,0}$, Lemmas~\ref{FAG<tq}~(i) and \ref{|N'|} give
\begin{align}\label{F_U_1_U_2-1121_2-00}
|\mathcal{F}_{U_1}|\leq 2^{\ell(k- \tau_t(\mathcal{G}))} v(0,0,t,\tau_t(\mathcal{G})-1) ~~~~\text{and}~~~~
|\mathcal{F}_{U_2}|\leq 2^{\ell(k- \tau_t(\mathcal{G}))} v(0,0, t+1,\tau_t(\mathcal{G})-1).
\end{align}

\textbf{Case~1.} Suppose that neither $\mathcal{S}_{k-t-1}$ nor $\mathcal{T}_{k-t-1}$ contains a $t$-subspace, or that both contain a $t$-subspace.
If neither contains a $t$-subspace, then \eqref{han0ge-t}, \eqref{F_U_1_U_2-1121_2-00} and $\theta_{2}=3$ give
\begin{align}
|\mathcal{F}_{\mathcal{S}_{k-t-1}}| &\leq 3\theta_{t+1} 2^{\ell(k-\tau_t(\mathcal{G}))} v(0,0, t+1,\tau_t(\mathcal{G})-1), \label{nor-contain-t-F}\\
|\mathcal{G}_{\mathcal{T}_{k-t-1}}| &\leq 3\theta_{t+1} 2^{\ell(k-\tau_t(\mathcal{F}))} v(0,0, t+1, \tau_t(\mathcal{F})-1). \label{nor-contain-t-G}
\end{align}
If both contain a $t$-subspace, then $\mathcal{S}_{k-t-1} =\mathcal{T}_{k-t-1}=\{T\}$ for some $T\in {V\brack t,0}$ since $\mathcal{S}_{k-t-1}$ and $\mathcal{T}_{k-t-1}$ are antichains and are cross $t$-intersecting. Hence, \eqref{F_U_1_U_2-1121_2-00} gives
\begin{align}
|\mathcal{F}_{\mathcal{S}_{k-t-1}}| &\leq 2^{\ell(k-\tau_t(\mathcal{G}))} v(0,0,t, \tau_t(\mathcal{G})-1), \label{contain-a-t-F}\\
|\mathcal{G}_{\mathcal{T}_{k-t-1}}| &\leq 2^{\ell(k-\tau_t(\mathcal{F}))}v(0,0,t,,\tau_t(\mathcal{F})-1). \label{contain-a-t-G}
\end{align}
Therefore, \eqref{FG<q=2u_0+FGST}, \eqref{nor-contain-t-F}, \eqref{nor-contain-t-G}, \eqref{contain-a-t-F}, \eqref{contain-a-t-G} and Lemma~\ref{q=2-u_0<22515377}~(i) give
\begin{align*}
\frac{|\mathcal{F}||\mathcal{G}|} {2^{2\ell(k-t)}}\leq
&\left(u_0(\tau_t(\mathcal{F})) + \frac{\max\{3\theta_{t+1}, 2\theta_{k-t}\} v(0,0, t+1,\tau_t(\mathcal{G})-1)} {2^{\ell(\tau_t(\mathcal{G})-t)}}\right) \\ &\cdot \left(u_0(\tau_t(\mathcal{G})) + \frac{\max\{3\theta_{t+1}, 2\theta_{k-t}\} v(0,0, t+1,\tau_t(\mathcal{F})-1)} {2^{\ell(\tau_t(\mathcal{F})-t)}}\right)
<1,
\end{align*}
and so the conclusion follows.

\textbf{Case~2.} Suppose that $\mathcal{S}_{k-t-1}$ contains no $t$-subspace and $\left|\mathcal{T}_{k-t-1}\cap {V\brack t,0}\right|=1$. By \eqref{han1ge-t}, we have $|\mathcal{S}_{k-t-1}|\leq 3$ and $\left|\mathcal{T}_{k-t-1}\cap {V\brack t+1,0} \right|\leq 3\theta_{t+1}$. It follows from \eqref{F_U_1_U_2-1121_2-00} that
\begin{align}
|\mathcal{F}_{\mathcal{S}_{k-t-1}}| \leq 3\cdot 2^{\ell(k- \tau_t(\mathcal{G}))} v(0,0, t+1,\tau_t(\mathcal{G})-1), \label{11-21-2-58-F}\\
|\mathcal{G}_{\mathcal{T}_{k-t-1}}| \leq (2\theta_{k-t} +3\theta_{t+1}) 2^{\ell(k- \tau_t(\mathcal{F}))} v(0,0, t+1,\tau_t(\mathcal{F})-1). \label{11-21-2-58-G}
\end{align}
Therefore, \eqref{FG<q=2u_0+FGST}, \eqref{11-21-2-58-F}, \eqref{11-21-2-58-G} and Lemma~\ref{q=2-u_0<22515377}~(ii) give
\begin{align*}
\frac{|\mathcal{F}||\mathcal{G}|} {2^{2\ell(k-t)}}\leq
&\left(u_0(\tau_t(\mathcal{F})) + \frac{3 v(0,0, t+1,\tau_t(\mathcal{G})-1)} {2^{\ell(\tau_t(\mathcal{G})-t)}}\right) \\ &\cdot \left(u_0(\tau_t(\mathcal{G})) + \frac{(2\theta_{k-t}+ 3\theta_{t+1}) v(0,0, t+1,\tau_t(\mathcal{F})-1)} {2^{\ell(\tau_t(\mathcal{F})-t)}}\right)
<1,
\end{align*}
and so the conclusion follows.

\textbf{Case~3.} Suppose that $\left|\mathcal{T}_{k-t-1}\cap {V\brack t,0}\right|\geq 2$. By \eqref{han>2ge-t}, we have $|\mathcal{S}_{k-t-1}|=1$ and $\mathcal{T}_{k-t-1}\subseteq {V\brack t,0}$ with $\left|\mathcal{T}_{k-t-1}\right|\leq \theta_{t+1}$. It follows from \eqref{F_U_1_U_2-1121_2-00} that
\begin{align}
|\mathcal{F}_{\mathcal{S}_{k-t-1}}| \leq 2^{\ell(k- \tau_t(\mathcal{G}))} v(0,0, t+1,\tau_t(\mathcal{G})-1), \label{11-21-3-19-F}\\
|\mathcal{G}_{\mathcal{T}_{k-t-1}}| \leq \theta_{t+1} 2^{\ell(k- \tau_t(\mathcal{F}))} v(0,0, t,\tau_t(\mathcal{F})-1). \label{11-21-3-19-G}
\end{align}
Therefore, \eqref{FG<q=2u_0+FGST}, \eqref{11-21-3-19-F}, \eqref{11-21-3-19-G} and Lemma~\ref{q=2-u_0<22515377}~(iii) give
\begin{align*}
\frac{|\mathcal{F}||\mathcal{G}|} {2^{2\ell(k-t)}}\leq
&\left(u_0(\tau_t(\mathcal{F})) + \frac{v(0,0, t+1,\tau_t(\mathcal{G})-1)} {2^{\ell(\tau_t(\mathcal{G})-t)}}\right) \\ &\cdot \left(u_0(\tau_t(\mathcal{G})) + \frac{\theta_{t+1} v(0,0, t,\tau_t(\mathcal{F})-1)} {2^{\ell(\tau_t(\mathcal{F})-t)}}\right)
<1,
\end{align*}
and so the conclusion follows.

This proves (ii), and completes the proof.$\qed$

\section{Proofs of main theorems}\label{Proofs-main-theorems}

\subsection{Proof of Theorem~\ref{main-1}}

Let $x$ be a positive integer. Set $$f_1(x)={x\brack t}(\theta_{k-t+1})^{x-t} q^{\ell(k-x)}.$$

\begin{lem}\label{x-dec}
Let $k\geq t+1$ and $\ell\geq k+1+\delta_{2,q}$.  Then $f_1(x)$ is strictly decreasing for integers $t\leq x\leq k$.
\end{lem}
\proof For $t\leq x\leq k-1$, it follows from Lemma~\ref{q<q}~(ii) and $\ell\geq k+1+\delta_{2,q}$ that
$$\frac{f_1(x+1)}{f_1(x)}=\left(q^t+\frac{q^{t}-1} {q^{x-t+1}-1}\right) \theta_{k-t+1}q^{-\ell}\leq \theta_{t+1}\theta_{k-t+1}q^{-\ell}<\frac{q^{k+2-\ell}} {(q-1)^2}\leq 1,$$
and the lemma holds.
$\qed$

\textbf{\emph{Proof of Theorem \ref{main-1}.}}
We may assume that $\mathcal{F}$ and $\mathcal{G}$ are maximal cross $t$-intersecting families.
Suppose that $q\geq 3$. Since $\ell\geq k+1$, by Lemmas~\ref{FAG<tq}~(iii) and \ref{x-dec},
\begin{align*}
|\mathcal{F}||\mathcal{G}|\leq {\tau_t(\mathcal{F})\brack t}{\tau_t(\mathcal{G})\brack t}(\theta_{k-t+1})^{\tau_t(\mathcal{F})+\tau_t(\mathcal{G})-2t} q^{\ell(2k-\tau_t(\mathcal{F})-\tau_t(\mathcal{G}))} =f_1(\tau_t(\mathcal{F}))f_1(\tau_t(\mathcal{G}))\leq  
q^{2\ell(k-t)}.
\end{align*}
Equality in the last inequality holds if and only if $\tau_t(\mathcal{F})=\tau_t(\mathcal{G})=t$.

Suppose that $q=2$.
If $\tau_t(\mathcal{F})=t$ and $\tau_t(\mathcal{G})\geq t+1$, or $\tau_t(\mathcal{F})\geq t+1$ and $\tau_t(\mathcal{G})=t$, then Lemma~\ref{1.2-G>2-and-1.2-q=2-G>1}~(ii) gives $|\mathcal{F}| |\mathcal{G}|< 2^{2\ell(k-t)}$.
If $\tau_t(\mathcal{F})\geq t+1$, $\tau_t(\mathcal{G})\geq t+1$ and $k\geq t+2$, then Lemmas~\ref{N=0}~(ii), \ref{1<N<k-t-2}~(ii) and \ref{N>k-t-1}~(ii) give $|\mathcal{F}| |\mathcal{G}|< 2^{2\ell(k-t)}$.
If $\tau_t(\mathcal{F})\geq t+1$, $\tau_t(\mathcal{G})\geq t+1$ and $k=t+1$, then Lemma~\ref{Appendix} gives $|\mathcal{F}| |\mathcal{G}|\leq 2^{2k}< 2^{2\ell(k-t)}$.

Finally, it remains to consider $\tau_t(\mathcal{F}) =\tau_t(\mathcal{G})=t$.
There exist $T_f\in \mathcal{M}(\mathcal{F})$ and $T_g\in \mathcal{M}(\mathcal{G})$ with $\dim T_f=\dim T_g=t$.
By Lemma~\ref{MFMG}~(ii), we obtain $\dim(T_f\cap T_g)\geq t$, and thus $T_f=T_g=T$ for some $T\in {V\brack t,0}$. Since $T$ is a $t$-cover of both $\mathcal{F}$ and $\mathcal{G}$, we have $\mathcal{F}, \mathcal{G}\subseteq {V\brack k,0}_T$.
It follows from Lemma~\ref{|N'|} that $\left|{V\brack k,0}_{T}\right| =q^{\ell(k-t)}$, and so $|\mathcal{F}| |\mathcal{G}|\leq q^{2\ell(k-t)}$. Therefore, equality holds only if $\mathcal{F}= \mathcal{G}={V\brack k,0}_T$. Conversely, ${V\brack k,0}_T$ is $t$-intersecting, so these families attain equality.$\qed$

\subsection{Proof of Theorem~\ref{main-3}}

\textbf{\emph{Proof of Theorem \ref{main-3}.}}
Recall that $\mathcal{F}$ and $\mathcal{G}$ are maximal cross $t$-intersecting families with $\tau_t(\mathcal{F}\cup \mathcal{G})\geq t+1$. Assume that $|\mathcal{F}||\mathcal{G}|$ attains the maximum value.
Let $M\in {V\brack k+1,1}$, $S\in {V\brack t+1,0}$ and $T\in {M\brack t,0}$. By \eqref{p1} and \eqref{p2}, we have $p_1(\ell,k,t)=|\mathcal{A}(T,M)||\mathcal{B}(T,M)|$ and $p_2(\ell,k,t)=|{V\brack k,0}_S||\mathcal{H}_1(S)|$. Since $(\mathcal{A}(T,M),\mathcal{B}(T,M))$ and $({V\brack k,0}_S,\mathcal{H}_1(S))$ are two pairs of cross $t$-intersecting families with $\tau_t\left( \mathcal{A}(T,M) \cup\mathcal{B}(T,M)\right)\geq t+1$ and $\tau_t\left({V\brack k,0}_S\cup\mathcal{H}_1(S)\right)\geq t+1$, we have $$|\mathcal{F}| |\mathcal{G}| \geq \max\left\{p_1(\ell,k,t) ,p_2(\ell,k,t)\right\}.$$
If $\tau_t(\mathcal{F})=\tau_t(\mathcal{G})=t$, then Lemma~\ref{MFMG}~(ii) implies that $\tau_t(\mathcal{F}\cup \mathcal{G})=t$, a contradiction.
If either $\tau_t(\mathcal{F})=t$ and $\tau_t(\mathcal{G})\geq t+2$, or $\tau_t(\mathcal{F})\geq t+2$ and $\tau_t(\mathcal{G})=t$, then Lemma~\ref{1.2-G>2-and-1.2-q=2-G>1}~(i) gives a contradiction.

Suppose that $\tau_t(\mathcal{F}), \tau_t(\mathcal{G})\geq t+1$. If $k\geq t+2$, then Theorem~\ref{main-2} and Lemma~\ref{maxh_1h_2}~(iv) give
$$|\mathcal{F}| |\mathcal{G}| \leq \max\{(h_1(\ell,k; t+2,0))^2, (h_2(\ell,k,t))^2\} <\max\{p_1(\ell,k,t), p_2(\ell,k,t)\},$$
a contradiction.
If $k=t+1$, then Lemmas~\ref{Appendix} give $|\mathcal{F}| |\mathcal{G}| \leq q^{2(t+1)}<p_2(\ell,k,t)=\theta_{t+1}q^{\ell}-q\theta_{t}$, a contradiction.
Hence, $\{\tau_t(\mathcal{F}),\tau_t(\mathcal{G})\}=\{t,t+1\}$. By symmetry, it suffices to consider the case $(\tau_t(\mathcal{F}),\tau_t(\mathcal{G}))=(t,t+1)$.

Let $S\in \mathcal{T}_g$.
By Lemma~\ref{common-intersection}, we have $\cap_{F\in \mathcal{F}}F\subseteq S$ and $t\leq \dim\left(\cap_{F\in \mathcal{F}}F\right)\leq t+1$.
If $\dim\left(\cap_{F\in \mathcal{F}}F\right)=t+1$, then $\bigcap_{F\in \mathcal{F}}F=S$.
Since $S$ is a $t$-cover of $\mathcal{G}$, we have $\mathcal{F}\subseteq {V\brack k,0}_S$ and $\mathcal{G}\subseteq \mathcal{H}_1(S)$. Since ${V\brack k,0}_S$ and $\mathcal{H}_1(S)$ are cross $t$-intersecting, the maximality of $\mathcal{F},\mathcal{G}$ implies that $$(\mathcal{F}, \mathcal{G})=\left({V\brack k,0}_S, \mathcal{H}_1(S)\right) ~~~~\text{and}~~~~ |\mathcal F||\mathcal G|=p_2(\ell,k,t).$$

Assume that $\dim\left(\cap_{F\in \mathcal{F}}F\right)=t$. Set $T=\cap_{F\in \mathcal{F}}F$ and $M=\sum_{S\in \mathcal{T}_g}S$. Then $\mathcal{T}_f=\{T\}$ and $\mathcal{T}_g\subseteq {V\brack t+1,0}_T$. By Lemma~\ref{new-lemma}~(ii), we have $t+1\leq \dim M\leq k+1$.

Suppose that $\dim M\leq k$.
If $k=t+1$, then $\mathcal{F}=\mathcal{T}_g=\{M\}$, contrary to $\dim(\cap_{F\in \mathcal{F}}F)=t$. Hence, $k\geq t+2$.
It follows from Lemma~\ref{new-lemma}~(iii) that $|\mathcal{T}_g|\leq \theta_{k-t}$. Hence, Lemma~\ref{FAG<tq}~(iii) gives $|\mathcal{F}|\leq g(\theta_{k-t},t)$.
Let $S\in \mathcal{T}_g$ and $A\in {S\brack t}\setminus \{T\}$. Then $A$ is not a $t$-cover of $\mathcal{F}$. By Lemma~\ref{FAG<tq}~(ii), we obtain that $|\mathcal{G}_A|\leq q\theta_{k-t} q^{\ell(k-t-1)}$, and so
$$|\mathcal{G}|\leq |\mathcal{G}_T|+\sum_{A\in {S\brack t}\setminus \{T\}}|\mathcal{G}_A|\leq q^{\ell(k-t)}+ q\theta_{t} q\theta_{k-t} q^{\ell(k-t-1)} \leq q^{\ell(k-t)}+ q\theta_{t} \theta_{k-t+1} q^{\ell(k-t-1)}.$$
It follows from Lemma~\ref{pp}~(i) that $|\mathcal F||\mathcal G|<p_1(\ell,k,t)$, a contradiction.

Thus, $\dim M=k+1$, and Lemma~\ref{new-lemma}~(ii) gives $M\in {V\brack k+1,1}$. Since $\tau_t(\mathcal{G})=t+1$, we have $\mathcal{G}\setminus \mathcal{G}_T\neq \emptyset$. Let $G\in \mathcal{G}\setminus\mathcal{G}_T$. By Lemma~\ref{new-lemma}~(i), we have
$$\dim(T\cap G)=t-1,~M\subseteq T+G~~~~\text{and~so}~~~~M= T+G.$$
Therefore, $G\subseteq M$, and so $\mathcal{G}\subseteq\mathcal{B}(T,M)$. Moreover, every $F\in \mathcal{F}$ contains $T$, and so
$$\dim(F\cap M)=\dim(F\cap (T+G))\geq \dim(T+(F\cap G))\geq t+1.$$
Hence, $\mathcal{F}\subseteq \mathcal{A}(T,M)$. Since $\mathcal{A}(T,M)$ and $\mathcal{B}(T,M)$ are cross
$t$-intersecting, the maximality of $\mathcal{F}$ and $\mathcal{G}$ implies that $(\mathcal{F},\mathcal{G})=(\mathcal{A}(T,M), \mathcal{B}(T,M))$.
By Lemma~\ref{maxh_1h_2}~(i), if $k\geq 2t+1$, 
then
$$(\mathcal{F},\mathcal{G})=(\mathcal{A}(T,M), \mathcal{B}(T,M))~~~~\text{for~some}~~~~M\in {V\brack k+1,1}~~~~\text{and}~~~~T\in {M\brack t,0};$$
if $t+1\leq k\leq 2t$, then
$$(\mathcal{F},\mathcal{G})=\left({V\brack k,0}_S,\mathcal{H}_1(S)\right) ~~~~\text{for~some}~~~~S\in {V\brack t+1,0}.$$
This completes the proof.$\qed$

\subsection{Proof of Theorem~\ref{main-2}} \label{2(t+1)}

\textbf{\emph{Proof of Theorem \ref{main-2}.}}
Recall that $\mathcal{F}$ and $\mathcal{G}$ are maximal cross $t$-intersecting families with $\tau_t(\mathcal{F})\geq t+1$ and $\tau_t(\mathcal{G})\geq t+1$. Assume that $|\mathcal{F}||\mathcal{G}|$ attains the maximum value.
Both $\mathcal{H}_1(Z)$ and $\mathcal{H}_2(T,L,L)$ are two $t$-intersecting families with $t$-covering number $t+1$, where $Z\in {V\brack t+2,0}$, $L\in {V\brack k+1,1}$ and $T\in {L\brack t,0}$. Hence,
\begin{align}\label{h1h2<FG}
|\mathcal{F}||\mathcal{G}|\geq \max\left\{(h_1(\ell,k;t+2,0))^2, (h_2(\ell,k,t))^2\right\}.
\end{align}
If $\max\{\tau_t(\mathcal{F}), \tau_t(\mathcal{G})\}\geq t+2$, then Lemmas~\ref{N=0}~(i), \ref{1<N<k-t-2}~(i) and \ref{N>k-t-1}~(i) give
$$|\mathcal{F}||\mathcal{G}|<\max\left\{(h_1(\ell,k;t+2,0))^2, (h_2(\ell,k,t))^2\right\},$$ a contradiction. Thus, $\tau_t(\mathcal{F})=\tau_t(\mathcal{G})=t+1$. It follows from Lemma~\ref{T_f-neq-T_g-1515} and \eqref{h1h2<FG} that $\tau_t(\mathcal{T}_f)= \tau_t(\mathcal{T}_g)\in \{t,t+1\}$.

\textbf{Case~1.} $\tau_t(\mathcal{T}_f)=\tau_t(\mathcal{T}_g)=t+1$.
If neither $\mathcal T_f$ nor $\mathcal T_g$ is $t$-intersecting, then Lemma~\ref{both-not} gives either $|\mathcal{T}_f|=2$ and $|\mathcal{T}_g|\leq (q+1)^2$, $|\mathcal{T}_f|\leq (q+1)^2$ and $|\mathcal{T}_g|=2$, or $|\mathcal{T}_f|\leq 2q+1$ and $|\mathcal{T}_g|\leq 2q+1$.
By Lemmas~\ref{FAG<tq}~(iii), \ref{2-q+1_2-2q+1}~(i) and (ii), we have
$$|\mathcal{F}||\mathcal{G}|\leq \max\{g(2,t+1)g((q+1)^2,t+1) , (g(2q+1,t+1))^2\} <\max\left\{(h_1(\ell,k;t+2,0))^2, (h_2(\ell,k,t))^2\right\},$$
a contradiction. Then at least one of $\mathcal T_f$ and  $\mathcal T_g$ is $t$-intersecting.
By symmetry, suppose $\mathcal T_f$ is $t$-intersecting. Lemma~\ref{Z-t+2-01} gives a subspace $Z$ of type $(t+2,0)$ or $(t+2,1)$ with $\mathcal{T}_f\subseteq{Z\brack t+1,0}$.

Recall that $\mathcal{M}(\mathcal{F})$ and $\mathcal{M}(\mathcal{G})$ are cross $t$-intersecting by Lemma~\ref{MFMG}~(ii), and $\mathcal{T}_f=\mathcal{M}(\mathcal{F})\cap {V\brack t+1,0}$ and $\mathcal{T}_g=\mathcal{M}(\mathcal{G})\cap {V\brack t+1,0}$.
Let $S\in \mathcal{M}(\mathcal{G})$. Then $\dim(S\cap Z)\geq t$.
If $\dim(S\cap Z)=t$, then $S\cap A=S\cap Z$ for all $A\in \mathcal{T}_f$, and so $S\cap Z$ is a $t$-cover of $\mathcal{T}_f$, contrary to $\tau_t(\mathcal{T}_f)=t+1$. Hence, $\dim(S\cap Z)\geq t+1$. It follows from Lemma~\ref{MFMG}~(i) that $\dim(F\cap Z)\geq t+1$ for all $F\in \mathcal{F}$, and so $\mathcal{F}\subseteq \mathcal{H}_1(Z)$.
Moreover, $\mathcal{T}_g\subseteq {Z\brack t+1,0}$ and $\mathcal{T}_g$ is $t$-intersecting. Similarly,  $\mathcal{G}\subseteq \mathcal{H}_1(Z)$.
Since $\mathcal{H}_1(Z)$ is $t$-intersecting, maximality of $\mathcal{F}$ and $\mathcal{G}$ gives $\mathcal{F}=\mathcal{G}=\mathcal{H}_1(Z)$.
It follows from \eqref{h1h2<FG}, Lemma~\ref{maxh_1h_2}~(ii) and (iii) that $Z$ has type $(t+2,0)$ and that $k\leq 2t+1$. This proves (i).

\textbf{Case~2.} $\tau_t(\mathcal{T}_f)=\tau_t(\mathcal{T}_g)=t$.
Then $\mathcal{T}_f\cup\mathcal{T}_g$ is a $t$-intersecting family. If $\tau_t(\mathcal{T}_f\cup\mathcal{T}_g)=t+1$, then Lemma~\ref{Z-t+2-01} gives a $(t+2)$-subspace $Z$ such that $\mathcal{T}_f\cup\mathcal{T}_g\subseteq {Z\brack t+1,0}$. It follows from $\tau_t(\mathcal{T}_f)=\tau_t(\mathcal{T}_g)=t$ that there exist $T_f,T_g\in{V\brack t,0}$ satisfying $\mathcal{T}_f\subseteq {Z\brack t+1,0}_{T_f}$ and $\mathcal{T}_g\subseteq {Z\brack t+1,0}_{T_g}$. Thus $|\mathcal{T}_f|,|\mathcal{T}_g|\leq \theta_2<2q+1$. Lemmas~\ref{FAG<tq}~(iii) and \ref{2-q+1_2-2q+1}~(i) give
\begin{align*}
|\mathcal{F}||\mathcal{G}|\leq (g(\theta_{2},t+1))^2 <(g(2q+1,t+1))^2 <\max\left\{(h_1(\ell,k;t+2,0))^2, (h_2(\ell,k,t))^2\right\},
\end{align*}
which contradicts \eqref{h1h2<FG}.
Hence, $\tau_t(\mathcal{T}_f\cup\mathcal{T}_g)=t$, and so there exists $T\in {V\brack t,0}$ such that $\mathcal{T}_f\cup\mathcal{T}_g\subseteq {V\brack t+1,0}_T$. Write
$M_f=\sum_{A\in\mathcal{T}_f}A$ and $M_g=\sum_{B\in\mathcal{T}_g}B.$
By Lemma~\ref{new-lemma}~(ii), we have $\dim M_f,\dim M_g\leq k+1$. If $\min\{\dim M_f, \dim M_g\}\leq k$, then Lemma~\ref{min-M_f-M_g<k} gives
$$|\mathcal{F}||\mathcal{G}| <\max\left\{(h_1(\ell,k;t+2,0))^2, (h_2(\ell,k,t))^2\right\},$$
a contradiction.
Therefore, it follows from Lemma~\ref{new-lemma}~(ii) that $M_f,M_g\in {V\brack k+1,1}_T$.

Let $F\in \mathcal{F}\setminus \mathcal{F}_T$ and $G\in \mathcal{G}\setminus \mathcal{G}_T$. Then Lemma~\ref{new-lemma}~(i) gives $\dim(F\cap T)=\dim(G\cap T) =t-1$ and $M_f\subseteq F+T$. Since $\dim M_f=k+1=\dim(F+T)$, we obtain $M_f=F+T$. Similarly, we have $M_g=G+T$. Hence, $F\subseteq M_f$, and so $\mathcal{F}\setminus \mathcal{F}_T\subseteq \left\{F\in{M_f\brack k,0} : T\nsubseteq F\right\}$.
For each $F\in \mathcal{F}_T$, by $\dim(F\cap G)\geq t$, we obtain
$$\dim(F\cap M_g)=\dim(F\cap (G+T))\geq \dim((F\cap G)+T)\geq t+1,$$
and so $\mathcal{F}_T\subseteq \left\{F\in {V\brack k,0} : T\subseteq F, \dim(F\cap M_g)\geq t+1\right\}$. Therefore, $$\mathcal{F}=\mathcal{F}_T\cup (\mathcal{F}\setminus \mathcal{F}_T)\subseteq \mathcal{H}_2(T,M_g,M_f) ~~~~\text{and,~similarly,} ~~~~\mathcal{G}\subseteq \mathcal{H}_2(T,M_f,M_g).$$
By \eqref{h_2}, we have $|\mathcal{H}_2(T,M_g,M_f)| =|\mathcal{H}_2(T,M_f,M_g)|=h_2(\ell,k,t)$. Together with \eqref{h1h2<FG}, we obtain
$$\max\left\{(h_1(\ell,k;t+2,0))^2, (h_2(\ell,k,t))^2\right\} \leq |\mathcal{F}||\mathcal{G}|\leq (h_2(\ell,k,t))^2.$$
Hence, $(\mathcal{F}, \mathcal{G})=(\mathcal{H}_2(T,M_g,M_f), \mathcal{H}_2(T,M_f,M_g))$. Since $\mathcal{F}$ and $\mathcal{G}$ are cross $t$-intersecting, Lemma~\ref{LcapM-qt=21} implies that either $\dim(M_f\cap M_g) \geq t+2$, or $(q,t)=(2,1)$ and $M_f\cap M_g\in {V\brack 2,1}$. It follows from Lemma~\ref{maxh_1h_2}~(ii) that (ii) holds.

This completes the proof.$\qed$

\section{Some inequalities}\label{ineq}

In this section, we prove some inequalities used in the proof of main theorems. We always assume that $\ell$, $k$ and $t$ are positive integers with $\ell\geq k$.

Let $p_1(\ell,k,t)$, $p_2(\ell,k,t)$, $h_1(\ell,k;t+2,0)$ and $h_2(\ell,k,t)$ be as in \eqref{p1}, \eqref{p2}, \eqref{h_1} and \eqref{h_2}, respectively. Set $\widetilde{p}_i(\ell,k,t)=p_i(\ell,k,t)\cdot q^{-\ell(2k-2t-1)}$ for $i\in \{1,2\}$,  $\widetilde{h}_1(\ell,k;t+2,0)=h_1(\ell,k;t+2,0)\cdot q^{-\ell(k-t-1)}$ and $\widetilde{h}_2(\ell,k,t)=h_2(\ell,k,t)\cdot q^{-\ell(k-t-1)}$. Then
\begin{align}
\widetilde{p}_1(\ell,k,t)&=q^\ell\left(1-\prod^{k-t}_{i=1} (1-q^{i-\ell})\right)\left( 1+ q^{k-t-\ell(k-t)}(q^t-1)\right),\label{p1-new}\\
\widetilde{p}_2(\ell,k,t) &=\theta_{t+1}-q^{1-\ell}\theta_{t},\label{p2-new}\\
\widetilde{h}_1(\ell,k;t+2,0) &=\theta_{t+2}-q^{1-\ell}\theta_{t+1},\label{h_1-}\\
\widetilde{h}_2(\ell,k,t) &=q^\ell\left(1-\prod^{k-t}_{i=1} (1-q^{i-\ell})\right) +q^{1-(\ell-1)(k-t-1)}(q^t-1).\label{h_2-}
\end{align}

\begin{lem}\label{fuzhu}
Let $k\geq t+1$ and $\ell\geq k+2+\delta_{2,q}$. Then the following hold.
\begin{enumerate}[\rm(i)]
  \item $q\theta_{k-t}\geq q^\ell\left(1-\prod^{k-t}_{i=1} (1-q^{i-\ell})\right) >\dfrac{23}{24}q\theta_{k-t}.$
  \item $q^{2-\ell} \theta_{t+1}\theta_{k-t-1}< \dfrac{1-q^{-t-1}}{q^{\delta_{2,q}}(q-1)^{2}}$.
  \item $h_2(\ell,k,t)>\frac{23}{24}q\theta_{k-t}\cdot q^{\ell(k-t-1)}$.
  \item If $k\geq t+2$, then $h_1(\ell,k;t+2,0) > \dfrac{23}{24}\theta_{t+2}\cdot q^{\ell(k-t-1)}$.
\end{enumerate}
\end{lem}
\proof (i) Since $0<q^{i-\ell}<1$ for $1\leq i\leq k-t$, by \eqref{x}, we have
\begin{align}\label{123058}
q\theta_{k-t} =q^{\ell}\sum_{i=1}^{k-t} q^{i-\ell} \geq q^{\ell}\left( 1 -\prod_{i=1}^{k-t} (1-q^{i-\ell})\right) \geq q\theta_{k-t}- q^{-\ell}\sum_{1\leq i<j\leq k-t}q^{i+j},
\end{align}
and so the first inequality holds.
Since
$(q\theta_{k-t})^{-2} \sum_{i=1}^{k-t}q^{2i} =\frac{q-1}{q+1}\cdot \frac{q^{k-t}+1}{q^{k-t}-1} >\frac{q-1}{q+1},$
we obtain
$$\sum_{1\leq i<j\leq k-t}q^{i+j} =\frac{1}{2} \left((q\theta_{k-t})^2 -\sum_{i=1}^{k-t}q^{2i} \right) <\frac{1}{2} \left(1 -\frac{q-1}{q+1} \right)(q\theta_{k-t})^2 =\frac{(q\theta_{k-t})^2} {q+1}.$$
It follows from $\ell\geq k+2+\delta_{2,q}$ that
$\frac{q\theta_{k-t}} {q^{\ell}}= \frac{q(q^{k-t}-1)} {q^{\ell}(q-1)} <\frac{q^{k-t+1-\ell}} {q-1}\leq \frac{1}{8}.$
Hence, \eqref{123058} gives
$$q^{\ell}\left(1 -\prod_{i=1}^{k-t} (1-q^{i-\ell})\right) \geq q\theta_{k-t}- \frac{(q\theta_{k-t})^2} {q^{\ell} (q+1)}> \frac{23}{24}q\theta_{k-t},$$ and (i) holds.

(ii) We have
$$q^{2-\ell} \theta_{t+1}\theta_{k-t-1}=q^{2-\ell} \frac{(q^{t+1}-1)(q^{k-t-1}-1)}{(q-1)^2}= \frac{(1-q^{-t-1})(1-q^{-k+t+1})}{q^{\delta_{2,q}}(q-1)^{2}}.$$
It follows from $1-q^{-k+t+1}< 1$ that (ii) holds.

(iii) It follows from \eqref{h_2} and (i) that $\widetilde{h}_2(\ell,k,t) >q^{\ell} \left(1-\prod_{i=1}^{k-t} (1-q^{i-\ell})\right) >\frac{23}{24}q\theta_{k-t}.$ By \eqref{h_2-}, (iii) holds.

(iii) It follows from \eqref{h_1} and Lemma~\ref{q<q}~(i) that
$\widetilde{h}_1(\ell,k;t+2,0) =\theta_{t+2} -\theta_{t+1}\cdot q^{1-\ell} >\theta_{t+2} (1-q^{-\ell}).$
Since $q^{\ell}\geq 64$ if $q=2$, and $q^{\ell}\geq 3^5$ if $q\geq 3$, we have $1-q^{-\ell}>\frac{23}{24}$. By \eqref{h_1-}, (iv) holds.$\qed$

\begin{lem}\label{maxh_1h_2}
Let $k\geq t+1$ and $\ell\geq k+2+\delta_{2,q}$. Then the following hold.
\begin{enumerate}[\rm(i)]
  \item We have $p_1(\ell,k,t)>p_2(\ell,k,t)$ if $k\geq 2t+1$, and $p_2(\ell,k,t)>p_1(\ell,k,t)$ if $t+1\leq k\leq 2t$.
  \item We have $h_1(\ell,k;t+2,0) >h_2(\ell,k,t)$ if $t+2\leq k\leq 2t+1$, and $h_2(\ell,k,t) >h_1(\ell,k;t+2,0)$ if $k\geq 2t+2$.
  \item If $k\geq t+2$, then $h_1(\ell,k;t+2,0) >h_1(\ell,k;t+2,1).$
  \item If $k\geq t+2$, then $(h_1(\ell,k;t+2,0))^2<p_2(\ell,k,t)$ and $(h_2(\ell,k,t))^2<p_1(\ell,k,t)$.
\end{enumerate}
\end{lem}
\proof From \eqref{p1-new}--\eqref{h_2-}, it suffices to consider $\widetilde{p}_1(\ell,k,t)$, $\widetilde{p}_2(\ell,k,t)$, $\widetilde{h}_1(\ell,k;t+2,0)$ and $\widetilde{h}_2(\ell,k,t)$ in (i)--(iii).

(i) If $k\geq 2t+1$, then $k-t\geq t+1$. It follows from \eqref{p1-new}, \eqref{p2-new} and Lemma~\ref{fuzhu}~(i) that
$$\widetilde{p}_1(\ell,k,t) >\frac{23}{24}q\theta_{k-t} \geq \frac{23}{24}q\theta_{t+1} >\theta_{t+1}> \widetilde{p}_2(\ell,k,t).$$

Suppose $t+1\leq k\leq 2t$.
Since
\begin{align*}
q\theta_{k-t} q^{k-t-\ell(k-t)} (q^t-1) <
\frac{q^{k-t+1+k-\ell(k-t)}} {q-1}\leq \frac{q^{-\delta_{2,q}}} {q-1}\leq \frac{1}{2},
\end{align*}
by \eqref{p1-new} and Lemma~\ref{fuzhu}~(i), we have
$\widetilde{p}_1(\ell,k,t) < q\theta_{k-t} +\frac{1}{2}.$
Moreover, by \eqref{p2-new},
$$\widetilde{p}_2(\ell,k,t)> \theta_{t+1}-\frac{q^{t+1-\ell}} {q-1}\geq \theta_{t+1}-\frac{q^{-2}} {q-1}>\theta_{t+1}-\frac12.$$
It follows from $q\theta_{k-t} \leq q\theta_{t}=\theta_{t+1}-1$ that $\theta_{t+1}-\frac12\geq q\theta_{k-t} +\frac{1}{2}$, and so (i) holds.

(ii) If $t+2\leq k\leq 2t+1$, then $q\theta_{k-t}\leq \theta_{t+2}-1$. Since $k\geq t+2$, we have
$$q^{k-t-\ell(k-t-1)} (q^t-1)<q^{k-\ell(k-t-1)} \leq q^{k-\ell}\leq \frac{1}{4}.$$
By \eqref{h_1-}, \eqref{h_2-} and Lemma~\ref{fuzhu}~(i), we have
\[
 \frac{h_1(\ell,k;t+2,0)-h_2(\ell,k,t)}{q^{\ell(k-t-1)}}
 \geq1-q^{1-\ell}\theta_{t+1}-q^{k-\ell(k-t-1)}
 >1-\frac{q^{t+2-\ell}}{q-1}-q^{k-\ell}>0.
\]
If $k\geq2t+2$, then $q\theta_{k-t}\geq q\theta_{t+2}$. Lemma~\ref{fuzhu}~(iii) and $23q/24>1$ give the result.

(iii) By \eqref{h_3} and \eqref{h_1}, the difference is $q^{\ell(k-t-1)}\theta_{t+1}(1-q^{1-\ell})>0$.

(iv) By \eqref{h_1} and \eqref{h_2},
\[
 h_1(\ell,k;t+2,0)<q^{\ell(k-t-1)}\theta_{t+2},\qquad
 h_2(\ell,k,t)<q^{\ell(k-t-1)}(q\theta_{k-t}+1).
\]
The second inequality follows from Lemma~\ref{fuzhu}~(i) and $q^{k-t}(q^t-1)<q^k<q^{\ell(k-t-1)}$. Hence
\begin{align*}
 \frac{\theta_{t+2}^2}{q^\ell\theta_{t+1}}
 &\leq(q+1)^2q^{-\ell}\theta_{t+1}
 <\frac{(q+1)^2}{q^{3+\delta_{2,q}}(q-1)}\leq\frac9{16},\\
 \frac{(q\theta_{k-t}+1)^2}{q^\ell q\theta_{k-t}}
 &\leq(1+1/6)^2/8<\frac{23}{24}.
\end{align*}
Here $\theta_{t+2}=q\theta_{t+1}+1\leq(q+1)\theta_{t+1}$, $\ell\geq t+4+\delta_{2,q}$, $q\theta_{k-t}\geq6$ and $q^{1-\ell}\theta_{k-t}<q^{-t}/4\leq1/8$. By \eqref{p2-new}, we have
\begin{equation}\label{p2-lower}
\widetilde p_2(\ell,k,t)>\theta_{t+1}(1-q^{-\ell})>\frac{23}{24}\theta_{t+1}.
\end{equation}
Together with \eqref{p1-new} and Lemma~\ref{fuzhu}~(i), this proves (iv).$\qed$

Let $g(x,y)$ and $v(x,y,z,w)$ be as in \eqref{g} and \eqref{v-x-y-z-w}. Set $\widetilde{g}(x,y)=g(x,y)\cdot q^{-\ell(k-t-1)}$. Then
\begin{align}\label{g-}
\widetilde{g}(x,t+1)=x +\theta_{t+1}q^3\theta_{k-t}\theta_{k-t-1}q^{-\ell}.
\end{align}
For $t\leq x\leq k$, it follows from the product formula for the Gaussian coefficient that
\begin{align}\label{v-x-y-z-w-yinyong}
v(x,t,t,k-1) =\frac{q^{t(x-t)+(k-t)(k-t+1)}} {(q-1)^{k-t}} \prod_{j=t+1}^{x}(1-q^{-j}) \prod_{j=x-t+1}^{k-t} (1-q^{-j}).
\end{align}

\begin{lem}\label{pp}
Let $k\geq t+1$ and $\ell\geq k+2+\delta_{2,q}$. Then the following hold.
\begin{enumerate}[\rm(i)]
  \item $g(\theta_{k-t},t)\left(q^{\ell(k-t)} +q\theta_t\theta_{k-t+1}q^{\ell(k-t-1)}\right) <p_1(\ell,k,t)$.
  \item Let $x$ and $r$ be integers with $t\leq r\leq x\leq k$. If $k\geq t+2$ and $x\geq t+2$, then
      \begin{align*}
      v(0,0,r,x-1)\left({r\brack t}\left(1-\theta_{k-t} q^{1-\ell}\right) +{x\brack t}\theta_{k-t} q^{1-\ell}\right)q^{\ell(2k-t-x)} <\max\{p_1(\ell,k,t), p_2(\ell,k,t)\}.
      \end{align*}
\end{enumerate}
\end{lem}
\proof
(i) Since $\ell\geq k+2+\delta_{2,q}$, we have
$$q^{2-\ell}\theta_{k-t-1}<\frac{q^{k-t+1-\ell}}{q-1}\leq\frac18,\qquad
q^{1-\ell}\theta_t\theta_{k-t+1}<\frac{q^{k+2-\ell}}{(q-1)^2}\leq\frac12.$$
By \eqref{g}, we have
\begin{align*}
&\frac{g(\theta_{k-t},t)(q^{\ell(k-t)}+q\theta_t\theta_{k-t+1}q^{\ell(k-t-1)})}{q\theta_{k-t}q^{\ell(2k-2t-1)}}\\
&=\left(\frac1q+q^{2-\ell}\theta_{k-t-1}\right)(1+q^{1-\ell}\theta_t\theta_{k-t+1})
<\left(\frac12+\frac18\right)\left(1+\frac12\right)=\frac{15}{16}<\frac{23}{24}.
\end{align*}
Hence (i) follows from \eqref{p1-new} and Lemma~\ref{fuzhu}~(i).

(ii) By \eqref{v-x-y-z-w}, we have
$$\frac{v(0,0,r,x-1)}{q^{\ell(x-t)}}=q^{-\ell(r-t)}\prod_{j=r}^{x-1}q^{j-t+1-\ell}\theta_{k-j}.$$
For $t\leq j<k$ we have
\[
 q^{j-t+1-\ell}\theta_{k-j}
 < q^{-t}\frac{q^{k+1-\ell}}{q-1}\leq q^{-t}/4.
\]
Also ${x\brack t}\leq\theta_{t+1}^{x-t}$ by Lemma~\ref{q<q}~(iii) with $i=x-t$, and $\theta_{t+1}q^{-t}<2$.

If $r=t$, then
\begin{align*}
&\frac{v(0,0,t,x-1)(1-q^{1-\ell}\theta_{k-t}+{x\brack t}q^{1-\ell}\theta_{k-t})}{q^{\ell(x-t-1)}q\theta_{k-t}}\\
 &\leq\prod_{j=t+1}^{x-1}q^{j-t+1-\ell}\theta_{k-j}
 \left(1+{x\brack t} q^{1-\ell}\theta_{k-t}\right)\\
 &\qquad\leq(q^{-t}/4)^{x-t-1}
       +(\theta_{t+1}q^{-t}/4)^{x-t}
 \leq1/8+1/4=3/8.
\end{align*}
Here $x-t\geq2$.

Suppose $r\geq t+1$. Since $0<q^{1-\ell}\theta_{k-t}<1$ and ${r\brack t}\leq{x\brack t}$, we have
\begin{align*}
 &\frac{v(0,0,r,x-1)({r\brack t}(1-q^{1-\ell}\theta_{k-t})+{x\brack t}q^{1-\ell}\theta_{k-t})}{q^{\ell(x-t-1)}\theta_{t+1}}\\
 &\leq\frac{q^{-\ell(r-t-1)}}{\theta_{t+1}}
 (q^{-t}/4)^{x-r}\theta_{t+1}^{x-t}\\
 &=(\theta_{t+1}q^{-\ell})^{r-t-1}
 (\theta_{t+1}q^{-t}/4)^{x-r}
 \leq2^{-(x-t-1)}\leq\frac12.
\end{align*}
Indeed, $\theta_{t+1}q^{-\ell}<2q^{t-\ell}\leq1/8$, and the exponents add to $x-t-1$. Since $2k-t-x+x-t-1=2k-2t-1$, we obtain
\begin{align*}
&v(0,0,r,x-1)\left({r\brack t}(1-q^{1-\ell}\theta_{k-t})+{x\brack t}q^{1-\ell}\theta_{k-t}\right)q^{\ell(2k-t-x)}\\
&\leq\frac12\max\{q\theta_{k-t},\theta_{t+1}\}q^{\ell(2k-2t-1)}<\max\{p_1(\ell,k,t),p_2(\ell,k,t)\},
\end{align*}
where the last inequality follows from \eqref{p1-new}, Lemma~\ref{fuzhu}~(i) and \eqref{p2-lower}.
$\qed$

\begin{lem}\label{2-q+1_2-2q+1}
Let $k\geq t+2$ and $\ell\geq k+2+\delta_{2,q}$. Then the following hold.
\begin{enumerate}[\rm(i)]
  \item $(g(2q+1,t+1))^2 <\max\{ (h_1(\ell,k; t+2,0))^2, (h_2(\ell,k,t))^2\}$.
  \item $g(2,t+1) g((\theta_2)^2,t+1) <(h_2(\ell,k,t))^2$.
  \item If $q\geq 3$, then $g(q\theta_{k-t}, t+1)g(\theta_{k-t}, t+1)<\max\{(h_1(\ell,k; t+2,0))^2, (h_2(\ell,k,t))^2\}$.
  \item $g(\theta_{t+2},t+1)\left(\theta_2 +(\theta_{t+2}-\theta_2)q^2\theta_{k-t-1}q^{-\ell}\right) q^{\ell(k-t-1)} <\max\{(h_1(\ell,k; t+2,0))^2, (h_2(\ell,k,t))^2\}$.
  \item $g(q\theta_{k-t}+\theta_{t+2} -\theta_2 ,t+1) \left(\theta_2+\theta_2(\theta_2-1) q^2\theta_{k-t-1}q^{-\ell} +q^4\theta_{t-1}q^{-\ell}\right)q^{\ell(k-t-1)} <\max\{(h_1(\ell,k; t+2,0))^2, (h_2(\ell,k,t))^2\}$.
  \item $g(\theta_{t+1}q\theta_{k-t},t+1) \left(1+(\theta_2^2-1) q^2\theta_{k-t-1}q^{-\ell} +q^4\theta_{t-1}q^{-\ell}\right) q^{\ell(k-t-1)} <\max\{(h_1(\ell,k; t+2,0))^2,\\ (h_2(\ell,k,t))^2\}$.
\end{enumerate}
\end{lem}
\proof
By Lemma~\ref{fuzhu}~(iii) and (iv), we have
\begin{equation}\label{square-lower}
\max\{(\widetilde h_1(\ell,k;t+2,0))^2,(\widetilde h_2(\ell,k,t))^2\}>\frac{529}{576}\max\{\theta_{t+2},q\theta_{k-t}\}^2.
\end{equation}
By \eqref{g-} and Lemma~\ref{fuzhu}~(ii),
$$\frac{\widetilde g(x,t+1)}{q\theta_{k-t}}=\frac{x}{q\theta_{k-t}}+\theta_{t+1}q^{2-\ell}\theta_{k-t-1}
<\frac{x}{q\theta_{k-t}}+\frac{1}{q^{\delta_{2,q}}(q-1)^2}.$$
Moreover,
$$q^{2-\ell}\theta_{k-t-1}<\frac{q^{-t-1-\delta_{2,q}}}{q-1},\qquad
q^{4-\ell}\theta_{t-1}<\frac{q^{1-(k-t)-\delta_{2,q}}}{q-1}.$$

(i) If $q\geq3$, then $\widetilde g(2q+1,t+1)/{\max\{\theta_{t+2},q\theta_{k-t}\}}<(2q+1)/(q(q+1))+1/4\leq 7/12+1/4<23/24$.
If $q=2$ and $k-t\geq3$, then $\widetilde g(5,t+1)/{\max\{\theta_{t+2},q\theta_{k-t}\}}<5/14+1/2<23/24$.
If $q=k-t=2$, then $4\theta_{t+1}2^{-\ell}<2^{t+3-\ell}\leq1/4$. Hence
$\widetilde g(5,t+1)/{\max\{\theta_{t+2},q\theta_{k-t}\}}<(5+6/4)/7=13/14<23/24$. By \eqref{square-lower}, (i) holds.

(ii) If $q\geq3$ or $q=2$ and $k-t\geq3$, then
\begin{align*}
\frac{\widetilde g(2,t+1)\widetilde g((q+1)^2,t+1)}{(q\theta_{k-t})^2}
<\begin{cases}
(\frac16+\frac14)(\frac43+\frac14),&q\geq3,\\
(\frac2{14}+\frac12)(\frac9{14}+\frac12),&q=2,\ k-t\geq3
\end{cases}
<\frac{529}{576}.
\end{align*}
Suppose $q=k-t=2$. By \eqref{h_2-} and \eqref{g-}, we have
\begin{align*}
&(\widetilde h_2(\ell,k,t))^2-\widetilde g(2,t+1)\widetilde g(9,t+1)\\
&=(6+(4\cdot2^t-12)2^{-\ell})^2
 -(2+(48\cdot2^t-24)2^{-\ell})(9+(48\cdot2^t-24)2^{-\ell})\\
&=18-480\cdot2^{t-\ell}-2288\cdot2^{2t-2\ell}
 +2^{-\ell}(120+2208\cdot2^{t-\ell}-432\cdot2^{-\ell})\\
&>18-\frac{480}{32}-\frac{2288}{1024}=\frac{49}{64}>0.
\end{align*}
Together with Lemma~\ref{fuzhu}~(iii), this proves (ii).

(iii) Since $q\geq3$, we have
$$\frac{\widetilde g(q\theta_{k-t},t+1)\widetilde g(\theta_{k-t},t+1)}{\max\{\theta_{t+2},q\theta_{k-t}\}^2}
<\left(1+\frac14\right)\left(\frac13+\frac14\right)<\frac{529}{576}.$$

(iv) Since $\theta_2/\theta_{t+2}\leq(q+1)/(q^2+q+1)\leq3/7$, we have
$$\frac{\widetilde g(\theta_{t+2},t+1)}{\max\{\theta_{t+2},q\theta_{k-t}\}}
\frac{\theta_2+(\theta_{t+2}-\theta_2)q^{2-\ell}\theta_{k-t-1}}{\max\{\theta_{t+2},q\theta_{k-t}\}}
<\left(1+\frac12\right)\left(\frac37+\frac18\right)<\frac{529}{576}.$$

(v) If $q\geq3$, then $q^{2-\ell}\theta_{k-t-1}<1/(4\theta_{t+1})$ by Lemma~\ref{fuzhu}~(ii). Hence
\begin{align*}
&\frac{\widetilde g(q\theta_{k-t}+\theta_{t+2}-\theta_2,t+1)}{\max\{\theta_{t+2},q\theta_{k-t}\}}
\frac{\theta_2+q\theta_2q^{2-\ell}\theta_{k-t-1}+q^{4-\ell}\theta_{t-1}}{\max\{\theta_{t+2},q\theta_{k-t}\}}\\
&<\left(2+\frac14\right)\left(\frac4{13}\left(1+\frac14\right)+\frac1{78}\right)<\frac{529}{576}.
\end{align*}
If $q=2$ and ${\max\{\theta_{t+2},q\theta_{k-t}\}}\geq14$, then the same expression is less than
$(2+1/2)(3+6/8+1/4)/14<529/576$. Otherwise, $q=k-t=2$ and $t=1$. Since $\ell\geq6$, it is at most
$(6+7-3+72/64)(3+24/64)/49<529/576$.

(vi) By \eqref{g-}, we have
$$\frac{\widetilde g(\theta_{t+1}q\theta_{k-t},t+1)}{\max\{\theta_{t+2},q\theta_{k-t}\}^2}
=\frac{\theta_{t+1}q\theta_{k-t}}{\max\{\theta_{t+2},q\theta_{k-t}\}^2}(1+q^{2-\ell}\theta_{k-t-1})
<\frac1q(1+q^{2-\ell}\theta_{k-t-1}).$$
If $q\geq3$, then $q^{2-\ell}\theta_{k-t-1}<1/(4(q+1))\leq1/16$. Hence
\begin{align*}
&\frac{\widetilde g(\theta_{t+1}q\theta_{k-t},t+1)}{\max\{\theta_{t+2},q\theta_{k-t}\}^2}
(1+(\theta_2^2-1)q^{2-\ell}\theta_{k-t-1}+q^{4-\ell}\theta_{t-1})\\
&<\frac{17}{16}\left(\frac1q+\frac{q+1}{4q}+\frac1{6q}\right)
\leq\frac{17}{16}\left(\frac13+\frac13+\frac1{18}\right)<\frac{529}{576}.
\end{align*}
If $q=2$, then $4\cdot2^{-\ell}\theta_{k-t-1}<2^{-t-2}$, and for $k-t=2$ it is at most $2^{-t-3}$. Since $\theta_0=0$ and $\theta_{t+1}/{\max\{\theta_{t+2},q\theta_{k-t}\}}\leq3/14$ for $t=1$, $k-t\geq3$, the above expression is at most
$$\begin{cases}
\frac12(1+\frac1{16})(1+\frac8{16}),&t=1,\ k-t=2,\\
\frac3{14}(1+\frac18)(1+\frac88),&t=1,\ k-t\geq3,\\
\frac12(1+\frac1{32})(1+\frac8{32}+\frac14),&t\geq2,\ k-t=2,\\
\frac12(1+\frac1{16})(1+\frac8{16}+\frac18),&t\geq2,\ k-t\geq3.
\end{cases}$$
Each of these numbers is less than $529/576$. By \eqref{square-lower}, (iii)--(vi) hold.
$\qed$

\begin{lem}\label{long-ineq}
Let $k\geq t+2$ and $\ell\geq k+2+\delta_{2,q}$. Then the following hold.
\begin{enumerate}[\rm(i)]
  \item If $k\geq t+3$, then $\dfrac{v(k-1, t, t, k-1)} {q^{\ell(k-t-1)}\max\{\theta_{t+2}, q\theta_{k-t}\}} +\sum_{j=2}^{k-t-1} \dfrac{{t+j-1\brack t}(\theta_{j+1})^{j}q^{-\ell(j-1)}}{\max\{\theta_{t+2}, q\theta_{k-t}\}}<\frac{1}{6}.$
  \item If $k\geq t+3$, then
$\frac{(\theta_{t+1})^{2} \theta_{k-t+1}} {\max\{\theta_{t+2}, q\theta_{k-t}\}^2}
\left(\frac{v(0,0,t,k-1)} {q^{\ell(k-t-1)}}
+\sum_{j=2}^{k-t-1}\frac{(\theta_{j+1})^{j}} {q^{\ell(j-1)}}
\right)
<\frac{819}{1024}.$
  \item If $j$ is an integer $2\leq j\leq k-t-1$, then
\begin{align*}
	\frac{\theta_{t+1} {t+j\brack t} q\theta_{k-t}}{\max\{\theta_{t+2},q\theta_{k-t}\}^2}
\left(
q^{-\ell(k-t-1)}v(0,0,t,k-1)
+\sum_{a=j+1}^{k-t-1}\theta_{a+1}^{a}q^{-\ell(a-1)}
\right)
<\left\{
	\begin{array}{ll}
	\frac{1}{3},&\text{if}~j=2,\vspace{0.1cm}\\
    \frac{3}{7},&\text{if}~j\geq 3.
	\end{array}
	\right.
\end{align*}
  \item Let $k\geq t+4$, and let $x$ be an integer with $t+3\leq x\leq k-1$. Then
$$\frac{v(t+2,t,t,t+1)}{\max\{\theta_{t+2}, q\theta_{k-t}\}^2}\left(\frac{v(k-1,t,t,k-1)}{q^{\ell(k-t)}} +\sum_{j=3}^{k-t-1} {t+j\brack t} \frac{(\theta_{j+1})^{j}}{q^{\ell j+|j-x+t|} }\right)<\dfrac{529}{576}.$$
\end{enumerate}
\end{lem}
\proof (i) If $q=2$, then $\prod_{r=1}^{k-t}(1-2^{-r})\leq \left(1-\frac12\right)\left(1-\frac14\right) \left(1-\frac18\right)=\frac{21}{64}$.
It follows from $\theta_{r}<q^r(q-1)^{-1}$ that
{\small{\begin{align}\label{X_0<prod-2-3}
\prod_{r=1}^{k-t} q^r\theta_{k-t+1-r} =\frac{q^{(k-t)(k-t+1)}}{(q-1)^{k-t}} \prod_{r=1}^{k-t}(1-q^{-r}) \leq
\left\{
	\begin{array}{ll}
	\dfrac{q^{(k-t)(k-t+1)}}{(q-1)^{k-t}}, &\text{if}~q\geq 3,\vspace{0.1cm}\\
    \dfrac{21}{64}\cdot2^{(k-t)(k-t+1)},&\text{if}~q=2.
	\end{array}
	\right.
\end{align}}}

\textbf{Case~1.} $q\geq 3$. Then $\ell\geq k+2$. It follows from Lemma~\ref{q<q}~(ii) that
\begin{align}\label{T_t+2-qT_k-t}
\max\{\theta_{t+2}, q\theta_{k-t}\}\geq q\theta_{k-t}\geq q^{k-t}.
\end{align}
Lemma~\ref{q<q}~(iii) gives ${k-1\brack t}<2q^{t(k-t-1)}$. Combining this with \eqref{X_0<prod-2-3}, \eqref{T_t+2-qT_k-t} and $\ell\geq k+2$, we obtain
\begin{align}\label{first-X_0<112}
\frac{{k-1\brack t}\prod_{r=1}^{k-t} q^r\theta_{k-t+1-r}} {q^{\ell(k-t-1)}\max\{\theta_{t+2}, q\theta_{k-t}\}} <\frac{2q^{2-(k-t)}}{(q-1)^{k-t}} \leq \frac{2}{q(q-1)^3}\leq \frac{1}{12}.
\end{align}
For $j=2$, since $\ell\geq k+2\geq 6$, we have
\begin{align}\label{second-j=2}
\frac{{t+j-1\brack t}(\theta_{j+1})^{j}q^{-\ell(j-1)}}{\max\{\theta_{t+2}, q\theta_{k-t}\}} \leq \frac{\theta_{t+1}(\theta_{3})^{2} q^{-\ell}}{\theta_{t+2}}<(\theta_{3})^{2}q^{-\ell-1}\leq \frac{169}{2187}.
\end{align}
Suppose $3\leq j\leq k-t-1$. It follows from Lemma~\ref{q<q}~(iii) that ${t+j-1\brack t}<2q^{t(j-1)}$, and so
\begin{align*}
\frac{{t+j-1\brack t}(\theta_{j+1})^{j}q^{-\ell(j-1)}}{\max\{\theta_{t+2}, q\theta_{k-t}\}}
<\frac{2q^{t(j-1)}(\theta_{j+1})^{j}q^{-\ell(j-1)}} {\max\{\theta_{t+2}, q\theta_{k-t}\}}<\frac{2}{(q-1)^j}q^{j^2-(k-t)j-j+2}\leq \frac{2q^{2-2j}}{(q-1)^j}.
\end{align*}
Hence,
\begin{align}\label{third-3<j<k-t-1}
\sum_{j=3}^{k-t-1}\frac{{t+j-1\brack t}(\theta_{j+1})^{j}q^{-\ell(j-1)}}{\max\{\theta_{t+2}, q\theta_{k-t}\}}
<\sum_{j=3}^{\infty} \frac{2q^{2-2j}}{(q-1)^j} =\frac{2}{q^4(q-1)^3}\cdot \frac{1}{1-q^{-2}(q-1)^{-1}}\leq \frac{1}{306}.
\end{align}
Therefore, together with \eqref{first-X_0<112}, \eqref{second-j=2} and \eqref{third-3<j<k-t-1}, we obtain the conclusion for $q\geq 3$.

\textbf{Case~2.} $q=2$ and $k\geq t+4$. We have \begin{align}\label{T-t+2_qT-k-t_74}
\max\{\theta_{t+2}, q\theta_{k-t}\}\geq q\theta_{k-t} = 2^{k-t+1}\left(1-2^{-(k-t)}\right)\geq \frac{7}{4}\cdot2^{k-t}.
\end{align}
It follows from Lemma~\ref{q<q}~(iii) that ${k-1\brack t}\leq 4\cdot 2^{t(k-t-1)}$. Together with
\eqref{X_0<prod-2-3}, \eqref{T-t+2_qT-k-t_74} and $\ell\geq k+3$, we have
\begin{align}\label{X_0-2<62}
\frac{{k-1\brack t}\prod_{r=1}^{k-t} q^r\theta_{k-t+1-r}} {q^{\ell(k-t-1)}\max\{\theta_{t+2}, q\theta_{k-t}\}}\leq 6\cdot 2^{-2(k-t)}\leq \frac{3}{128}.
\end{align}
For $j=2$, by \eqref{T-t+2_qT-k-t_74}, we have
\begin{align}\label{7cdot-2x-2k+2t}
\frac{\theta_{t+1}(\theta_{3})^22^{-\ell}}{\max\{\theta_{t+2}, q\theta_{k-t}\}}<\frac47\cdot \frac{2^{t+1}\cdot 49\cdot 2^{-k-3}}{2^{k-t}}=7\cdot 2^{-2(k-t)}\leq \frac{7}{256}.
\end{align}
For $3\leq j\leq k-t-1$, it follows from Lemma~\ref{q<q}~(iii) that ${t+j-1\brack t}\leq 4\cdot 2^{t(j-1)}$. Together with \eqref{T-t+2_qT-k-t_74}, Lemma~\ref{q<q}~(ii) and $\ell\geq k+3$ yield
\begin{align*}
\frac{{t+j-1\brack t}(\theta_{j+1})^{j}q^{-\ell(j-1)}}{\max\{\theta_{t+2}, q\theta_{k-t}\}}
<\frac{16}{7}\cdot 2^{j^2-(k-t)j-2j+3}\leq \frac{16}{7}\cdot 2^{3-3j},
\end{align*}
and so
\begin{align}\label{third-q=2-k>t+4-3<j<k-t-1}
\sum_{j=3}^{k-t-1}\frac{{t+j-1\brack t}(\theta_{j+1})^{j}q^{-\ell(j-1)}}{\max\{\theta_{t+2}, q\theta_{k-t}\}}
<\frac{16}{7}\sum_{j=3}^{\infty}  2^{3-3j}=\frac{2}{49}.
\end{align}
Therefore, it follows from \eqref{X_0-2<62}, \eqref{7cdot-2x-2k+2t} and \eqref{third-q=2-k>t+4-3<j<k-t-1} that the conclusion holds for $q=2$ and $k\geq t+4$.

\textbf{Case~3.} $(q,k)=(2,t+3)$. 
We have $\ell\geq k+3$. Then \eqref{X_0<prod-2-3} gives $\prod_{r=1}^{k-t} q^r\theta_{k-t+1-r}\leq 1344$, and so
\begin{align}\label{q=2-k=t+3-zong}
\frac{{k-1\brack t}\prod_{r=1}^{k-t} q^r\theta_{k-t+1-r}} {q^{\ell(k-t-1)}\max\{\theta_{t+2}, q\theta_{k-t}\}}+\sum_{j=2}^{k-t-1} \frac{{t+j-1\brack t}(\theta_{j+1})^{j}q^{-\ell(j-1)}}{\max\{\theta_{t+2}, q\theta_{k-t}\}}\leq \frac{1344\cdot{t+2\brack t} 2^{-2\ell} +\theta_{t+1}(\theta_{3})^22^{-\ell}} {\max\{\theta_{t+2},q\theta_{k-t}\}}.
\end{align}
If $t=1$, then $\ell\geq 7$ and so
\begin{align*}
\frac{1344\cdot{t+2\brack t} 2^{-2\ell} +\theta_{t+1}(\theta_{3})^22^{-\ell}} {\max\{\theta_{t+2},q\theta_{k-t}\}}\leq \frac{1344\cdot7\cdot 2^{-14} +3\cdot 49\cdot 2^{-7}} {14}<\frac{1}{6}.
\end{align*}
If $t\geq 2$, then $\ell\geq t+6$, $\max\{\theta_{t+2},q\theta_{k-t}\}\geq \theta_{4}=15$, ${t+2\brack t}<\frac{2^{2t+3}}{3}$ and $\theta_{t+1}(\theta_{3})^22^{-\ell}<\frac{49}{32}$, and so
\begin{align*}
\frac{1344\cdot{t+2\brack t} 2^{-2\ell} +\theta_{t+1}(\theta_{3})^22^{-\ell}} {\max\{\theta_{t+2},q\theta_{k-t}\}}\leq \frac{448\cdot 2^{2t+3}\cdot 2^{-2t-12} +\frac{49}{32}} {15}<\frac{1}{6}.
\end{align*}
Together with \eqref{q=2-k=t+3-zong}, this proves the conclusion for $q=2$ and $k=t+3$.

This completes the proof of (i).

(ii)
Since $\theta_{k-t+1}=q\theta_{k-t}+1$, we have
$$\frac{\theta_{t+1}^2\theta_{k-t+1}}{\max\{\theta_{t+2},q\theta_{k-t}\}^2}
<\frac{\theta_{t+1}}q\left(1+\frac1{q\theta_{k-t}}\right)
<\frac{q^t}{q-1}\left(1+\frac1{q\theta_{k-t}}\right).$$
By \eqref{X_0<prod-2-3} and $\ell\geq k+2+\delta_{2,q}$,
\begin{align*}
q^t v(0,0,t,k-1)q^{-\ell(k-t-1)}&\leq\frac{q^{t+(k-t)(k-t+1)-(k+2+\delta_{2,q})(k-t-1)}}{(q-1)^{k-t}}\prod_{r=1}^{k-t}(1-q^{-r})
\\&=\frac{q^{2-t(k-t-2)-\delta_{2,q}(k-t-1)}}{(q-1)^{k-t}}\prod_{r=1}^{k-t}(1-q^{-r}),\\
q^t\theta_{j+1}^jq^{-\ell(j-1)}&<\frac{q^{t(2-j)+j(j+1)-(k-t+2+\delta_{2,q})(j-1)}}{(q-1)^j}
\leq\frac{q^{5-2j-\delta_{2,q}(j-1)}}{(q-1)^j},
\end{align*}
where $k-t\geq j+1$ and $j\geq2$. If $q\geq3$, then $q\theta_{k-t}\geq39$. Hence
\begin{align*}
&\frac{\theta_{t+1}^2\theta_{k-t+1}}{\max\{\theta_{t+2},q\theta_{k-t}\}^2}\left(v(0,0,t,k-1)q^{-\ell(k-t-1)}+\sum_{j=2}^{k-t-1}\theta_{j+1}^jq^{-\ell(j-1)}\right)\\
&<\frac{40}{39}\left(\frac{q}{(q-1)^4}+\frac q{(q-1)^3}+\sum_{j=3}^\infty\frac{q^{5-2j}}{(q-1)^{j+1}}\right)\\
&\leq\frac{40}{39}\left(\frac3{16}+\frac38+\frac{1/48}{1-1/18}\right)<\frac{819}{1024}.
\end{align*}
If $q=2$ and $k-t\geq4$, then $2^t\theta_{3}^2q^{-\ell}=49\cdot2^{t-\ell}\leq49/128$. Thus
\begin{align*}
&\frac{\theta_{t+1}^2\theta_{k-t+1}}{\max\{\theta_{t+2},q\theta_{k-t}\}^2}\left(v(0,0,t,k-1)q^{-\ell(k-t-1)}+\sum_{j=2}^{k-t-1}\theta_{j+1}^jq^{-\ell(j-1)}\right)
\\&<\frac{15}{14}\left(\frac{21}{64}\cdot2^{5-2(k-t)}+\frac{49}{128}+\sum_{j=3}^\infty2^{6-3j}\right)
\\&\leq\frac{45}{1024}+\frac{105}{256}+\frac{15}{98}<\frac{819}{1024}.
\end{align*}
For $q=2$ and $k-t=3$, we have
\begin{align*}
&\frac{15\theta_{t+1}^2}{\max\{\theta_{t+2},q\theta_{k-t}\}^2}(v(0,0,t,k-1)q^{-\ell(k-t-1)}+\theta_{3}^2q^{-\ell})
\\&\leq\frac{15(2^{t+1}-1)^2}{\max\{\theta_{t+2},q\theta_{k-t}\}^2}\left(\frac{1344}{2^{2t+12}}+\frac{49}{2^{t+6}}\right)
\leq\begin{cases}
\frac{135}{196}\cdot\frac{119}{256},&t=1,\\
\frac{49}{15}\cdot\frac{217}{1024},&t=2,\\
\frac{15}4(\frac{1344}{2^{18}}+\frac{49}{2^9}),&t\geq3,
\end{cases}
\end{align*}
each of which is less than $819/1024$.

(iii) Since $\theta_{t+1}/{\max\{\theta_{t+2},q\theta_{k-t}\}}<1/q$ and $q\theta_{k-t}/{\max\{\theta_{t+2},q\theta_{k-t}\}}\leq1$, by \eqref{v-x-y-z-w-yinyong},
\begin{align*}
&\frac{\theta_{t+1}{t+j\brack t}q\theta_{k-t}}{\max\{\theta_{t+2},q\theta_{k-t}\}^2}v(0,0,t,k-1)q^{-\ell(k-t-1)}\\
&<\frac{q\theta_{k-t}}{{\max\{\theta_{t+2},q\theta_{k-t}\}}}\frac{v(t+j,t,t,k-1)}{q^{1+\ell(k-t-1)}}\\
&\leq\frac{q\theta_{k-t}}{{\max\{\theta_{t+2},q\theta_{k-t}\}}}\frac{q^{1-\delta_{2,q}(k-t-1)-t(k-t-j-1)}}{(q-1)^{k-t}}
\prod_{b=1}^j(1-q^{-t-b})\prod_{b=j+1}^{k-t}(1-q^{-b}).
\end{align*}
For $j+1\leq a\leq k-t-1$, Lemma~\ref{q<q}~(iii) gives
\begin{align*}
&\frac{\theta_{t+1}{t+j\brack t}q\theta_{k-t}}{\max\{\theta_{t+2},q\theta_{k-t}\}^2}\theta_{a+1}^aq^{-\ell(a-1)}\\
&<\frac{{t+j\brack t}}{q}\frac{q^{a(a+1)-\ell(a-1)}}{(q-1)^a}
\leq\frac{{t+j\brack t}q^{-tj}}{(q-1)^a}q^{t(j-a+1)+k-t+1-a(k-t+1-a)-\delta_{2,q}(a-1)}\\
&\leq\frac{{t+j\brack t}q^{-tj}}{(q-1)^a}q^{2-a-\delta_{2,q}(a-1)}.
\end{align*}
Here $t(j-a+1)\leq0$ and $k-t\geq a+1$.

Suppose $k-t\geq j+2$. If $q\geq3$, then
\begin{align*}
&\frac{\theta_{t+1}{t+j\brack t}q\theta_{k-t}}{\max\{\theta_{t+2},q\theta_{k-t}\}^2}\left(v(0,0,t,k-1)q^{-\ell(k-t-1)}+\sum_{a=j+1}^{k-t-1}\theta_{a+1}^aq^{-\ell(a-1)}\right)
\\&<\frac1{16}+\sum_{a=3}^\infty\frac{2\cdot3^{2-a}}{2^a}
=\frac1{16}+\frac1{10}<\frac13.
\end{align*}
If $q=2$ and $k-t\geq5$, the bound for the product is at most $2^{2-(k-t)-t}\leq1/16$. For $a=3$, using $k-t\geq5$ in the first estimate gives $k-t+1-3(k-t-2)-2\leq-5$. Hence the whole expression is less than
$$\frac1{16}+4\cdot2^{-5}+4\sum_{a=4}^\infty2^{3-2a}=\frac1{16}+\frac18+\frac16.$$
For $j\geq3$ the term $1/8$ is absent. For $j=2$ we may replace $4$ in both estimates by $8/3$, since
${t+2\brack t}=(2^{t+2}-1)(2^{t+1}-1)/3$. Thus for $j=2$ we have $1/16+(2/3)(1/8+1/6)=37/144<1/3$, and for $j\geq3$ we have $1/16+1/6<1/3$.
If $q=2$ and $k-t=4$, then $j=2$ and $v(0,0,t,k-1)=30\cdot28\cdot24\cdot16=322560$. Hence
\begin{align*}
\frac{\theta_{t+1}{t+2\brack t}\cdot30}{\max\{\theta_{t+2},q\theta_{k-t}\}^2}(v(0,0,t,k-1)q^{-\ell(k-t-1)}+\theta_{4}^3q^{-2\ell})
&\leq\frac{\theta_{t+1}{t+2\brack t}\cdot30}{\max\{\theta_{t+2},q\theta_{k-t}\}^2}
\left(\frac{322560}{2^{3t+21}}+\frac{3375}{2^{2t+14}}\right)\\
&\leq\begin{cases}
\frac7{10}(\frac{322560}{2^{24}}+\frac{3375}{2^{16}}),&t=1,\\
\frac{49}6(\frac{322560}{2^{27}}+\frac{3375}{2^{18}}),&t=2,\\
2^{-2-t}+\frac43\cdot\frac{3375}{2^{14}},&t\geq3
\end{cases}
<\frac13.
\end{align*}

Suppose $k-t=j+1$. The sum is empty. For $q\geq4$, we have $q/(q-1)^{k-t}\leq4/27$. For $j\geq3$, the bound for the product is at most $3/16$ if $q=3$, and at most $2^{2-(k-t)}\leq1/4$ if $q=2$. It remains to consider $k-t=3$ and $q\in\{2,3\}$. If $t\geq3$, then $q\theta_{k-t}/{\max\{\theta_{t+2},q\theta_{k-t}\}}\leq q\theta_3/\theta_5$. Hence the product is less than
$\max\{(3/8)(39/121),(1/2)(14/31)\}<1/3$.
For $t=1,2$, we have
$$\frac{\theta_{t+1}{t+2\brack t}q\theta_3}{\max\{\theta_{t+2},q\theta_{k-t}\}^2}v(0,0,t,k-1)q^{-\ell(k-t-1)}
\leq\begin{cases}
\frac{3\cdot7}{14}\cdot\frac{1344}{2^{14}},&(q,t)=(2,1),\\
\frac{7\cdot35\cdot14}{15^2}\cdot\frac{1344}{2^{16}},&(q,t)=(2,2),\\
\frac{4\cdot13}{39}\cdot\frac{39\cdot36\cdot27}{3^{12}},&(q,t)=(3,1),\\
\frac{13\cdot130\cdot39}{40^2}\cdot\frac{39\cdot36\cdot27}{3^{14}},&(q,t)=(3,2)
\end{cases}
<\frac13.$$

(iv) Since ${t+2\brack t}=\theta_{t+2}\theta_{t+1}/\theta_2$ and $\max\{\theta_{t+2},q\theta_{k-t}\}^2\geq\max\{\theta_{t+2}^2,\theta_{t+2}q\theta_{k-t}\}$, we have
\begin{align*}
\frac{v(t+2,t,t,t+1)}{\max\{\theta_{t+2},q\theta_{k-t}\}^2}
&=\frac{\theta_{t+2}\theta_{t+1}q^3\theta_{k-t}\theta_{k-t-1}}{(q+1)\max\{\theta_{t+2},q\theta_{k-t}\}^2}
<\frac{q^2\theta_{k-t}\theta_{k-t-1}}{q+1}<\frac{q^{2(k-t)+1}}{(q+1)(q-1)^2},\\
\frac{v(t+2,t,t,t+1)}{\max\{\theta_{t+2},q\theta_{k-t}\}^2}
&\leq\frac{\theta_{t+1}q^2\theta_{k-t-1}}{q+1}<\frac{q^{k+2}}{(q+1)(q-1)^2}.
\end{align*}
By \eqref{v-x-y-z-w-yinyong}, we obtain
\begin{align*}
&\frac{v(t+2,t,t,t+1)v(k-1,t,t,k-1)}{\max\{\theta_{t+2},q\theta_{k-t}\}^2q^{\ell(k-t)}}
\\&<\frac{q^{k+2+t(k-t-1)+(k-t)(k-t+1)-(k+2+\delta_{2,q})(k-t)}}{(q+1)(q-1)^{k-t+2}}
=\frac{q^{2-\delta_{2,q}(k-t)}}{(q+1)(q-1)^{k-t+2}}.
\end{align*}
For $q\geq3$, since $2(k-t)+1-j(k-t+1-j)=3-(j-2)(k-t-j-1)\leq3$, by Lemma~\ref{q<q}~(iii),
\begin{align*}
&\frac{v(t+2,t,t,t+1)}{\max\{\theta_{t+2},q\theta_{k-t}\}^2}\sum_{j=3}^{k-t-1}\frac{{t+j\brack t}\theta_{j+1}^j}{q^{\ell j+|j-x+t|}}
<\sum_{j=3}^{k-t-1}\frac{2q^{2(k-t)+1-j(k-t+1-j)}}{(q+1)(q-1)^{j+2}}\\
&\leq\frac{2q^3}{(q+1)(q-1)^5}\sum_{a=0}^\infty(q-1)^{-a}\leq\frac{27}{32}.
\end{align*}
Together with $9/256+27/32<529/576$, this proves (iv) for $q\geq3$.

Let $q=2$. By the product formula for ${t+j\brack t}$, the same sum including the factor $v(t+2,t,t,t+1)/\max\{\theta_{t+2},q\theta_{k-t}\}^2$ is less than
$$\frac43\theta_{k-t}\theta_{k-t-1}\sum_{j=3}^{k-t-1}
\frac{\theta_{j+1}^j}{2^{(k-t+3)j}\prod_{a=1}^j(1-2^{-a})}.$$
For $k-t=4,5,6$, substituting $\theta_4=15$, $\theta_5=31$ and $\theta_6=63$ gives, respectively,
\begin{align*}
&\frac43\cdot15\cdot7\cdot\frac{15^3\cdot64}{2^{21}\cdot21}=\frac{5625}{8192},\\
&\frac43\cdot31\cdot15\left(\frac{15^3\cdot64}{2^{24}\cdot21}+\frac{31^4\cdot1024}{2^{32}\cdot315}\right)=\frac{53739151}{66060288},\\
&\frac43\cdot63\cdot31\left(\frac{15^3\cdot64}{2^{27}\cdot21}+\frac{31^4\cdot1024}{2^{36}\cdot315}
+\frac{63^5\cdot32768}{2^{45}\cdot9765}\right)=\frac{2254022959}{4026531840}.
\end{align*}
Each is less than $5/6$. If $k-t\geq7$, then
$2(k-t)+1-j(k-t+2-j)=4-(k-t)-(j-3)(k-t-j-1)\leq4-(k-t)$.
By ${t+j\brack t}\leq4\cdot2^{tj}$, the sum including the same factor is less than
$$\frac43\sum_{j=3}^{k-t-1}2^{2(k-t)+1-j(k-t+2-j)}
\leq\frac43(k-t-3)2^{4-(k-t)}\leq\frac23.$$
Since $2^{2-(k-t)}/3+5/6\leq1/12+5/6=11/12<529/576$, (iv) holds.
$\qed$

\begin{lem}\label{v-x-y-z-w-chongfu}
Let $k\geq t+2$. Then the following hold.
\begin{enumerate}[\rm(i)]
  \item If $\ell\geq k+2+\delta_{2,q}$ and $t+1\leq x\leq k-1$, then $$v(x,t,t,k-1) \left(q^{\ell(k-x) }+v(k,t,t,x) q^{\ell(k-x-1)}\right) <\max\left\{ (h_1(\ell,k;t+2,0))^2, (h_2(\ell,k,t))^2 \right\}.$$
  \item If $\ell\geq k+2+\delta_{2,q}$ and $t+1\leq x\leq k$, then
      \begin{align*}
      &~~~\left(v(x-1,t,t,k-1) + q^{x-t}\theta_{x-t+1} v(x-1,t-1,t+1,k-1)\right) v(k,t,t,x-1) q^{\ell(k-x)}\\ &<\max\left\{ (h_1(\ell,k;t+2,0))^2, (h_2(\ell,k,t))^2 \right\}.
      \end{align*}
\end{enumerate}
\end{lem}
\proof (i) For $t+1\leq x\leq k-2$, replacing $x$ by $x+1$ in
$$v(x,t,t,k-1)q^{\ell(k-x)}+v(x,t,t,k-1)v(k,t,t,x)q^{\ell(k-x-1)}$$
multiplies the two summands by
$$\frac{q^{x+1}-1}{q^{x-t+1}-1}q^{-\ell},\qquad
\frac{q^{x+1}-1}{q^{x-t+1}-1}q^{x-t+2-\ell}\theta_{k-x-1},$$
respectively. The former is smaller than the latter, which is less than
$$\frac{q^t}{1-q^{-2}}\frac{q^{k-t+1-\ell}}{q-1}\leq\frac1{q^{1+\delta_{2,q}}(q-1)(1-q^{-2})}\leq\frac13.$$
Hence it suffices to consider $x=t+1$. By \eqref{v-x-y-z-w} and \eqref{v-x-y-z-w-yinyong},
\begin{align*}
&\frac{v(t+1,t,t,k-1)(q^{\ell(k-t-1)}+v(k,t,t,t+1)q^{\ell(k-t-2)})}{\max\{\theta_{t+2},q\theta_{k-t}\}^2q^{2\ell(k-t-1)}}\\
&=\frac{\theta_{t+1}v(0,0,t,k-1)q^{-\ell(k-t-1)}}{\max\{\theta_{t+2},q\theta_{k-t}\}^2}
+\frac{\theta_{t+1}q\theta_{k-t} q^2\theta_{k-t-1}}{\max\{\theta_{t+2},q\theta_{k-t}\}^2}
\frac{v(k,t,t,k-1)}{q^{\ell(k-t)}}.
\end{align*}
Since $\theta_{t+1}/{\max\{\theta_{t+2},q\theta_{k-t}\}}<1/q$ and ${\max\{\theta_{t+2},q\theta_{k-t}\}}\geq q^{k-t}$, we have
\begin{align*}
\frac{\theta_{t+1}v(0,0,t,k-1)q^{-\ell(k-t-1)}}{\max\{\theta_{t+2},q\theta_{k-t}\}^2}
&<\frac{q^{(k-t)(k-t+1)-\ell(k-t-1)-1-(k-t)}}{(q-1)^{k-t}}\prod_{j=1}^{k-t}(1-q^{-j})
\\&\leq\frac{q^{-(1+t+\delta_{2,q})(k-t-1)}}{(q-1)^{k-t}}\prod_{j=1}^{k-t}(1-q^{-j})
\leq\frac3{64},\\
\frac{\theta_{t+1}q\theta_{k-t} q^2\theta_{k-t-1}}{\max\{\theta_{t+2},q\theta_{k-t}\}^2}
\frac{v(k,t,t,k-1)}{q^{\ell(k-t)}}
&<q\theta_{k-t-1}\frac{q^{(k-t)(k+1-\ell)}}{(q-1)^{k-t}}
<\frac{q^{-\delta_{2,q}(k-t)}}{(q-1)^{k-t+1}}\leq\frac14.
\end{align*}
In the first inequality chain we use $2^{-3}(1-1/2)(1-1/4)=3/64$ for $q=2$ and $3^{-2}/4=1/36$ for $q\geq3$. By \eqref{square-lower}, (i) holds.

(ii) For $t+1\leq x\leq k-1$, the ratios of consecutive values of the two summands on the left-hand side of (ii) are
\begin{align*}
&\frac{q^x-1}{q^{x-t}-1}q^{x-t+1-\ell}\theta_{k-x}
<\frac{q^{k+1-\ell}}{(q-1)(1-q^{-1})}\leq\frac12,\\
&q\frac{\theta_{x-t+2}}{\theta_{x-t+1}}\frac{q^x-1}{q^{x-t+1}-1}q^{x-t+1-\ell}\theta_{k-x}
<\frac{q^{k+2-\ell}}{(q-1)(1-q^{-2})^2}\leq\frac89.
\end{align*}
Here we use $\theta_{x-t+2}/\theta_{x-t+1}<q/(1-q^{-2})$. Taking $x=t+1$, we obtain
\begin{align*}
&\frac{(v(t,t,t,k-1)+q\theta_2v(t,t-1,t+1,k-1))v(k,t,t,t)}{\max\{\theta_{t+2},q\theta_{k-t}\}^2q^{\ell(k-t-1)}}\\
&=\left(1+\frac{\theta_2\theta_t}{\theta_{k-t}}\right)\frac{q\theta_{k-t} v(k,t,t,k-1)}{\max\{\theta_{t+2},q\theta_{k-t}\}^2q^{\ell(k-t-1)}}\\
&\leq\frac{q^{t+3-\delta_{2,q}(k-t-1)}(\theta_{k-t}+\theta_2\theta_t)}{\max\{\theta_{t+2},q\theta_{k-t}\}^2(q-1)^{k-t}}\prod_{j=t+1}^k(1-q^{-j}),
\end{align*}
since $1+(k-t)(k+1)-(k+2+\delta_{2,q})(k-t-1)=t+3-\delta_{2,q}(k-t-1)$.

If $k-t\geq3$, then $\max\{\theta_{t+2},q\theta_{k-t}\}^2\geq q\theta_{k-t}\theta_{t+2}$ and $\max\{\theta_{t+2},q\theta_{k-t}\}^2\geq\theta_{t+2}^2$. For $q\geq3$, using $\theta_{t+2}\geq q^{t+1}$ and $\theta_t/\theta_{t+2}<q^{-2}$, we have
$$\frac{q^{t+3}(\theta_{k-t}+\theta_2\theta_t)}{\max\{\theta_{t+2},q\theta_{k-t}\}^2(q-1)^{k-t}}
<\frac{q+q+1}{(q-1)^{k-t}}\leq\frac78.$$
For $q=2$, using $\theta_{t+2}\geq(7/2)2^t$ and $\theta_t<2^t$, we have
$$\frac{2^{t+4-(k-t)}(\theta_{k-t}+3\theta_t)}{\max\{\theta_{t+2},q\theta_{k-t}\}^2}
<2^{-(k-t)}\left(\frac{16}7+\frac{192}{49}\right)\leq\frac{38}{49}.$$

If $k-t=2$, then $\theta_{k-t}+\theta_2\theta_t=(q+1)(q^t+q-2)/(q-1)$. Hence
\begin{align*}
&\frac{q^{t+3-\delta_{2,q}}(\theta_2+\theta_2\theta_t)}{\max\{\theta_{t+2},q\theta_{k-t}\}^2(q-1)^2}(1-q^{-t-1})(1-q^{-t-2})\\
&\leq\frac{(q+1)(1+(q-2)q^{-t})}{q^{1+\delta_{2,q}}(q-1)}
\frac{1-q^{-t-1}}{1-q^{-t-2}}
<\frac{2(q+1)}{q^{2+\delta_{2,q}}}\leq\frac89.
\end{align*}
Since $8/9<529/576$, (ii) follows from \eqref{square-lower}.
$\qed$

\begin{lem}\label{3.4-i-case-1}
Let $k\geq t+3$, $\ell\geq k+2+\delta_{2,q}$, $1\leq \alpha\leq k-t-2$ and $t+1\leq x\leq k-1$. Suppose that $\alpha=k-t-2$ or $x=t+1$. Then the following hold.
\begin{enumerate}[\rm(i)]
  \item $ \dfrac{v(x,t,t,k-1)+\sum_{i=1}^{\alpha-1}{\min\{x,k-i-1\} \brack t} (\theta_{k-t-i+1})^{k-t-i}q^{\ell i}}{(v(k-\alpha,t,t,x-1)q^{\ell(k-x)})^{-1} \max\{\theta_{t+2}, q\theta_{k-t}\}^2q^{2\ell(k-t-1)}}
<\left\{
	\begin{array}{ll}
        \frac{3}{7},&\text{if}~\alpha\leq k-t-3, \vspace{0.1cm}\\
        \frac{1}{3},&\text{if}~\alpha=k-t-2.
	\end{array}
	\right.$
  \item $\dfrac{(\theta_{k-t-\alpha+1})^{k-t-\alpha} q^{\ell \alpha}} {6\max\{\theta_{t+2}, q\theta_{k-t}\}q^{\ell(k-t-1)}}\leq \dfrac{7}{1536}$.
  \item $ \dfrac{(\theta_{k-t-\alpha+1})^{k-t-\alpha} v(k-\alpha,t,t,x-1)q^{\ell(k+\alpha-x)}} {\max\{\theta_{t+2}, q\theta_{k-t}\}^2q^{2\ell(k-t-1)}}
<\left\{
	\begin{array}{ll}
        \frac{16}{49},&\text{if}~\alpha\leq k-t-3, \vspace{0.1cm}\\
        \frac{49}{96},&\text{if}~\alpha=k-t-2.
	\end{array}
	\right.
$
\end{enumerate}
\end{lem}
\proof
Since $1\leq\alpha\leq k-t-2$, we have $2\leq k-t-\alpha\leq k-t-1$.

(i) For $t+1\leq x\leq k-2$, replacing $x$ by $x+1$ multiplies $v(k-\alpha,t,t,x-1)q^{\ell(k-x)}$ by $q^{x-t+1-\ell}\theta_{k-x}$. Each Gaussian coefficient in the numerator increases by a factor at most $(q^{x+1}-1)/(q^{x-t+1}-1)$. Since
$$\frac{q^{x+1}-1}{q^{x-t+1}-1}q^{x-t+1-\ell}\theta_{k-x}
<\frac{q^{k+1-\ell}}{(1-q^{-2})(q-1)}\leq\frac13,$$
it suffices to put $x=t+1$. By $k-i-1\geq k-\alpha$ for $1\leq i\leq\alpha-1$ and \eqref{v-x-y-z-w}, we have
\begin{align*}
&\frac{v(t+1,t,t,k-1)+\theta_{t+1}\sum_{i=1}^{\alpha-1}\theta_{k-t-i+1}^{k-t-i}q^{\ell i}}{q^{\ell(k-t-1)}}\frac{v(k-\alpha,t,t,t)}{\max\{\theta_{t+2},q\theta_{k-t}\}^2}\\
&=\frac{\theta_{t+1}{k-\alpha\brack t}q\theta_{k-t}}{\max\{\theta_{t+2},q\theta_{k-t}\}^2}
\left(v(0,0,t,k-1)q^{-\ell(k-t-1)}+\sum_{a=k-t-\alpha+1}^{k-t-1}\theta_{a+1}^a q^{-\ell(a-1)}\right),
\end{align*}
where $a=k-t-i$. Hence (i) follows from Lemma~\ref{long-ineq}~(iii) with $j=k-t-\alpha$.

(ii) For $q=2$ and $k-t-\alpha=2$, the left-hand side of (ii) is at most $49/(6\cdot128\cdot14)=7/1536$. In the other cases, since $\ell\geq k-t-\alpha+4+\delta_{2,q}$ and ${\max\{\theta_{t+2},q\theta_{k-t}\}}\geq q^{k-t-\alpha+1}$, we have
\begin{align*}
&\frac{\theta_{k-t-\alpha+1}^{k-t-\alpha}}{6{\max\{\theta_{t+2},q\theta_{k-t}\}}q^{\ell(k-t-\alpha-1)}}
\\&<\frac{q^{(k-t-\alpha)(k-t-\alpha+1)-(k-t-\alpha+4+\delta_{2,q})(k-t-\alpha-1)-(k-t-\alpha+1)}}{6(q-1)^{k-t-\alpha}}
\\&=\frac{q^{-(3+\delta_{2,q})(k-t-\alpha-1)}}{6(q-1)^{k-t-\alpha}}
\leq\begin{cases}1/1536,&q=2,\ k-t-\alpha\geq3,\\1/648,&q\geq3.\end{cases}
\end{align*}

(iii) Since $v(k-\alpha,t,t,x-1)q^{\ell(k-x)}$ decreases in $x$, we have
\begin{align*}
&\frac{\theta_{k-t-\alpha+1}^{k-t-\alpha}v(k-\alpha,t,t,x-1)q^{\ell(k+\alpha-x)}}{\max\{\theta_{t+2},q\theta_{k-t}\}^2q^{2\ell(k-t-1)}}
\\&\leq\frac{{k-\alpha\brack t}q\theta_{k-t} \theta_{k-t-\alpha+1}^{k-t-\alpha}q^{-\ell(k-t-\alpha-1)}}{\max\{\theta_{t+2},q\theta_{k-t}\}^2}\leq\frac{{k-\alpha\brack t}\theta_{k-t-\alpha+1}^{k-t-\alpha}q^{-\ell(k-t-\alpha-1)}}{\theta_{t+2}}.
\end{align*}
If $k-t-\alpha=2$, then
$$\frac{{t+2\brack t}\theta_{3}^2q^{-\ell}}{\theta_{t+2}}=\frac{\theta_{t+1}\theta_3^2}{q^\ell(q+1)}
<\begin{cases}
\frac{2^{t+1}\cdot49}{3\cdot2^{t+6}}=\frac{49}{96},&q=2,\\
\frac{q^2}{(q+1)(q-1)^3}\leq\frac9{32},&q\geq3.
\end{cases}$$
If $k-t-\alpha\geq3$, then $\ell\geq k-\alpha+3+\delta_{2,q}$. By Lemma~\ref{q<q}~(iii),
\begin{align*}
&\frac{{k-\alpha\brack t}\theta_{k-t-\alpha+1}^{k-t-\alpha}q^{-\ell(k-t-\alpha-1)}}{\theta_{t+2}}
\\&<\frac{{k-\alpha\brack t}}{q^{t(k-t-\alpha)}}\frac{q^{t+1}}{\theta_{t+2}}
\frac{q^{2-(k-t-\alpha)-\delta_{2,q}(k-t-\alpha-1)}}{(q-1)^{k-t-\alpha}}
\\&\leq\begin{cases}
4\cdot\frac47\cdot2^{3-2(k-t-\alpha)}\leq\frac27,&q=2,\\
2\cdot3^{-1}/8=\frac1{12},&q\geq3.
\end{cases}
\end{align*}
Since $2/7<16/49$, (iii) holds.
$\qed$

\begin{lem}\label{yaosiAzenmezhemeduo}
Let $k\geq t+3$, $\ell\geq k+2+\delta_{2,q}$ and $1\leq \alpha\leq k-t-2$. Then the following hold.
\begin{enumerate}[\rm(i)]
  \item
$ \frac{\left(v(t+1,t,t,k-1) + \theta_{t+1} \sum_{i=1}^{\alpha-1} (\theta_{k-t-i+1})^{k-t-i} q^{\ell i}\right) \left(1+{k-\alpha\brack t}(\theta_{k-t+1-\alpha})^2 q^{-\ell} \right)}{q^{\ell(k-t-1)} \max\{\theta_{t+2}, q\theta_{k-t}\}^2}
<\left\{
  \begin{array}{ll}
    \frac{1}{7},&\text{if}~\alpha\leq k-t-3, \vspace{0.1cm}\\
    \frac{1}{9},&\text{if}~\alpha=k-t-2.
	\end{array}
	\right.
$
  \item $\theta_{t+1} (\theta_{k-t+1-\alpha})^{k-t-\alpha} <\frac{1}{4} q^{\ell(k-t-\alpha-1)} \max\{\theta_{t+2}, q\theta_{k-t}\}$
  \item
$
\dfrac{\theta_{t+1} (\theta_{k-t+1-\alpha})^{k-t-\alpha} \left(1+{k-\alpha\brack t}(\theta_{k-t+1-\alpha})^2 q^{-\ell} \right)}{q^{\ell(k-t-1-\alpha)} \max\{\theta_{t+2}, q\theta_{k-t}\}^2}
<\left\{
	\begin{array}{ll}
    \frac{16}{49},&\text{if}~\alpha\leq k-t-3, \vspace{0.1cm}\\
    \frac{49}{96},&\text{if}~\alpha=k-t-2.
	\end{array}
	\right.
$
  \item
\begin{align*}
&~~~\frac{\theta_{t+1}\theta_{k-t-\alpha+1}^{\,k-t-\alpha}}
         {6q^{\ell(k-t-\alpha-1)} \max\{\theta_{t+2},q\theta_{k-t}\}}\\
   &+\frac{v(t+1,t,t,k-1)+\theta_{t+1}\sum\limits_{i=1}^{\alpha}
          \theta_{k-t-i+1}^{\,k-t-i}q^{\ell i}}
         {q^{\ell(k-t-1)}\max\{\theta_{t+2},q\theta_{k-t}\}^{2}}
    \left(1+{k-\alpha\brack t}\theta_{k-t-\alpha+1}^{2}q^{-\ell}\right) <\frac{57}{64}.
\end{align*}
\end{enumerate}
\end{lem}
\proof
Since $2\leq k-t-\alpha\leq k-t-1$, we have
$$\frac{\theta_{k-t-\alpha+1}}{q\theta_{k-t}}\leq\frac1q,\qquad
\frac{\theta_{t+1}\theta_{k-t-\alpha+1}}{q^\ell}<\frac{q^{k-\alpha+2-\ell}}{(q-1)^2}\leq\frac1{q^{\alpha+\delta_{2,q}}(q-1)^2}\leq\frac14.$$

(i) Since ${k-\alpha\brack t}\geq\theta_{t+1}$ and $q\theta_{k-t}\geq14$, we have
$$\frac{\theta_{t+1}(1+{k-\alpha\brack t}\theta_{k-t-\alpha+1}^2q^{-\ell})}{{k-\alpha\brack t}q\theta_{k-t}}
=\frac{\theta_{t+1}}{{k-\alpha\brack t}q\theta_{k-t}}+\frac{\theta_{t+1}\theta_{k-t-\alpha+1}}{q^\ell}\frac{\theta_{k-t-\alpha+1}}{q\theta_{k-t}}
<\frac1{14}+\frac18=\frac{11}{56}.$$
Multiplying the left-hand side of Lemma~\ref{3.4-i-case-1}~(i) with $x=t+1$ by
$$(1+{k-\alpha\brack t}\theta_{k-t-\alpha+1}^2q^{-\ell})/({k-\alpha\brack t}q\theta_{k-t})<1/3,$$
 we obtain (i).

(ii) We have
\begin{align*}
&~~~~\frac{\theta_{t+1} \theta_{k-t-\alpha+1}^{k-t-\alpha}q^{-\ell(k-t-\alpha-1)}} {\max\{\theta_{t+2},q\theta_{k-t}\}} \\ &=\frac{\theta_{t+1}\theta_{k-t-\alpha+1}}{q^\ell}
\frac{\theta_{k-t-\alpha+1}} {\max\{\theta_{t+2},q\theta_{k-t}\}} \left(\frac{\theta_{k-t-\alpha+1}} {q^\ell}\right)^{k-t-\alpha-2} <\frac14\cdot\frac12<\frac14.
\end{align*}

(iii) By the estimate in (i),
\begin{align*}
&\frac{\theta_{t+1}\theta_{k-t-\alpha+1}^{k-t-\alpha}q^{-\ell(k-t-\alpha-1)}(1+{k-\alpha\brack t}\theta_{k-t-\alpha+1}^2q^{-\ell})}{\max\{\theta_{t+2},q\theta_{k-t}\}^2}
\\&=\frac{{k-\alpha\brack t}q\theta_{k-t} \theta_{k-t-\alpha+1}^{k-t-\alpha}q^{-\ell(k-t-\alpha-1)}}{\max\{\theta_{t+2},q\theta_{k-t}\}^2}
\frac{\theta_{t+1}(1+{k-\alpha\brack t}\theta_{k-t-\alpha+1}^2q^{-\ell})}{{k-\alpha\brack t}q\theta_{k-t}}
\\&<\frac{{k-\alpha\brack t}q\theta_{k-t} \theta_{k-t-\alpha+1}^{k-t-\alpha}q^{-\ell(k-t-\alpha-1)}}{\max\{\theta_{t+2},q\theta_{k-t}\}^2}.
\end{align*}
Taking $x=t+1$ in Lemma~\ref{3.4-i-case-1}~(iii) gives (iii).

(iv) Separating the summand with $i=\alpha$ and applying (i)--(iii), we obtain
{\footnotesize
\begin{align*}
&~~~~\frac{\theta_{t+1}\theta_{k-t-\alpha+1}^{k-t-\alpha}q^{-\ell(k-t-\alpha-1)}}{6\max\{\theta_{t+2},q\theta_{k-t}\}}\\
&+\frac{\theta_{t+1}}{\max\{\theta_{t+2},q\theta_{k-t}\}^2}
\left(v(0,0,t,k-1)q^{-\ell(k-t-1)}+\sum_{a=k-t-\alpha}^{k-t-1}\theta_{a+1}^aq^{-\ell(a-1)}\right)
\left(1+{k-\alpha\brack t}\theta_{k-t-\alpha+1}^2q^{-\ell}\right)\\
&<\frac1{24}+\frac17+\frac{49}{96}=\frac{467}{672}<\frac{57}{64}.
\end{align*}
}
$\qed$

\begin{lem}\label{3-4_2-2}
Let $k\geq t+4$, $\ell\geq k+2+\delta_{2,q}$ and $1\leq \alpha\leq k-t-3$. Then the following hold.
\begin{enumerate}[\rm(i)]
  \item $\dfrac{\left(v(t+1,t,t,k-1) +\theta_{t+1} \sum_{i=1}^{\alpha-1} (\theta_{k-t-i+1})^{k-t-i} q^{\ell i}\right) {k-\alpha\brack t}\theta_{k-t+1-\alpha}} {q^{\ell(k-t-1)}\max\{\theta_{t+2}, q\theta_{k-t}\}^2} <\dfrac{3}{14}.$
  \item $\dfrac{(\theta_{k-t-\alpha+1}) ^{k-t-\alpha-1} (\theta_{k-t-\alpha+1} +q\theta_{2}\theta_{t})} {q^{\ell(k-t-\alpha-1)} \max\{\theta_{t+2}, q\theta_{k-t}\}} \left(\dfrac{1}{6} + \dfrac{{k-\alpha\brack t} \theta_{k-t-\alpha+1}} {\max\{\theta_{t+2}, q\theta_{k-t}\}}\right) <
      \dfrac{303}{448}.$
\end{enumerate}
\end{lem}
\proof
(i) Since $3\leq k-t-\alpha\leq k-t-1$, taking $x=t+1$ in Lemma~\ref{3.4-i-case-1}~(i), we have
\begin{align*}
&~~~~\frac{\theta_{t+1}{k-\alpha\brack t}\theta_{k-t-\alpha+1}} {\max\{\theta_{t+2},q\theta_{k-t}\}^2}\left(v(0,0,t,k-1) q^{-\ell(k-t-1)} +\sum_{a=k-t-\alpha+1}^{k-t-1}\theta_{a+1}^a q^{-\ell(a-1)}\right)\\
&=\frac{\theta_{k-t-\alpha+1}}{q\theta_{k-t}} \frac{\theta_{t+1}{k-\alpha\brack t}q\theta_{k-t}}{\max\{\theta_{t+2},q\theta_{k-t}\}^2} \cdot\left(v(0,0,t,k-1)q^{-\ell(k-t-1)} +\sum_{a=k-t-\alpha+1}^{k-t-1}\theta_{a+1}^a q^{-\ell(a-1)}\right)\\ &<\frac1q\cdot\frac37\leq\frac3{14}.
\end{align*}

(ii) Since $q^2\theta_t<\theta_{t+2}$ and $\theta_{k-t-\alpha+1}\leq\theta_{k-t}$, we have
$$\frac{\theta_{k-t-\alpha+1}+q\theta_2\theta_t}{{\max\{\theta_{t+2},q\theta_{k-t}\}}}<\frac1q+\frac{q+1}q\leq2,\qquad
\frac{\theta_{k-t-\alpha+1}}{q^\ell}<\frac{q^{-t-\alpha-1-\delta_{2,q}}}{q-1}<\frac12.$$
If $k-t-\alpha+1\leq t+2$, then $\theta_{t+2}\geq q^{t+1-(k-t-\alpha)}\theta_{k-t-\alpha+1}$. Otherwise, $\theta_{k-t-\alpha+1}(\max\{\theta_{t+2},q\theta_{k-t}\})^{-1}<1<q^{k-t-\alpha-t-1}$. Hence by Lemma~\ref{q<q}~(iii),
\begin{align*}
\left(\frac{\theta_{k-t-\alpha+1}}{q^\ell}\right)^{k-t-\alpha-1}\frac{{k-\alpha\brack t}\theta_{k-t-\alpha+1}}{\max\{\theta_{t+2},q\theta_{k-t}\}}
&<4q^{t(k-t-\alpha)+k-t-\alpha-t-1}\left(\frac{q^{-t-\alpha-1-\delta_{2,q}}}{q-1}\right)^{k-t-\alpha-1}\\
&=\frac4{((q-1)q^{\alpha+\delta_{2,q}})^{k-t-\alpha-1}}\leq\frac4{4^2}=\frac14.
\end{align*}
Consequently,
$$\frac{\theta_{k-t-\alpha+1}+q\theta_2\theta_t}{\max\{\theta_{t+2},q\theta_{k-t}\}}\left(\frac{\theta_{k-t-\alpha+1}}{q^\ell}\right)^{k-t-\alpha-1}
\left(\frac16+\frac{{k-\alpha\brack t}\theta_{k-t-\alpha+1}}{\max\{\theta_{t+2},q\theta_{k-t}\}}\right)
<2\left(\frac1{6\cdot2^2}+\frac14\right)=\frac7{12}<\frac{303}{448}.$$
$\qed$

\begin{lem}\label{3-4_2-3-67681440}
Let $k\geq t+3$ and $\ell\geq k+2+\delta_{2,q}$. Then the following hold.
\begin{enumerate}[\rm(i)]
  \item $\dfrac{\left( v(t+1,t,t,k-1) +\theta_{t+1} \sum_{i=1}^{k-t-3} (\theta_{k-t-i+1}) ^{k-t-i} q^{\ell i}\right) {t+2\brack t} \theta_{3}} {q^{\ell(k-t-1)} \max\{\theta_{t+2}, q\theta_{k-t}\}^2} <\dfrac{1}{6}.$
  \item $\dfrac{\theta_3(\theta_3+q^2\theta_t)} {q^\ell\max\{\theta_{t+2}, q\theta_{k-t}\}} \left(\dfrac{1}{6}+\dfrac{{t+2\brack t}\theta_3}{\max\{\theta_{t+2}, q\theta_{k-t}\}}\right)<
      \dfrac{139}{192}$.
\item $\left(\dfrac{1}{6}+\dfrac{{t+2\brack t}\theta_3^2}{q^\ell\max\{\theta_{t+2}, q\theta_{k-t}\}}\right) \left(\dfrac{1}{6}+\dfrac{{t+2\brack t}\theta_3 q^2\theta_{k-t-1}}{q^\ell\max\{\theta_{t+2}, q\theta_{k-t}\}}\right)<\dfrac{529}{576}$.
\end{enumerate}
\end{lem}
\proof
(i) Taking $\alpha=k-t-2$ and $x=t+1$ in Lemma~\ref{3.4-i-case-1}~(i), we have
\begin{align*}
&~~~~\frac{\theta_{t+1}{t+2\brack t}\theta_3}{\max\{\theta_{t+2},q\theta_{k-t}\}^2}\left(v(0,0,t,k-1)q^{-\ell(k-t-1)}+\sum_{a=3}^{k-t-1}\theta_{a+1}^aq^{-\ell(a-1)}\right)
\\&=\frac{\theta_3}{q\theta_{k-t}}\frac{\theta_{t+1}{t+2\brack t}q\theta_{k-t}}{\max\{\theta_{t+2},q\theta_{k-t}\}^2}\left(v(0,0,t,k-1)q^{-\ell(k-t-1)}+\sum_{a=3}^{k-t-1}\theta_{a+1}^aq^{-\ell(a-1)}\right)
\\&<\frac1q\cdot\frac13\leq\frac16.
\end{align*}

(ii) Since ${t+2\brack t}=\theta_{t+2}(q^{t+1}-1)/(q^2-1)$, we have
\begin{align*}
\frac{{t+2\brack t}\theta_3^2}{q^\ell {\max\{\theta_{t+2},q\theta_{k-t}\}}}
&\leq\frac{(q^{t+1}-1)\theta_3^2}{q^\ell(q^2-1)}
<\frac{\theta_3^2}{(q^2-1)q^{k-t+1+\delta_{2,q}}}
\leq\begin{cases}
\frac{49}{3\cdot2^5}=\frac{49}{96},&q=2,\\
\frac18(1+\frac13+\frac19)^2=\frac{169}{648},&q\geq3.
\end{cases}
\end{align*}
It follows from $\theta_3+q^2\theta_t=\theta_{t+2}+q^2$ that
$$\frac{\theta_3+q^2\theta_t}{{\max\{\theta_{t+2},q\theta_{k-t}\}}}\leq1+\frac{q}{\theta_3}=1+\frac1{q+1+q^{-1}}\leq\frac97.$$
Since $\theta_3 q^{-\ell}\leq\max\{7/128,13/729\}<1/16$, we obtain
$$\frac{\theta_3+q^2\theta_t}{{\max\{\theta_{t+2},q\theta_{k-t}\}}}
\left(\frac{\theta_3}{6q^\ell}+\frac{{t+2\brack t}\theta_3^2}{q^\ell {\max\{\theta_{t+2},q\theta_{k-t}\}}}\right)
<\frac97\left(\frac1{96}+\frac{49}{96}\right)=\frac{75}{112}<\frac{139}{192}.$$

(iii) Similarly, we have
$$\frac{{t+2\brack t}\theta_3q^2\theta_{k-t-1}}{q^\ell {\max\{\theta_{t+2},q\theta_{k-t}\}}}
<\frac{\theta_3q^2q^{k-t-1}}{(q^2-1)q^{k-t+1+\delta_{2,q}}(q-1)}
=\frac{\theta_3}{(q^2-1)(q-1)q^{\delta_{2,q}}}\leq\max\left\{\frac76,\frac{13}{16}\right\}.$$
Together with the estimate for ${t+2\brack t}\theta_3^2/(q^\ell {\max\{\theta_{t+2},q\theta_{k-t}\}})$, this gives
$$\left(\frac16+\frac{{t+2\brack t}\theta_3^2}{q^\ell {\max\{\theta_{t+2},q\theta_{k-t}\}}}\right)
\left(\frac16+\frac{{t+2\brack t}\theta_3q^2\theta_{k-t-1}}{q^\ell {\max\{\theta_{t+2},q\theta_{k-t}\}}}\right)
<\left(\frac16+\frac{49}{96}\right)\left(\frac16+\frac76\right)=\frac{520}{576}<\frac{529}{576}.$$
$\qed$

\begin{lem}\label{5-20-11-21}
Let $k\geq t+3$ and $\ell\geq k+2+\delta_{2,q}$. Then the following hold.
\begin{enumerate}[\rm(i)]
  \item $\left(\dfrac{1}{6} +\dfrac{\theta_{t+1} \theta_{2}+ \theta_{k-t+1}} {\max\{\theta_{t+2}, q\theta_{k-t}\}}\right) \left(\dfrac{1}{6} +\dfrac{(\theta_{t+1} \theta_{2}+ \theta_{k-t+1}) \theta_{k-t+1}q^{-\ell}} {\max\{\theta_{t+2}, q\theta_{k-t}\}}\right) <\dfrac{529}{576}$.
  \item $\left(\dfrac{1}{6} +\dfrac{1} {\max\{\theta_{t+2}, q\theta_{k-t}\}}\right) \left(\dfrac{1}{6} +\dfrac{\theta_{t+1} (\theta_{k-t+1})^2 q^{-\ell}} {\max\{\theta_{t+2}, q\theta_{k-t}\}}\right) <\dfrac{529}{576}$.
  \item If $t+2\leq y\leq k-1$, then
  $\left(\dfrac{1}{6} +\dfrac{\theta_{t+1} \theta_{k-t+1}} {\max\{\theta_{t+2}, q\theta_{k-t}\}}\right) \dfrac{(\theta_{k-t+1} q^{-\ell})^{y-t-1}} {\max\{\theta_{t+2}, q\theta_{k-t}\}} <
  \dfrac{93}{1024}.$ 
\end{enumerate}
\end{lem}
\proof
Since $\theta_{k-t+1}=1+q\theta_{k-t}$ and $q\theta_{k-t}\geq14$, we have
$$\frac{\theta_{k-t+1}}{\max\{\theta_{t+2},q\theta_{k-t}\}}\leq1+\frac1{q\theta_{k-t}}\leq\frac{15}{14},\quad
\frac{\theta_{k-t+1}}{q^\ell}<\frac{q^{-t-1-\delta_{2,q}}}{q-1}\leq\frac18,\quad
\frac{\theta_{t+1}\theta_{k-t+1}}{q^\ell}<\frac{q^{k+2-\ell}}{(q-1)^2}\leq\frac12.$$

(i) If $q\geq3$ or $t\geq2$, then $\theta_{k-t+1}q^{-\ell}<1/16$ and
$$\frac{\theta_{t+1}\theta_2+\theta_{k-t+1}}{\max\{\theta_{t+2},q\theta_{k-t}\}}<\frac{q+1}q+\frac{15}{14}\leq\frac{18}7.$$
Hence the product in (i) is less than
$$\left(\frac16+\frac{18}7\right)\left(\frac16+\frac{18}{7\cdot16}\right)=\frac{6325}{7056}<\frac{529}{576}.$$
If $q=2$ and $t=1$, then $(\theta_{t+1}\theta_2+\theta_{k-t+1})/{\max\{\theta_{t+2},q\theta_{k-t}\}}\leq9/14+15/14=12/7$. Thus the product is less than
$$\left(\frac16+\frac{12}7\right)\left(\frac16+\frac{12}{7\cdot8}\right)=\frac{316}{441}<\frac{529}{576}.$$

(ii) We have
$$\left(\frac16+\frac1{\max\{\theta_{t+2},q\theta_{k-t}\}}\right)\left(\frac16+\frac{\theta_{t+1}\theta_{k-t+1}^2}{{\max\{\theta_{t+2},q\theta_{k-t}\}}q^\ell}\right)
<\left(\frac16+\frac1{14}\right)\left(\frac16+\frac12\cdot\frac{15}{14}\right)=\frac{295}{1764}<\frac{529}{576}.$$

(iii) Since $y-t-1\geq1$, we obtain
\begin{align*}
&~~~~\left(\frac16+\frac{\theta_{t+1}\theta_{k-t+1}}{\max\{\theta_{t+2},q\theta_{k-t}\}}\right)\frac{(\theta_{k-t+1}q^{-\ell})^{y-t-1}}{\max\{\theta_{t+2},q\theta_{k-t}\}}\\
&\leq\frac{\theta_{k-t+1}}{6{\max\{\theta_{t+2},q\theta_{k-t}\}}q^\ell}+\frac{\theta_{t+1}\theta_{k-t+1}}{{\max\{\theta_{t+2},q\theta_{k-t}\}}q^\ell}\frac{\theta_{k-t+1}}{\max\{\theta_{t+2},q\theta_{k-t}\}}\\
&<\frac1{6\cdot14\cdot8}+\frac1{2\cdot14}\cdot\frac{15}{14}
=\frac{187}{4704}<\frac{93}{1024}.
\end{align*}
$\qed$

\begin{lem}\label{3-1<maxhh}
Let $q=2$, $k\geq t+2$ and $\ell\geq k+2+\delta_{2,q}$. Then the following hold.
\begin{enumerate}[\rm(i)]
  \item $g(\theta_{k-t},t+1) <h_2(\ell,k,t)$.
  \item $g(2\theta_{k-t}, t+1)\left((\theta_{k-t} +(2\theta_{k-t})^2 2^{-\ell}) 2^{\ell(k-t-1)} +2^{k}-2^{k-t}\right) < \max\{(h_1(\ell,k; t+2,0))^2, (h_2(\ell,k,t))^2\}$.
\end{enumerate}
\end{lem}
\proof
(i) By \eqref{h_2-} and \eqref{123058}, we have
$$\widetilde h_2(\ell,k,t)>2\theta_{k-t}-2^{-\ell}\sum_{1\leq i<j\leq k-t}2^{i+j}
>2\theta_{k-t}-2^{-\ell-1}\left(\sum_{i=1}^{k-t}2^i\right)^2
=2\theta_{k-t}(1-2^{-\ell}\theta_{k-t}).$$
Since $\ell\geq k+3$, we have
$$8\theta_{t+1}\theta_{k-t-1}+2\theta_{k-t}
=8(2^{t+1}-1)(2^{k-t-1}-1)+2(2^{k-t}-1)
=2^{k+3}-2^{t+4}-2^{k-t+1}+6<2^\ell.$$
Hence \eqref{g-} gives
$$\frac{\widetilde g(\theta_{k-t},t+1)}{2\theta_{k-t}}
=\frac12+4\theta_{t+1}\theta_{k-t-1}2^{-\ell}
<1-2^{-\ell}\theta_{k-t}<\frac{\widetilde h_2(\ell,k,t)}{2\theta_{k-t}}.$$

(ii) By Lemma~\ref{fuzhu}~(ii), we have
$$\frac{\widetilde g(2\theta_{k-t},t+1)}{2\theta_{k-t}}
=1+4\theta_{t+1}\theta_{k-t-1}2^{-\ell}<1+\frac{1-2^{-t-1}}2=\frac32-2^{-t-2}.$$
Since $2^{k-t}<2\theta_{k-t}$ and $k-t\geq2$, we have
\begin{align*}
\frac{(\theta_{k-t}+(2\theta_{k-t})^22^{-\ell})2^{\ell(k-t-1)}+2^k-2^{k-t}}{2\theta_{k-t}2^{\ell(k-t-1)}}
&=\frac12+2\theta_{k-t}2^{-\ell}+\frac{2^{k-t}(2^t-1)}{2\theta_{k-t}2^{\ell(k-t-1)}}\\
&<\frac12+2^{-t-2}+2^{t-\ell}\leq\frac{17}{32}+2^{-t-2}.
\end{align*}
It follows from
$$\left(\frac32-2^{-t-2}\right)\left(\frac{17}{32}+2^{-t-2}\right)
=\frac{51}{64}+\frac{31}{32}2^{-t-2}-2^{-2t-4}
<\frac{51}{64}+\frac{31}{256}=\frac{2115}{2304}<\frac{529}{576}$$
and Lemma~\ref{fuzhu}~(iii) that (ii) holds.
$\qed$

\begin{lem}\label{u0-estimates}
Let $q=2$, $k\geq t+2$, $\ell\geq k+1$ and $t+1\leq x\leq k-1$. Then the following hold.
\begin{enumerate}[\rm(i)]
  \item $u_0(x)\cdot 2^{t-1}\leq \dfrac{2}{3}$.
  \item $u_0(t+1)\cdot 2^{t-1}\leq \left\{
	\begin{array}{ll}
        \frac{3}{8},&\text{if}~k-t\in \{2,3\}, \vspace{0.1cm}\\
        \frac{1}{4},&\text{if}~k-t\geq 4.
	\end{array}
	\right.$
  \item $v(x,t,t,k-1)+\sum_{i=1}^{k-t-2} {\min\{x, k-i-1\}\brack t} (\theta_{k-t-i+1})^{k-t-i}2^{\ell i}\leq u_0(x)\cdot 2^{\ell(k-t)}.$
\end{enumerate}
\end{lem}
\proof
In \eqref{u_0-x}, fix $k-t$ and $x-t$. Since $k-x\geq1$, $j-\min\{x-t,j-1\}\geq1$ and
$$2^{t-1}2^{-tb}=2^{-b}2^{-(t-1)(b-1)}\leq2^{-b}$$
for $b\geq1$, it suffices to prove (i) and (ii) for $t=1$.

(i) The first term in \eqref{u_0-x} increases in $x$. In each summand, increasing $\min\{x-1,j-1\}$ increases the numerator and decreases the denominator. Hence
$$u_0(x)\leq u_0(k-1)=\frac{1-2^{-(k-t)}}2+\frac12\sum_{j=2}^{k-t-1}\frac{(2^{j+1}-1)^j}{2^{j(k-t+1)}\prod_{b=1}^{j-1}(1-2^{-b})}.$$
For $k-t=2,3,4$, respectively, we obtain
\begin{align*}
u_0(2)=\frac38,~~
u_0(3)=\frac7{16}+\frac{7^2}{2^9\cdot(1/2)}=\frac{161}{256}
~~
\text{and}
~~
u_0(4)=\frac{15}{32}+\frac{7^2}{2^{11}\cdot(1/2)}+\frac{15^3}{2^{16}\cdot(3/8)}=\frac{5357}{8192}.
\end{align*}
Each is less than $2/3$. Suppose $k-t\geq5$. For $2\leq j\leq k-t-2$, we have
$j(k-t-j)-2(k-t-2)=(j-2)(k-t-2-j)\geq0$. By Lemma~\ref{40-41-42}~(i),
\begin{align*}
u_0(k-1) &<\frac12+\frac{256}{147} \sum_{j=2}^{k-t-1}2^{j(j+1)-j(k-t+1)}\\
&\leq\frac12+\frac{256}{147} \left(2^{1-(k-t)}+(k-t-3)2^{-2(k-t-2)}\right)\\
&\leq\frac12+\frac{256}{147} \left(\frac1{16}+\frac2{64}\right)=\frac{65}{98}<\frac23.
\end{align*}
Here $(k-t-3)2^{-2(k-t-2)}$ decreases in $k-t$ since $(k-t-2)/(4(k-t-3))<1$.

(ii) For $t=1$ and $x=2$, we have
$$u_0(2)=2^{1-(k-t)}\prod_{a=2}^{k-t}(1-2^{-a})+\sum_{j=2}^{k-t-1}2^{2-j}\frac{(2^{j+1}-1)^j}{2^{j(k-t+1)}}.$$
It equals $3/8$ for $k-t=2$, and $(1-2^{-2})(1-2^{-3})/4+49/256=91/256<3/8$ for $k-t=3$.
If $k-t\geq4$, then $j(k-t+1-j)-2(k-t-1)=(j-2)(k-t-1-j)\geq0$ for $2\leq j\leq k-t-1$. Hence
$$u_0(2)<2^{1-(k-t)}+\sum_{j=2}^{k-t-1}2^{2-j(k-t+1-j)}
\leq2^{1-(k-t)}+(k-t-2)2^{4-2(k-t)}\leq\frac18+\frac2{16}=\frac14.$$

(iii) For any $t\geq1$, by \eqref{v-x-y-z-w-yinyong} and $\ell\geq k+1$, we have
\begin{align*}
\frac{v(x,t,t,k-1)}{2^{\ell(k-t)}}
&=2^{t(x-t)+(k-t)(k-t+1)-\ell(k-t)}\prod_{a=t+1}^x(1-2^{-a})\prod_{a=x-t+1}^{k-t}(1-2^{-a})\\
&\leq2^{-t(k-x)}\prod_{a=x-t+1}^{k-t}(1-2^{-a}).
\end{align*}
Putting $j=k-t-i$, we have $\min\{x,k-i-1\}=t+\min\{x-t,j-1\}$. By the product formula for Gaussian coefficients,
\begin{align*}
&\sum_{i=1}^{k-t-2}\frac{{\min\{x,k-i-1\}\brack t}\theta_{k-t-i+1}^{k-t-i}2^{\ell i}}{2^{\ell(k-t)}}
\\&=\sum_{j=2}^{k-t-1}{t+\min\{x-t,j-1\}\brack t}\theta_{j+1}^j2^{-\ell j}\\
&\leq\sum_{j=2}^{k-t-1}\frac{2^{-t(j-\min\{x-t,j-1\})}\theta_{j+1}^j}{2^{j(k-t+1)}\prod_{b=1}^{\min\{x-t,j-1\}}(1-2^{-b})}.
\end{align*}
Together with \eqref{u_0-x}, this proves (iii).
$\qed$

\begin{lem}\label{40-41-42}
Let $q=2$, and let $x$ be an integer with $x\geq t$. Then the following hold.
\begin{enumerate}[\rm(i)]
  \item For every positive integer $m$, we have $\prod_{j=1}^{m}(1-2^{-j})>\frac{147}{512}$.
  \item $2^{-t(x-t)}{x\brack t}\leq \prod_{j=1}^{\min\{t,x-t\}}(1-2^{-j})^{-1}.$
  \item If $x\leq k$, then $2^{-(k+1)(x-t)}v(x,t,t,x-1) \leq \prod_{j=1}^{t}(1-2^{-j})^{-1}$.
\end{enumerate}
\end{lem}
\proof (i) For every positive integer $j$, we have $1-2^{-j}<1$. By \eqref{x}, we obtain
\begin{align*}
\prod_{j=1}^{m}(1-2^{-j})>\prod_{j=1}^{m+3}(1-2^{-j})\geq \frac{21}{64}\left(1-\sum_{j=4}^{m+3}2^{-j}\right) >\frac{147}{512},
\end{align*}
and so (i) holds.

(ii) By the product formula for Gaussian coefficients and $ {x\brack t}={x\brack x-t}$, we have
$$2^{-t(x-t)}{x\brack t}=\prod_{j=1}^{x-t}\frac{1-2^{-t-j}}{1-2^{-j}}
=\prod_{j=1}^t\frac{1-2^{t-x-j}}{1-2^{-j}}\leq\prod_{j=1}^{\min\{t,x-t\}}(1-2^{-j})^{-1}.$$

(iii) Since $q=2$, we have
\begin{align*}
{x\brack t} 2^{-(k+1)(x-t)} \prod_{j=t}^{x-1}2^{j-t+1}\theta_{k-j} &= \left(2^{-t(x-t)}{x\brack t}\right) \prod_{j=k-x+1}^{k-t}(1-2^{-j}) \\ &=\frac{\prod_{j=x-t+1}^{x}(1-2^{-j}) \prod_{j=k-x+1}^{k-t}(1-2^{-j})} {\prod_{j=1}^{t}(1-2^{-j})} \leq \prod_{j=1}^{t}(1-2^{-j})^{-1},
\end{align*}
and so (iii) holds.

This completes the proof.$\qed$

\begin{lem}\label{t-and-geq-t+2}
Let $q=2$, $k\geq t+1$ and $\ell\geq k+1$. Suppose that $x$ and $r$ are integers with $t+1\leq x\leq k$. Then the following hold.
\begin{enumerate}[\rm(i)]
  \item If $t\leq r \leq x\leq k$, then
      \begin{align*}
      v(0,0,r,x-1)\left({r\brack t}\left(1- 2^{1-\ell}\theta_{k-t}\right) +{x\brack t} 2^{1-\ell}\theta_{k-t}\right) <2^{\ell(x-t)}.
      \end{align*}
  \item Let $k\geq t+2$ and $k\leq r\leq 2k-t$. Set $m=\max\{x,r-k+t\}$. Then
      $$ v(k-1,t,t,x-1) 2^{\ell(k-x)} +v(k-1,t-1,t,m-1) 2^{\ell(k-m)+2k-t-r} <\frac{2^{2\ell(k-t)-r+2k-t}}{v(x,t,t,k-1)}.$$
\end{enumerate}
\end{lem}
\proof (i) By \eqref{v-x-y-z-w},
$$\frac{v(0,0,r,x-1)}{2^{\ell(x-t)}}=2^{-\ell(r-t)}\prod_{j=r}^{x-1}2^{j-t+1-\ell}\theta_{k-j}.$$
For $t\leq j<k$, we have $2^{j-t+1-\ell}\theta_{k-j}
 =2^{k-t+1-\ell}(1-2^{j-k})<2^{-t}.$
If $r\geq t+1$, then
\begin{align*}
 2^{-\ell(r-t)}\prod_{j=r}^{x-1}2^{j-t+1-\ell}\theta_{k-j}
 &\leq 2^{-\ell(r-t)-t(x-r)}\\
 &=2^{-\ell-t(x-t-1)-(\ell-t)(r-t-1)}
 \leq 2^{-\ell-t(x-t-1)}.
\end{align*}
Since $2^{1-\ell}\theta_{k-t}<2^{-t}<1$, Lemma~\ref{q<q}~(iii) gives
$$
 {r\brack t}+\left({x\brack t}-{r\brack t}\right)2^{1-\ell}\theta_{k-t}
 \leq{x\brack t}\leq4\cdot2^{t(x-t)}.
$$
For $k\geq t+2$, the left-hand side of (i) divided by $2^{\ell(x-t)}$ is at most $4\cdot2^{t-\ell}\leq1/2$. If $k=t+1$, we have $r=x=k$, so the same ratio equals $2^{-\ell}\theta_{t+1}<1$.

Suppose $r=t$. Then $x-t\geq1$, so $\prod_{j=t}^{x-1}2^{j-t+1-\ell}\theta_{k-j}<2^{-t(x-t)}.$
For $1\leq j\leq t$, $$\frac{2^{x-t+j}-1}{2^j-1}
 =1+\frac{2^j}{2^j-1}(2^{x-t}-1)\leq1+2(2^{x-t}-1).$$
Hence
\begin{align*}
 {x\brack t}-1&=\prod_{j=1}^t\frac{2^{x-t+j}-1}{2^j-1}-1
 \leq\big(1+2(2^{x-t}-1)\big)^t-1\\
 & =\sum_{j=1}^t\binom tj2^j(2^{x-t}-1)^j
 \leq2^t\sum_{j=1}^t\binom tj(2^{x-t}-1)^j\\
 &=2^t\left(2^{t(x-t)}-1\right).
\end{align*}
It follows that
\[
 1+\left({x\brack t}-1\right)2^{1-\ell}\theta_{k-t}
 \leq1+2^t(2^{t(x-t)}-1)2^{-t}=2^{t(x-t)}.
\]
By \eqref{v-x-y-z-w}, (i) holds.

(ii) By Lemma~\ref{40-41-42}~(ii), for all nonnegative integers $a$ and $b$, we have
$$2^{-ab}{a+b\brack b}=\prod_{j=1}^a\frac{1-2^{-b-j}}{1-2^{-j}}
\leq\prod_{j=1}^{\min\{a,b\}}(1-2^{-j})^{-1},$$
where equality holds if $a=0$ or $b=0$.
For $t\leq s\leq k$, by \eqref{v-x-y-z-w},
\begin{equation}\label{binary-v-product}
\frac{v(0,0,t,s-1)}{2^{(k+1)(s-t)}}
=\prod_{j=t}^{s-1}2^{-t}(1-2^{j-k})=2^{-t(s-t)}\prod_{j=k-s+1}^{k-t}(1-2^{-j}).
\end{equation}
Multiplying both sides of (ii) by $v(x,t,t,k-1)2^{r-2k+t-2\ell(k-t)}$, we see that it suffices to take $\ell=k+1$ since the exponents of $2^{-\ell}$ in the two summands are $k+x-2t$ and $k+m-2t$, respectively. By \eqref{binary-v-product},
\begin{align*}
&~~~~\frac{2^{r-2k+t}v(x,t,t,k-1)v(k-1,t,t,x-1)}{2^{(k+1)(k+x-2t)}}\\
&=2^{r-2k+t-t(k+x-2t)}{x\brack t}{k-1\brack t}
\prod_{j=1}^{k-t}(1-2^{-j})\prod_{j=k-x+1}^{k-t}(1-2^{-j})\\
&=2^{r-2k}\left(2^{-t(x-t)}{x\brack t}\right)
\left(2^{-t(k-t-1)}{k-1\brack t}\right)
\prod_{j=1}^{k-t}(1-2^{-j})\prod_{j=k-x+1}^{k-t}(1-2^{-j}),
\end{align*}
and
\begin{align*}
&~~~~\frac{v(x,t,t,k-1)v(k-1,t-1,t,m-1)}{2^{(k+1)(k+m-2t)}}\\
&=2^{-t(k+m-2t)}{x\brack t}{k-1\brack t-1}
\prod_{j=1}^{k-t}(1-2^{-j})\prod_{j=k-m+1}^{k-t}(1-2^{-j})\\
&=2^{t-k-t(m-x)}\left(2^{-t(x-t)}{x\brack t}\right)
\prod_{j=1}^{k-t}(1-2^{-t+1-j})\prod_{j=k-m+1}^{k-t}(1-2^{-j}).
\end{align*}
If $t=1$, then $2^{-a}{a+1\brack 1}=2(1-2^{-a-1})<2$. Since $r\leq2k-t$ and $m\geq x$, the sum of the two expressions is at most
$$\left(2+2^{1-(k-t)}\right)\prod_{j=1}^{k-t}(1-2^{-j})
\leq\left(2+\frac12\right)\frac12\cdot\frac34=\frac{15}{16}<1.$$
If $t\geq2$ and $k-t\geq3$, then the sum is at most
\begin{align*}
2^{-t}\prod_{j=1}^{k-t}(1-2^{-j})\prod_{j=1}^t(1-2^{-j})^{-2}
+2^{t-k}\prod_{j=1}^{k-t}(1-2^{-j})^{-1}\leq\frac14\cdot\frac{21}{64}\left(\frac83\right)^2+\frac18\cdot\frac{64}{21}
=\frac7{12}+\frac8{21}<1.
\end{align*}
Indeed, for $a\geq1$ and $b\in\{1,2\}$,
$$\frac{2^{-a-1}\prod_{j=1}^{a+1}(1-2^{-j})^{-b}}{2^{-a}\prod_{j=1}^a(1-2^{-j})^{-b}}
=\frac1{2(1-2^{-a-1})^b}\leq\frac89.$$
Suppose $t\geq2$ and $k-t=2$. If $x=t+1$, then $k-m\leq1$ and the sum is at most
$$\frac14\cdot2^2\cdot\frac38\cdot\frac34+\frac14\cdot2\cdot\frac34=\frac9{32}+\frac38<1.$$
If $x=k$, then $m=k$ and the sum is at most
$$\frac14\cdot\frac83\cdot2\left(\frac38\right)^2+\frac14\cdot\frac83\cdot\frac38=\frac3{16}+\frac14<1.$$
This completes the proof.
$\qed$

\begin{lem}\label{3_4-ii-jisuan-q=2}
Let $q=2$, $k\geq t+3$, $\ell\geq k+1$, $1\leq \alpha\leq k-t-2$, $t+1\leq x\leq k-1$ and $k-\alpha\leq r\leq k-1$. Then
$$\frac{v(r,t,t,x-1)} {2^{\ell(x-t)}} \left(\frac{v(x,t,t,k-1)}{2^{\ell(k-t)}} + \sum_{i=1}^{\alpha} \frac{v(\min\{x,k-i-1+\delta_{i,\alpha}\}, t,\min\{k-i,r\},r-1)}{(\theta_{k-t-i+1})^{-(k-t-i)} 2^{\ell(\max\{k-i,r\}-t)}}\right)<1.$$
\end{lem}
\proof
By \eqref{v-x-y-z-w}, it suffices to take $\ell=k+1$, since each summand decreases in $\ell$.
By \eqref{binary-v-product}, we have
\begin{align*}
\frac{v(r,t,t,x-1)}{2^{(k+1)(x-t)}}&=2^{-t(x-t)}{r\brack t}\prod_{b=k-x+1}^{k-t}(1-2^{-b}),\\
\frac{v(x,t,t,k-1)}{2^{(k+1)(k-t)}}&=2^{-t(k-t)}{x\brack t}\prod_{b=1}^{k-t}(1-2^{-b}).
\end{align*}
Since $r\leq k-1$, multiplying these equalities gives
\begin{align}\label{binary-initial}
\frac{v(r,t,t,x-1)v(x,t,t,k-1)}{2^{(k+1)(k+x-2t)}} \leq\frac{v(x,t,t,x-1)}{2^{(k+1)(x-t)}}\cdot 2^{-t(k-t)}{k-1\brack t}\prod_{b=1}^{k-t}(1-2^{-b}).
\end{align}
For $1\leq i\leq\alpha$, by $\min\{x,k-i-1+\delta_{i,\alpha}\}\leq x$, we have
\begin{align*}
&~~~~v(\min\{x,k-i-1+\delta_{i,\alpha}\},t,\min\{k-i,r\},r-1)\\
&\leq{x\brack t}\prod_{u=\min\{k-i,r\}}^{r-1}2^{k-t+1}(1-2^{u-k})
={x\brack t}2^{(k-t+1)(r-\min\{k-i,r\})}\prod_{b=k-r+1}^{\max\{i,k-r\}}(1-2^{-b}).
\end{align*}
Since $r-\min\{k-i,r\}=\max\{k-i,r\}-(k-i)$, it follows that
\begin{align}\label{binary-term}
&~~~~\frac{v(r,t,t,x-1)}{2^{(k+1)(x-t)}}
\frac{v(\min\{x,k-i-1+\delta_{i,\alpha}\},t,\min\{k-i,r\},r-1)\theta_{k-t-i+1}^{k-t-i}}{2^{(k+1)(\max\{k-i,r\}-t)}}\nonumber\\
&\leq\frac{v(x,t,t,x-1)}{2^{(k+1)(x-t)}}
\left(\frac{2^{k-t-i+1}-1}{2^{k-t+1}}\right)^{k-t-i} \cdot 2^{-t(\max\{k-i,r\}-t)}{r\brack t}\prod_{b=k-r+1}^{\max\{i,k-r\}}(1-2^{-b}).
\end{align}

\textbf{Case~1.} $3\leq k-t\leq5$. If $r\leq k-i$, then the product over $b$ in \eqref{binary-term} is empty and
$$2^{-t(k-i-t)}{r\brack t}\leq 2^{-t(k-i-t)}{k-i\brack t}.$$
If $k-i\leq r\leq k-2$, then $r-t\geq k-i-t\geq2$ and $k-r\leq r-t+1$. Hence
$$\frac{2^{-t(r+1-t)}{r+1\brack t}\prod_{b=k-r}^{i}(1-2^{-b})}
{2^{-t(r-t)}{r\brack t}\prod_{b=k-r+1}^{i}(1-2^{-b})}
=\frac{(1-2^{-r-1})(1-2^{-(k-r)})}{1-2^{-(r-t+1)}}<1.$$
Consequently, for $k-i\leq r\leq k-1$, we have
$$2^{-t(r-t)}{r\brack t}\prod_{b=k-r+1}^{i}(1-2^{-b})\leq2^{-t(k-i-t)}{k-i\brack t}.$$
In the sum over $i$, putting $j=k-t-i$ gives $k-t-\alpha\leq j\leq k-t-1$. Since $k-t-\alpha\geq2$, by \eqref{binary-initial} and \eqref{binary-term} it suffices to prove
\begin{align}\label{binary-small}
\frac{v(x,t,t,x-1)}{2^{(k+1)(x-t)}}
\left(2^{-t(k-t)}{k-1\brack t}\prod_{b=1}^{k-t}(1-2^{-b}) +\sum_{j=2}^{k-t-1}2^{-tj}{t+j\brack t}\left(\frac{2^{j+1}-1}{2^{k-t+1}}\right)^j\right)<1.
\end{align}
Replacing $x$ by $x+1$ multiplies the left-hand side by
$\frac{(1-2^{-x-1})(1-2^{-(k-x)})}{1-2^{-(x-t+1)}}.$
For $k-t=3$, the ratio at $x=t+1$ equals $1-2^{-t-2}<1$. For $k-t=4,5$, it is at least $(7/8)^2/(3/4)=49/48$ at $x=t+1$, and less than $1$ for $x\geq t+2$ since $k-x\leq x-t+1$.
Consequently we may take $x=t+1$ for $k-t=3$ and $x=t+2$ for $k-t=4,5$. We use
$$2^{-t}{t+1\brack t}=2-2^{-t},\qquad
2^{-ta}{t+a\brack t}=2^{-t(a-1)}{t+a-1\brack t}\frac{2^a-2^{-t}}{2^a-1}\quad(a\geq2).$$

If $k-t=3$, then the left-hand side of \eqref{binary-small} is
\begin{align*}
&~~~~\frac78 2^{-t}{t+1\brack t}2^{-2t}{t+2\brack t}\left(\frac{21}{64}2^{-t}+\frac{49}{256}\right)
=\frac{49}{6144}(2-2^{-t})^2(4-2^{-t})(12\cdot2^{-t}+7)\\
&=\frac{343}{384}+\frac{637}{1536}2^{-t}
+2^{-2t}\left(-\frac{1127}{768}+\frac{4361}{6144}2^{-t}-\frac{49}{512}2^{-2t}\right)\\
&<\frac9{10}+\frac5{12}2^{-t}-2^{-2t}
=\frac9{10}+\frac{25}{576}-\left(2^{-t}-\frac5{24}\right)^2<1,
\end{align*}
where $-1127/768+4361/12288<-1$.

If $k-t=4$, then the left-hand side of \eqref{binary-small} is
\begin{equation}\label{binary-four}
\frac{105}{128}2^{-2t}{t+2\brack t}\left(\frac{315}{1024}2^{-t}2^{-3t}{t+3\brack t}
+\frac{49}{1024}2^{-2t}{t+2\brack t}+\frac{3375}{32768}2^{-3t}{t+3\brack t}\right).
\end{equation}
For $t=1,2$, using $315/1024<5/16$, $49/1024<1/20$ and $3375/32768<5/48$, we obtain, respectively,
\begin{align*}
&\frac{105}{128}\cdot\frac74\left(\left(\frac5{32}+\frac5{48}\right)\frac{15}8+\frac1{20}\cdot\frac74\right)=\frac{108339}{131072}<1,\\
&\frac{105}{128}\cdot\frac{35}{16}\left(\left(\frac5{64}+\frac5{48}\right)\frac{155}{64}+\frac1{20}\cdot\frac{35}{16}\right)=\frac{8292025}{8388608}<1
\end{align*}
as upper bounds for \eqref{binary-four}. For $t\geq3$, substituting $2^{-2t}{t+2\brack t}=(2-2^{-t})(4-2^{-t})/3$ and $2^{-3t}{t+3\brack t}=2^{-2t}{t+2\brack t}(8-2^{-t})/7$ into \eqref{binary-four} gives
\begin{align*}
&~~~~ \frac{5(4-2^{-t})^2(2-2^{-t})^2}{12582912} (37976+77265\cdot2^{-t}-10080\cdot2^{-2t})\\
&<\frac{29}{30}+\frac{13}{25}2^{-t}-\frac{13}6 2^{-2t}
=\frac{1871}{1875}-\frac{13}6\left(2^{-t}-\frac3{25}\right)^2<1.
\end{align*}
Here we use $2^{-t}\leq1/8$ and $-237805/98304+1887395/(8\cdot1048576)<-13/6$.

If $k-t=5$, then $\prod_{b=1}^5(1-2^{-b})=9765/32768<3/10$ and $\prod_{b=4}^5(1-2^{-b})=465/512$. Since
$$2^{-2t}{t+2\brack t}\leq 2^{-3t}{t+3\brack t}\leq 2^{-4t}{t+4\brack t}$$
and
$\left(\frac7{64}\right)^2+\left(\frac{15}{64}\right)^3 +\left(\frac{31}{64}\right)^4
<\frac1{80}+\frac1{72}+\frac1{18}=\frac{59}{720},$
the left-hand side of \eqref{binary-small} is less than
$$\frac{465}{512}2^{-2t}{t+2\brack t}2^{-4t}{t+4\brack t}\left(\frac3{10}2^{-t}+\frac{59}{720}\right)
<\begin{cases}
4(\frac3{20}+\frac{59}{720})=\frac{167}{180},&t=1,\\
\frac{15}{16}\cdot\frac94\cdot\frac83(\frac3{40}+\frac{59}{720})=\frac{113}{128},&t=2,\\
\frac{15}{16}\cdot\frac83\cdot\frac{13}4(\frac3{80}+\frac{59}{720})=\frac{559}{576},&t\geq3.
\end{cases}$$
Indeed, for $t=1,2$, respectively, we have
$2^{-2}{3\brack1}=\frac74,$ $ 2^{-4}{5\brack1}=\frac{31}{16},$ $
2^{-4}{4\brack2}=\frac{35}{16},$ and $ 2^{-8}{6\brack2}=\frac{651}{256}.$
For $t\geq3$, Lemma~\ref{40-41-42}~(ii) gives
$$2^{-2t}{t+2\brack t}\leq\frac83~~~~\text{and}~~~~2^{-4t}{t+4\brack t}\leq\frac{1024}{315}<\frac{13}4.$$

\textbf{Case~2.} $k-t\geq6$. By the product formula for Gaussian coefficients,
$$2^{-t(k-t)}{k-1\brack t}\prod_{b=1}^{k-t}(1-2^{-b})
=2^{-t}(1-2^{t-k})\prod_{b=1}^{k-t-1}(1-2^{-t-b})\leq2^{-t}(1-2^{-t-1}).$$
By Lemma~\ref{40-41-42}~(iii), the right-hand side of \eqref{binary-initial} is at most
$2^{-t}(1-2^{-t-1})\prod_{b=1}^t(1-2^{-b})^{-1}.$
Moreover, Lemma~\ref{40-41-42}~(ii) gives
$$2^{-t(\max\{k-i,r\}-t)}{r\brack t}\prod_{b=k-r+1}^{\max\{i,k-r\}}(1-2^{-b})
\leq2^{-t(r-t)}{r\brack t}\leq\prod_{b=1}^t(1-2^{-b})^{-1}.$$
Since $(2^{k-t-i+1}-1)/2^{k-t+1}<2^{-i}$, summing \eqref{binary-term} over $i$ and applying Lemma~\ref{40-41-42}~(iii), we obtain an upper bound of
\begin{align*}
\prod_{b=1}^t(1-2^{-b})^{-2}\sum_{i=1}^\alpha2^{-i(k-t-i)}
&\leq\prod_{b=1}^t(1-2^{-b})^{-2}
\left(2^{1-(k-t)}+(k-t-3)2^{4-2(k-t)}\right)\\
&\leq\left(\frac1{32}+\frac3{256}\right)\prod_{b=1}^t(1-2^{-b})^{-2}.
\end{align*}
Here $i(k-t-i)-2(k-t-2)=(i-2)(k-t-i-2)\geq0$ for $2\leq i\leq k-t-2$.
We claim that $4\prod_{b=1}^t(1-2^{-b})\geq1+2^{1-t}$. Equality holds for $t=1$. The induction step follows from
$$(1+2^{1-t})(1-2^{-t-1})-(1+2^{-t})=2^{-t}(1/2-2^{-t})\geq0.$$
Consequently,
\begin{align*}
&1-2^{-t}(1-2^{-t-1})\prod_{b=1}^t(1-2^{-b})^{-1}
-\frac{11}{256}\prod_{b=1}^t(1-2^{-b})^{-2}\\
&\geq1-\frac{4\cdot2^{-t}(1-2^{-t-1})}{1+2^{1-t}}-\frac{11}{16(1+2^{1-t})^2}\\
&=\frac{5/16-2^{1-2t}(1-2^{1-t})}{(1+2^{1-t})^2}>0,
\end{align*}
since $2^{1-2t}(1-2^{1-t})\leq2^{-t}(1-2^{1-t})=1/8-2(2^{-t}-1/4)^2\leq1/8$. This completes the proof.
$\qed$

\begin{lem}\label{q=2-u_0<22515377}
Let $q=2$, $k\geq t+2$, $\ell\geq k+1$, $t+1\leq x\leq k-1$ and $t+1\leq y\leq k-1$. Then the following hold.
\begin{enumerate}[\rm(i)]
  \item {\footnotesize $\left(u_0(x)+ \dfrac{\max\{3\theta_{t+1}, 2\theta_{k-t}\} v(0,0,t+1,y-1)} {2^{\ell(y-t)}}\right) \left(u_0(y)+ \dfrac{\max\{3\theta_{t+1}, 2\theta_{k-t}\} v(0,0,t+1,x-1)} {2^{\ell(x-t)}}\right)<1$.}
  \item $\left(u_0(x)+ \dfrac{3v(0,0,t+1,y-1)} {2^{\ell(y-t)}}\right) \left(u_0(y)+ \dfrac{(3\theta_{t+1} +2\theta_{k-t}) v(0,0,t+1,x-1)} {2^{\ell(x-t)}}\right) <1$.
  \item $\left(u_0(x)+ \dfrac{v(0,0,t+1,y-1)} {2^{\ell(y-t)}}\right) \left(u_0(y)+ \dfrac{\theta_{t+1} v(0,0,t,x-1)} {2^{\ell(x-t)}}\right)<1$.
\end{enumerate}
\end{lem}
\proof
For $t+1\leq s\leq k-1$, since $\ell\geq k+1$, we have
\begin{align*}
\frac{v(0,0,t+1,s-1)}{2^{\ell(s-t)}}
&=2^{-\ell}\prod_{j=t+1}^{s-1}2^{j-t+1-\ell}\theta_{k-j}
\leq2^{-\ell-t(s-t-1)},\\
v(0,0,t,s-1)&=2\theta_{k-t} v(0,0,t+1,s-1).
\end{align*}
By Lemma~\ref{u0-estimates}~(i) and (ii), we have $u_0(s)\leq2/3$ and $u_0(t+1)\leq3/8$.

(i) If $k-t=2$, then $x=y=t+1$ and $3\theta_{t+1}\geq2\theta_{k-t}$. Hence each factor is at most
$$\frac38\cdot2^{1-t}+\frac{3(2^{t+1}-1)}{2^{t+3}}=\frac34+\frac38\cdot2^{-t}\leq\frac{15}{16}.$$
Suppose $k-t\geq3$. Then
$$2^{-\ell}\max\{3\theta_{t+1},2\theta_{k-t}\}<\max\{3\cdot2^{-(k-t)},2^{-t}\}\leq\frac12.$$
By symmetry, we may assume $x\leq y$. Since $2^{-t(s-t-1)}\leq1/2$ for $s\geq t+2$, the product in (i) is at most
$$\begin{cases}
(\frac38+\frac12)^2=\frac{49}{64},&x=y=t+1,\\
(\frac38+\frac14)(\frac23+\frac12)=\frac{35}{48},&x=t+1,\ y\geq t+2,\\
(\frac23+\frac14)^2=\frac{121}{144},&x\geq t+2.
\end{cases}$$
This proves (i).

(ii) We have
$$2^{-\ell}(3\theta_{t+1}+2\theta_{k-t})
\leq\begin{cases}
(3(2^{t+1}-1)+6)2^{-t-3}=\frac34+3\cdot2^{-t-3}\leq\frac{15}{16},&k-t=2,\\
3\cdot2^{-(k-t)}+2^{-t}\leq\frac78,&k-t\geq3.
\end{cases}$$
If $x=t+1$, then $\ell\geq4$. Hence the product in (ii) is at most
$\left(\frac38+\frac3{16}\right) \left(\frac23+\frac{15}{16}\right)=\frac{231}{256}<1.$
If $x\geq t+2$, then $k-t\geq3$ and $\ell\geq5$. In this case the product is at most
$\left(\frac23+\frac3{32}\right) \left(\frac23+\frac7{16}\right)=\frac{3869}{4608}<1.$

(iii) Since $\ell\geq k+1$, we have
$2^{1-\ell}\theta_{t+1}\theta_{k-t} \leq(2-2^{-t})(1-2^{-(k-t)})<2.$
Suppose $x=t+1$. If $t\geq2$ or $k-t\geq4$, then Lemma~\ref{u0-estimates}~(ii) gives $u_0(t+1)\leq1/4$. Hence the product in (iii) is at most
$\left(\frac14+\frac1{16}\right)\left(\frac23+2\right) =\frac56<1.$
If $t=1$ and $k-t\in\{2,3\}$, then $2^{1-\ell}\theta_{t+1}\theta_{k-t}\leq(3/2)(7/8)=21/16$. Hence the product is at most
$\left(\frac38+\frac1{16}\right) \left(\frac23+\frac{21}{16}\right)=\frac{665}{768}<1.$
Suppose $x\geq t+2$. Then $\ell\geq5$ and
$$2^{1-\ell}\theta_{t+1}\theta_{k-t}2^{-t(x-t-1)}
\leq(2-2^{-t})2^{-t}=1-(1-2^{-t})^2\leq\frac34.$$
Thus the product is at most
$\left(\frac23+\frac1{32}\right)\left(\frac23+\frac34\right) =\frac{1139}{1152}<1.$
This completes the proof.
$\qed$

\section{Appendix}\label{k=t+1}

\begin{lem}\label{Appendix}
Let $k=t+1$ and $\ell\geq k$. Suppose that $\mathcal{F},\mathcal{G} \subseteq {V\brack k,0}$ are maximal cross $t$-intersecting families with $\tau_t(\mathcal{F}) =\tau_t(\mathcal{G})=t+1$. Then $|\mathcal{F}| |\mathcal{G}|\leq q^{2k}$. Equality holds if and only if one of the following holds.
\begin{enumerate}[\rm(i)]
  \item $\mathcal F=\mathcal G
  =\mathcal H_1(Z)={Z\brack k,0}$ for some $Z\in{V\brack k+1,1}$;
  \item $(q,t)=(2,1)$ and
$(\mathcal F,\mathcal G)=(\mathcal H_2(T,L,M),\mathcal H_2(T,M,L))$ for some $T\in{V\brack1,0}$ and $L,M\in{V\brack3,1}_T$, where $L\cap M\in{V\brack2,1}$.
\end{enumerate}
\end{lem}
\proof Since $\tau_t(\mathcal{F}) =\tau_t(\mathcal{G})=t+1=k$, Lemma~\ref{MFMG}~(i) gives $\mathcal{F} =\mathcal{M}(\mathcal{G}) =\mathcal{T}_g$ and $\mathcal{G} =\mathcal{M}(\mathcal{F}) =\mathcal{T}_f$.

\textbf{Case~1.} Suppose that at least one of $\mathcal{F}$ and $\mathcal{G}$ is $t$-intersecting. By symmetry, assume that $\mathcal{F}$ is $t$-intersecting. Since $\tau_t(\mathcal{F}) =t+1$, Lemma~\ref{Z-t+2-01} gives a subspace $Z$ of type $(t+2,0)$ or type $(t+2,1)$ such that $\mathcal{F}\subseteq {Z\brack t+1,0}$. It follows from $\dim V-\dim W=k=t+1$ that
$Z$ has type $(t+2,1)$.
Let $G\in \mathcal{G}$. Then $\dim(G\cap Z)\geq t$. If $\dim(G\cap Z)=t$, then $G\cap F=G\cap Z$ for all $F\in \mathcal{F}$, contrary to $\tau_t(\mathcal{F})=t+1$. Hence, $\dim(G\cap Z)\geq t+1$, which implies that $G\subseteq Z$. Therefore, $\mathcal{F},\mathcal{G} \subseteq {Z\brack t+1,0}$. Since ${Z\brack t+1,0}$ is a $t$-intersecting family, maximality and Lemma~\ref{|N'|} give
$$\mathcal{F}=\mathcal{G} ={Z\brack t+1,0}=\mathcal{H}_1(Z) ~~~~\text{and}~~~~ |\mathcal{F}| |\mathcal{G}|=q^{2k}.$$

\textbf{Case~2.} Suppose that neither $\mathcal{F}$ nor $\mathcal{G}$ is $t$-intersecting. By symmetry, assume that $|\mathcal{F}| \leq |\mathcal{G}|.$ By Lemma~\ref{both-not}, we have $|\mathcal{F}| |\mathcal{G}|\leq \max\{2(q+1)^2, (2q+1)^2\} =(2q+1)^2$.
If $q\geq 3$, then $(2q+1)^2< q^4\leq q^{2k}$. If $q=2$ and $t\geq 2$, then $(2q+1)^2=25<2^6\leq 2^{2k}$.

Suppose that $(q,t)=(2,1)$. Let $F_1,F_2\in\mathcal{F}$ with $F_1\cap F_2=\{0\}$. Then
\begin{align}\label{1124-0127}
G=(G\cap F_1)+(G\cap F_2)\subseteq F_1+F_2~~~~\text{for~every} ~~~~G\in \mathcal{G}.
\end{align}
Let $G_1,G_2\in \mathcal{G}$ with $G_1\cap G_2=\{0\}$.
Similarly,
$$F=(F\cap G_1)+(F\cap G_2)\subseteq G_1+G_2~~~~\text{for~every} ~~~~F\in \mathcal{F}.$$
Hence, $F_1+F_2=G_1+G_2\in {V\brack 4,2}$, and so $\mathcal{F},\mathcal{G} \subseteq {F_1+F_2\brack 2,0}$.

\textbf{Claim.} For each $A\in {F_1\brack 1}$, exactly two subspaces $C\in {F_2\brack 1}$ satisfy $(A+C)\cap W= \{0\}$.
Indeed, let $B=F_2\cap (A+((F_1+F_2)\cap W))$. Since $F_2\cap W=\{0\}$ and $\dim((F_1+F_2)\cap W)=2$, we have $F_1+F_2= F_2\oplus ((F_1+F_2)\cap W)$. It follows from $A\cap W=\{0\}$ that $$\dim B=\dim(F_2\cap (A+((F_1+F_2)\cap W)))=1.$$
Both $A+B$ and $(F_1+F_2)\cap W$ are $2$-subspaces of the $3$-subspace $A+((F_1+F_2)\cap W)$. Hence,
$$\dim((A+B)\cap W)=\dim((A+B)\cap (F_1+F_2)\cap W)\geq 1.$$
Suppose that $B'\in {F_2\brack 1}$ satisfies $(A+B')\cap W\neq \{0\}$. Since $A\cap W=\{0\}$ and $\dim(A+B')=2$, we have
$$A+B'=A+((A+B')\cap W)\subseteq A +((F_1+F_2)\cap W).$$
Thus, $B'\subseteq  F_2\cap (A+((F_1+F_2)\cap W))=B$. It follows from $\dim B'=\dim B=1$ that $B'=B$. Therefore, $B$ is the unique member of ${F_2\brack 1}$ satisfying $(A+B)\cap W\neq \{0\}$, and so
$$\left|\left\{C\in {F_2\brack 1} : (A+C)\cap W=\{0\} \right\}\right|=\theta_2-1=2.$$ This proves the claim.

By the claim and \eqref{1124-0127},
we have $|\mathcal{G}_A|\leq 2$ for every $A\in {F_1\brack 1}$, and $|\mathcal{G}|=\sum_{A\in {F_1\brack 1}}|\mathcal{G}_A|\leq 6.$
If $|\mathcal{F}|\leq 2$, then $|\mathcal{F}| |\mathcal{G}|\leq 12<2^{2k}$. Hence, we assume that $|\mathcal{G}|\geq |\mathcal{F}|\geq 3$. Let $F_3\in \mathcal{F}\setminus \{F_1,F_2\}$. Then $F_3\subseteq G_1+G_2=F_1+F_2$.

Case 2.1. Suppose that $\dim(F_3\cap F_1) =\dim(F_3\cap F_2)=1$. Then $F_3=(F_3\cap F_1) +(F_3\cap F_2)$.
It follows from $F_1\cap F_2=\{0\}$ and \eqref{1124-0127} that
$G\cap F_3=(G\cap F_1\cap F_3) +(G\cap F_2\cap F_3)$ for every $G\in \mathcal{G}$. Since $\dim(G\cap F_3)\geq 1$, we have $\dim(G\cap F_1\cap F_3)=1$ or $\dim(G\cap F_2\cap F_3)=1$, which implies that $F_3\cap F_1\subseteq G$ or $F_3\cap F_2\subseteq G$. By \eqref{1124-0127}, we have
$$\mathcal{G}\subseteq \left\{(F_3\cap F_1) + B\in {F_1+F_2\brack 2,0} : B\in {F_2\brack 1}\right\} \cup \left\{A+(F_3\cap F_2) \in {F_1+F_2\brack 2,0} : A\in {F_1\brack 1}\right\},$$
Since
$$F_3\in \left\{(F_3\cap F_1) + B\in {F_1+F_2\brack 2,0} : B\in {F_2\brack 1}\right\} \cap \left\{A+(F_3\cap F_2) \in {F_1+F_2\brack 2,0} : A\in {F_1\brack 1}\right\},$$ by the claim,
we obtain $|\mathcal{G}|\leq 3.$ Therefore, $|\mathcal{F}| |\mathcal{G}|\leq 9<2^{2k}.$

Case 2.2. Suppose that at least one of $F_3\cap F_1$ and $F_3\cap F_2$ is $\{0\}$. Assume that $F_3\cap F_2=\{0\}$.
Let $H\in {F_3\brack 1}$ with $H\nsubseteq F_1$. Since $F_3\subseteq F_1+F_2$ and $H\cap F_1=H\cap F_2=\{0\}$, write $H=\langle a+b \rangle$, where $0\neq a\in F_1$ and $0\neq b\in F_2$. If $G\in \mathcal{G}_H$, then \eqref{1124-0127} gives $a+b\in G=(G\cap F_1) +(G\cap F_2)$. Thus $a+b=a'+b'$ for some $a'\in G\cap F_1$ and $b'\in G\cap F_2$. Since $a-a'=b'-b\in F_1\cap F_2=\{0\}$, we have $a=a'\in G$ and $b=b'\in G$. Hence, $G=\langle a,b \rangle$, and so $|\mathcal{G}_H|\leq 1$.

If $F_3\cap F_1=\{0\}$, then every $H\in {F_3\brack 1}$ satisfies $H\nsubseteq F_1$. Therefore, $|\mathcal{G}| \leq \sum_{H\in {F_3\brack 1}}|\mathcal{G}_H|\leq 3$, and so $|\mathcal{F}| |\mathcal{G}|\leq 9<2^{2k}.$
If $\dim(F_3\cap F_1)=1$, then the claim and \eqref{1124-0127} give $|\mathcal{G}_{F_3\cap F_1}|\leq 2$.
Therefore,
\begin{align}\label{11271736}
|\mathcal{G}|\leq |\mathcal{G}_{F_3\cap F_1}|+ \sum_{H\in {F_3\brack 1}\setminus \{F_3\cap F_1\}}|\mathcal{G}_H| \leq 4,
\end{align}
and so $|\mathcal{F}| |\mathcal{G}|\leq 16=2^{2k}.$
Equality holds only if $|\mathcal{F}| =|\mathcal{G}|=4$.

We next determine the structure of $\mathcal{F}$ and $\mathcal{G}$ when $|\mathcal{F}| |\mathcal{G}|= 16=2^{2k}.$ Then $|\mathcal{F}|= |\mathcal{G}|=4$, $\dim(F_3\cap F_1)=1$ and $F_3\cap F_2=\{0\}$.
Set $T=F_3\cap F_1$, $L=F_1+ F_3$ and $M=T+F_2$. Then $T\in {L\cap M\brack 1,0}$ and $L,M\in{V \brack 3,1}_T$.
Since $F_3\subseteq F_1+F_2$, we have $L+M=F_1+F_2$, and so $\dim(L\cap M)=2$. It follows from $F_1\cap F_2=F_3\cap F_2=\{0\}$ and $\dim M=3$ that $F_1\nsubseteq M$ and $F_3\nsubseteq M$.
Hence, $F_1$, $F_3$ and $L\cap M$ are three distinct elements of ${L\brack 2}_T$. Since $q=2$, we obtain ${L\brack 2}_T=\{F_1,F_3,L\cap M\}$.
Since $T\in {L\cap M\brack 1,0}$ and $\dim(L\cap W)=1$, we have $T+(L\cap W)\in {L\brack 2,1}_T$. It follows from $F_1\cap W=0$ and $F_3\cap W=0$ that $T+(L\cap W)=L\cap M$, and so $L\cap M\in {V\brack 2,1}$.

For every $G\in \mathcal{G}_T$, we have
$$\dim(G\cap M)=\dim(G\cap (T+F_2))\geq \dim((G\cap T)+(G\cap F_2))\geq 2,$$
and so $\mathcal{G}_T\subseteq \left\{G\in {V\brack 2,0} : T\subseteq G,\dim(G\cap M)\geq 2\right\}$. Let $G\in \mathcal{G}\setminus \mathcal{G}_T$. Since  $\dim(G\cap F_1)\geq 1$, $\dim(G\cap F_3)\geq 1$ and $G\cap T=\{0\}$, we have $G=(G\cap F_1)+(G\cap F_3)\subseteq L.$ Hence,
$\mathcal{G}\setminus \mathcal{G}_T \subseteq \left\{ G\in {L\brack 2,0} : T\nsubseteq G \right\}.$
Therefore, $\mathcal{G} =\mathcal{G}_T \cup (\mathcal{G}\setminus \mathcal{G}_T)\subseteq \mathcal{H}_2(T, M, L)$.

For every $F\in \mathcal{F}_T$ and every $G\in \mathcal{G}\setminus \mathcal{G}_T$, since $T,G\subseteq L$, $T\cap G=\{0\}$ and $\dim(F\cap G)\geq 1$, we obtain $F=T+(G\cap F)\subseteq L$, and so $\mathcal{F}_T\subseteq \left\{F \in {V\brack 2,0} : T\subseteq F, \dim(F\cap L)\geq 2\right\}$. Let $F\in \mathcal{F}\setminus \mathcal{F}_T$. By \eqref{11271736} and $|\mathcal{G}|=4$, we have $|\mathcal{G}_T| = 
2$, and write $\mathcal{G}_T=\{G',G''\}$.
Since $T=G'\cap G''$, $\dim(G'\cap M)\geq 2$, $\dim(G''\cap M)\geq 2$ and $\dim M=3$, we have $G'+G''=M$. From $\dim(F\cap G')\geq 1$, $\dim(F\cap G'')\geq 1$ and $F\cap T=\{0\}$, it follows that $F=(F\cap G')+(F\cap G'')\subseteq G'+G''=M$, and so $\mathcal{F}\setminus \mathcal{F}_T\subseteq \left\{F\in {M\brack 2,0} : T\nsubseteq F \right\}$. Hence, $\mathcal{F} =\mathcal{F}_T \cup (\mathcal{F}\setminus \mathcal{F}_T ) \subseteq \mathcal{H}_2(T,L,M)$.

By Lemma~\ref{|N'|}, we obtain $|\mathcal{H}_2(T,M,L)| =|\mathcal{H}_2(T,L,M)| =4$. Therefore, $$(\mathcal{F}, \mathcal{G}) =(\mathcal{H}_2(T,L,M), \mathcal{H}_2(T,M,L)) ~~~~\text{and}~~~~ |\mathcal{F}| |\mathcal{G}|=q^{2k}.$$
This completes the proof.$\qed$

\end{document}